\documentclass[11pt,a4paper,reqno]{amsart}

\usepackage[T1]{fontenc}
\usepackage[utf8]{inputenc}
\usepackage[american]{babel}
\usepackage{amsmath,amssymb,amsthm}
\usepackage[shortlabels]{enumitem}
\usepackage{braket}
\usepackage{mathrsfs}
\usepackage{xcolor}
\usepackage{comment}
\usepackage[hidelinks]{hyperref}
\newcommand{\cB}{\mathcal B}
\newcommand{\cF}{\mathcal F}
\newcommand{\cH}{\mathcal H}
\newcommand{\cI}{\mathcal I}
\newcommand{\cJ}{\mathcal J}

\newcommand{\IC}{\mathbb C}
\newcommand{\IN}{\mathbb N}
\newcommand{\IR}{\mathbb R}

\newcommand{\id}{\mathrm{id}}
\newcommand{\GRic}{\mathrm{GRic}}
\newcommand{\lin}{\mathrm{span}}
\newcommand{\Ric}{\mathrm{Ric}}

\newcommand{\dom}{\operatorname{dom}}
\newcommand{\ran}{\operatorname{ran}}

\renewcommand{\epsilon}{\varepsilon}

\newcommand{\abs}[1]{\lvert#1\rvert}
\newcommand{\norm}[1]{\lVert#1\rVert}

\newtheorem{proposition}{Proposition}[section]
\newtheorem{corollary}[proposition]{Corollary}
\newtheorem{lemma}[proposition]{Lemma}
\newtheorem{theorem}[proposition]{Theorem}

\newtheorem{definition}[proposition]{Definition}

\newtheorem{remark}[proposition]{Remark}

\title{Geometric Ricci condition for free difference quotients}
\author[Charles-Philippe Diez]{Charles-Philippe Diez$^{\dagger}$}
\thanks{$^{\dagger}$ Technion -- Israel Institute of Technology,
Faculty of Mathematics, Technion City, Haifa 3200003, Israel.
\textbf{chphdiez@campus.technion.ac.il}.}

\author[Melchior Wirth]{Melchior Wirth$^{\ddagger}$}
\thanks{$^{\ddagger}$ Faculty of Mathematics and Computer Science,
Leipzig University, Neues Augusteum, Augustusplatz 10,
04109 Leipzig, Germany.
\textbf{melchior.wirth@uni-leipzig.de}.}

\begin{document}

\begin{abstract}
We study the free difference quotient Laplacian associated with a
self-adjoint tuple admitting Lipschitz conjugate variables in the
sense of Dabrowski (2014). We prove that the intrinsic
curvature-dimension condition $\mathrm{CD}(K,\infty)$, introduced by the first author (2026) and expressed
as a lower bound on the noncommutative Jacobian of the conjugate
variables, implies the geometric Ricci condition $\mathrm{GRic}(K)$
in the sense of Li, Junge and LaRacuente (2025). Using Shlyakhtenko's
operator-valued semicircular construction, we realize the
differential calculus in a tracial Markov extension and identify
the bimodular Ricci operator with the action of this Jacobian.
This yields complete gradient estimates for every operator mean
and, when $K>0$, a complete modified logarithmic Sobolev inequality.
Under the same positivity assumption, an independent argument
based on Dabrowski's free stochastic differential equation
compares the original Dirichlet form with that of the free
Gaussian number operator. This comparison yields several new functional inequalities and hypercontractivity of the semigroup. We also prove
dimension-independent ultracontractive estimates and a
Haagerup-type inequality for the eigenspaces of the free
Laplacian.
To our knowledge, this is the first such ultracontractivity estimate for free Gibbs laws with uniformly convex polynomial potentials.
Finally, we show that the stochastic embedding restricts to a
trace-preserving embedding of the generated $C^*$-algebra into
the free Gaussian $C^*$-algebra generated by a free Brownian
motion, giving exactness and the absence of non-trivial projections. We also establish a criterion for the Dixmier averaging property, yielding simplicity and uniqueness of the tracial state.
\end{abstract}

\maketitle

\section{Introduction}
Lower bounds on Ricci curvature play a fundamental role in geometric
analysis. They relate the geometry of a Riemannian manifold to the
behaviour of its heat semigroup and, under suitable positivity
assumptions, lead to spectral gap estimates, concentration and
logarithmic Sobolev inequalities; see the survey~\cite{Wei07}.
Two approaches have been particularly important in extending this
picture beyond smooth manifolds. The first goes back to the work of
Bakry and \'Emery in the 1980s on \emph{hypercontractive
diffusions}~\cite{Bakry}. Their theory expresses lower curvature
bounds through the $\Gamma$-calculus of diffusion semigroups. A
complementary approach was introduced by Lott and Villani, and
independently by Sturm, who formulated lower Ricci bounds through
the geodesic convexity of entropy in Wasserstein
space~\cite{Stu06a,Stu06b,LV09}. These viewpoints connect geometric
information with the evolution of gradients and the dissipation of
entropy, and give equivalent characterizations of lower Ricci
curvature bounds in the smooth Riemannian setting. This equivalence
extends, under suitable structural assumptions, to nonsmooth metric
measure spaces, as shown by Ambrosio, Gigli and
Savar\'e~\cite{AGS2015}.

\par\vspace{0.5em}
Outside the diffusion setting, the relation between these formulations
is more subtle. This is already apparent for Markov chains on graphs.
The Bakry--\'Emery condition can be formulated directly in terms of the
graph Laplacian~\cite{Sch98,LY10}, while entropic curvature relies on a
transport distance adapted to the Markov chain~\cite{Maa11,EM12,Mie13}.
The resulting curvature bounds need not coincide. A lower bound which
is accessible through a $\Gamma_2$ computation does not, in general,
provide the weighted gradient estimates controlling entropy
dissipation. One is therefore led to seek conditions which retain the
computational advantages of the semigroup approach while also giving
the functional inequalities associated with entropic curvature.

\par\vspace{0.5em}
The same problem arises for quantum Markov semigroups, where the algebra
of functions is replaced by a von Neumann algebra. Curvature conditions
in this setting have been studied both through noncommutative
$\Gamma$-calculus~\cite{JM10,JZ15} and through gradient-flow formulations
of quantum entropy~\cite{CM17}. The differential structure is provided,
in the tracially symmetric setting, by the work of Cipriani and
Sauvageot~\cite{cipsauv}: the generator of a conservative completely
Dirichlet form can be represented as
$L=\delta^*\bar\delta$, where $\delta$ is a real closable derivation
with values in a Hilbert bimodule.

\par\vspace{0.5em}
An effective way to establish curvature bounds is then to compare the
action of the semigroup on the algebra with an evolution on its
differential calculus. Intertwining relations of this kind were used
by Carlen and Maas~\cite{CM17} and developed in the theory of complete
gradient estimates by Wirth and Zhang~\cite{WZ21,WZ23}. They also
underlie the geometric Ricci condition introduced by Li, Junge and
LaRacuente~\cite{LJLR} and further studied by Brannan,
Gao and Junge~\cite{BGJ2022,BGJ2023}. In this formulation, the
differential calculus is realized in a larger tracial von Neumann
algebra, and a Markov extension allows one to express the commutator
between the gradient and the generator through a bimodular Ricci
operator. A lower bound on this operator yields complete gradient
estimates and, when it is positive, a complete modified logarithmic
Sobolev inequality.

\par\vspace{0.5em}
More recently, M\"unch, Wirth and Zhang~\cite{MWZ2024} introduced
intertwining curvature bounds for graphs and quantum Markov semigroups.
Their condition admits a $\Gamma_2$-type characterization and implies
both Bakry--\'Emery and entropic curvature bounds in their framework.
This gives a systematic way of passing from a linear intertwining
relation to entropy inequalities. The intertwining approach was
subsequently extended to GNS-symmetric quantum Markov semigroups on
general von Neumann algebras by the second author~\cite{Wirth2025}.
A central question in applying this theory is to construct a suitable
evolution on the differential calculus and to identify the curvature
operator in concrete examples.

\par\vspace{0.5em}
Our purpose in this paper is to address this question for free
difference quotients. These derivations take values in the coarse
correspondence and are a fundamental tool of free differential calculus as discovered by Voiculescu~\cite{Voic,Voic2,V6,Voipub,Voicoalgebra}; see also
Mai and Speicher~\cite{MS} for a nice survey and further generalizations. We work in the setting of \emph{Lipschitz
conjugate variables} introduced by Dabrowski~\cite{Dab14}.
For a self-adjoint tuple $X=(x_1,\ldots,x_d)$ with conjugate
variables $\xi_1,\ldots,\xi_d$, the first author introduced
in~\cite{DiezObata} the intrinsic curvature-dimension condition
$\mathrm{CD}(K,\infty)$. It requires the noncommutative Jacobian
$(\bar\partial_j\xi_i)_{i,j=1}^d$ to be bounded below by $K I_d$
in the $C^*$-order of $M_d(M\bar\otimes M^{\mathrm{op}})$, where
$M=W^*(x_1,\ldots,x_d)$. This Jacobian appears in Dabrowski's
almost-commutation formula~\cite{Dab14} as the curvature term for
the free Laplacian, in analogy with the Hessian of the potential
for a weighted diffusion. The condition is formulated at the given
noncommutative law and does not require a prescribed potential.

\par\vspace{0.5em}
Using Shlyakhtenko's $A$-valued semicircular
construction~\cite{ShlyakA}, we realize the coarse correspondence inside
a larger tracial von Neumann algebra and construct a Markov extension
of the free diffusion semigroup. In this realization, the geometric
Ricci operator is the bimodule action of the Jacobian of the conjugate
variables. Thus $\mathrm{CD}(K,\infty)$ is the lower bound by $K$
on this canonical Ricci operator. It follows that the free Laplacian
satisfies the geometric Ricci condition and complete gradient estimates
for every operator mean. When $K>0$, we obtain a complete modified
logarithmic Sobolev inequality. The logarithmic-mean estimate also
gives the corresponding evolution variational inequality for the
noncommutative transport distance.
In particular, we obtain Gaussian concentration for $\tau$ and exponential contraction at rate $K$ in this distance.

\par\vspace{0.5em}
A closely related approach was recently developed by
Chandra, Gordina and Peev~\cite{CGP2026} through a free
Bakry--\'Emery calculus for Langevin dynamics associated
with polynomial potentials. For a free Gibbs law with
potential $V$, the conjugate variables are given by the
cyclic gradient of $V$, so that our curvature condition
$\mathrm{CD}(K,\infty)$ corresponds to their notion of
full $K$-convexity~\cite[Definition~5.21]{CGP2026} (up to the conventions for the opposite algebra).
There are, however, substantial differences both in
the assumptions and in the conclusions. Our approach
is intrinsic to the free difference quotient calculus
and does not require the existence of a potential.
Moreover, we work directly with the self-adjoint
generator of the closed Dirichlet form, without imposing
additional assumptions on the existence and symmetry
of a stationary Langevin dynamics or on the polynomial
algebra being an operator core for the $3/2$-power of
its generator; compare~\cite[Assumption~4.3]{CGP2026}.
Rather than developing an iterated \emph{carr\'e du champ}
calculus, we use Dabrowski's almost-commutation formula
to identify the noncommutative Jacobian of the conjugate
variables with a geometric Ricci operator. This gives
access to the general theory of geometric Ricci curvature
for quantum Markov semigroups and yields complete
gradient estimates for every operator mean, a complete
modified logarithmic Sobolev inequality and an evolution
variational inequality for the associated noncommutative
transport distance.
In particular, our result strengthens the modified logarithmic
Sobolev inequality obtained by Chandra, Gordina and
Peev~\cite[Theorem~6.14]{CGP2026}. Indeed, the curvature
condition $\mathrm{CD}(K,\infty)$ on $X$ alone directly yields
the corresponding matrix-valued inequalities with the same
constant $2K$ at every matrix level. More generally, the
inequality is stable under amplification by an arbitrary
finite tracial von Neumann algebra and therefore tensorizes
without any loss in the constant.

\par\vspace{0.5em}
An important distinction concerns the nature of the
logarithmic Sobolev inequality. For a classical diffusion,
the chain rule gives $
    \mathcal E_\mu(\rho,\log\rho)
    =4\mathcal E_\mu(\sqrt\rho)$
for sufficiently regular strictly positive densities
$\rho$, so that the modified logarithmic Sobolev
inequality is equivalent, with the corresponding
normalization, to the Gross inequality.
For a derivation with values in a Hilbert bimodule,
one has instead
\begin{equation*}
    4\mathcal E(\sqrt\rho)
    \leq\mathcal E(\rho,\log\rho),
\end{equation*}
and equality need not hold; see~\cite{BGJ2022,BGJ2023}.
The modified logarithmic Sobolev inequality obtained
in~\cite[Theorem~6.14]{CGP2026} therefore does not by
itself give the energy estimate required for the Gross
inequality. As explicitly pointed out
in~\cite[Remark~6.16]{CGP2026}, establishing a Gross
logarithmic Sobolev inequality and hypercontractivity
under their curvature condition is left open.
We resolve this question under the full curvature
bound in the more general setting of Lipschitz
conjugate variables.

\par\vspace{0.5em}
The argument is of a different nature. Using Dabrowski's
free stochastic equation~\cite{Dab14} and the limiting
trace-preserving embedding $\Phi_\infty$ constructed
in~\cite[Theorem~4.2]{Diez2026}, we establish a comparison
between the free difference quotient Dirichlet form
and the Dirichlet form of the free Gaussian number
operator.
Since the embedding preserves the trace, Biane's free
logarithmic Sobolev inequality~\cite{Biane1997} transfers
to the original algebra, giving the Gross inequality
with the optimal universal curvature-dependent constant.
This yields hypercontractivity and a family of Beckner
inequalities. The same comparison also allows us to
transfer the free Gaussian Sobolev inequality.

\par\vspace{0.5em}
Combining this comparison with the
Haagerup inequality on Wigner chaos~\cite{BS}, we obtain
a super-Poincar\'e inequality, a Nash inequality and
an ultracontractive estimate of order $(Kt)^{-3/2}$
from $L^2$ to $L^\infty$ for small $t$, with constants
independent of the number of generators.
In particular, every $L^2$-eigenvector of the free
Laplacian is bounded, and we obtain a Haagerup-type
inequality for its eigenspaces. The short-time exponent
agrees with that of the free Gaussian number semigroup
and, more generally, with that of the $q$-Gaussian
number semigroups for $-1<q<1$; see
Biane~\cite{Biane1997} and Bo\.{z}ejko~\cite{Bozejko}.
For a free Gibbs law with polynomial potential $V$, it suffices that the free Hessian of $V$ at $X$ be bounded below by $K I_d$ with $K>0$. To our knowledge, this is the first dimension-independent ultracontractivity estimate in the full $K$-convexity setting of~\cite{CGP2026}.

\par\vspace{0.5em}
We next use these analytic estimates to study the
$C^\ast$-algebra $A=C^\ast(1,x_1,\ldots,x_d)$.
Combining ultracontractivity with weak exactness and
norm continuity of the semigroup at zero on $A$ gives
exactness. For $d\geq2$, a spectral gap for averages
of inner automorphisms, together with ultracontractivity,
gives the Dixmier averaging property. Consequently,
$A$ is simple and has a unique tracial state.
This argument extends the use of rapid decay and
spectral gap in the $q$-Gaussian setting~\cite{AJW26}.
\par\vspace{0.5em}
By a different argument, based on free Malliavin calculus
and Fredholm theory, we prove that $A=C^*(1,x_1,\ldots,x_d)$ has no non-trivial
projections. More precisely, we first show that the trace
of a projection in the domain of the free Malliavin
derivative, including at matrix level, can be identified
with the negative of a Fredholm index and is therefore
an integer. The comparison of Dirichlet forms through
the von Neumann stochastic embedding obtained in~\cite[Theorem~4.2]{Diez2026}, together with an approximation
argument in operator norm, transfers this property to
$A$. In particular, the range of the trace on $K_0(A)$
is precisely $\mathbb Z$. It also follows that every
element of $A$ has connected spectrum, extending the
results of Guionnet and Shlyakhtenko~\cite[Theorem~4.2]{GS}
to the present curvature setting. Incidentally, our
argument gives another proof of the absence of non-trivial
projections in the free Gaussian $C^\ast$-algebra and in
$C^\ast_{\mathrm{red}}(\mathbb F_\infty)$, without relying
on the Pimsner--Voiculescu theorem~\cite{PV82}.

\par\vspace{0.5em}
Finally, we strengthen the stochastic embedding obtained
at the level of von Neumann algebras
in~\cite[Theorem~4.2]{Diez2026} to the level of
$C^\ast$-algebras. Under the same positive curvature
assumption, we show that the limiting trace-preserving
homomorphism $\Phi_\infty$ restricts to an embedding $
    \Phi_\infty\colon
    C^\ast(1,x_1,\dots,x_d)
    \hookrightarrow
    C^\ast\bigl(
        1,S_t^{(j)}:
        1\leq j\leq d,\ t\geq0
    \bigr)$, 
where $(S_t^{(1)},\dots,S_t^{(d)})_{t\geq0}$ are the free
Brownian motions driving the stochastic equation.
Thus each $\Phi_\infty(x_j)$ can be approximated in
operator norm by polynomials in finitely many Brownian
variables. To prove this, we use the curvature bound
to control the variation of the stochastic flow under
rotations of the free Brownian motion into an independent
copy. This gives norm continuity of $\Phi_\infty(x_j)$
under the free Ornstein--Uhlenbeck semigroup, which
characterizes membership in the free Gaussian
$C^\ast$-algebra. This characterization is established
more generally for $q$-Gaussian algebras with $-1<q<1$.
The embedding provides an alternative proof of exactness
and of the absence of non-trivial projections established
independently above.

\subsection*{Acknowledgments}
M.~W. thanks Sven Raum for fruitful discussions that motivated
him to study applications of quantum Markov semigroup techniques
to $C^\ast$-algebras.
C.-P.~D. thanks David Jekel for his insightful comments and
valuable suggestions on the manuscript.

C.-P.~D. gratefully acknowledges support from ISF grant~2574/24
and NSF--BSF grant~2022707.
M.~W. gratefully acknowledges support from the Deutsche
Forschungsgemeinschaft (DFG, German Research Foundation) --
Project number~565405322.
\subsection*{AI Declaration}

The overall mathematical framework of this work was developed by the authors. GPT-6 (OpenAI) was used as a research assistant. The arguments suggested through these interactions were subsequently checked, revised, and substantially reorganized by the authors before being incorporated into the manuscript. The authors take full responsibility for the mathematical statements, the verification of the proofs, and the final content of the manuscript.

\section{The geometric Ricci condition}
\label{sec:geometric_ricci}

In this section, we give a brief overview of the geometric Ricci condition introduced by Li, Junge and LaRacuente~\cite{LJLR}, a strong noncommutative Ricci curvature notion. It is motivated by the classical Weitzenböck formula, which states on $1$-forms on a compact Riemannian manifold $(M,g)$ that
\begin{equation*}
    d\Delta f=(\Delta_B+\mathrm{Ric})df,\quad f\in C^\infty(M).
\end{equation*}
Here $\Delta$ is the Laplace--Beltrami operator on functions, $\Delta_B$ is the Bochner Laplacian on differential forms and $\mathrm{Ric}$ is the Ricci curvature operator.

The above identity can be interpreted as an almost-commutation
relation between the exterior derivative and the Laplacian.
An important observation in this respect is that the failure
of these operators to commute is entirely accounted for by
the action of a zeroth-order operator. Indeed, the Ricci
curvature operator is a self-adjoint bundle endomorphism
of $T^\ast M$ and, as such, acts as a $C^\infty(M)$-bimodule
map on the space of $1$-forms. Moreover, as a vector space, the exterior power $\Lambda^\bullet T_p^\ast M$ is isomorphic to the Clifford algebra $\mathcal {C }\ell(T_p^\ast M)$, whose complexification is in a natural way a $C^\ast$-algebra. Viewed as an operator on the Clifford bundle $\Gamma(\mathbb C\ell(T^\ast M))$, the Bochner Laplacian $\Delta_B$ generates a semigroup of unital completely positive maps that are symmetric with respect to the trace $\int_M \mathrm{tr}(\cdot)\,d\mathrm{vol}$, where $\mathrm{vol}$ is the volume measure. These observations were used in \cite{LJLR} to define a notion of Ricci curvature bounds in noncommutative geometry.

The relevance of these observations to our setting of free probability stems
from the fact that, under additional regularity assumptions, Dabrowski's almost-commutation
relation~\cite[Lemma~19]{Dab14} provides a natural analog
of the Weitzenb\"ock formula for free difference quotients,
with the noncommutative Jacobian of the conjugate variables
playing the role of the Ricci curvature operator.
As we shall see below, the role of the Clifford bundle
in this analogy is played by Shlyakhtenko's operator-valued
semicircular construction~\cite{ShlyakA}, which allows us
to realize the differential calculus inside a larger
tracial von Neumann algebra and to construct the appropriate
Markov extension of the free diffusion semigroup.
We now describe the noncommutative setting.
 
 Let $M$ be a finite von Neumann algebra with faithful normal tracial state $\tau$ and $\cH$ a Hilbert $M$-$M$ bimodule. A \emph{derivation} is a linear map $\delta\colon \dom(\delta)\to \cH$ such that $\dom(\delta)\subset L^2(M)\cap M$ is a weak$^\ast$ dense unital $\ast$-subalgebra and the Leibniz rule 
\begin{equation*}
    \delta(xy)=x\delta(y)+\delta(x)y,\qquad x,y\in \dom(\delta),
\end{equation*}
holds. A derivation is called \emph{real} if 
\begin{equation*}
    \langle\delta(x),\delta(y)z\rangle=\langle z^\ast\delta(y^\ast),\delta(x^\ast)\rangle,\qquad x,y,z\in \dom(\delta).
\end{equation*}
If $\cH_\delta$ denotes the closed subbimodule generated by $\ran \delta$, then $\delta$ is real if and only if there exists an anti-unitary involution $\cJ\colon \cH_\delta\to\cH_\delta$ such that
\begin{equation*}
    \cJ(x\eta y)=y^\ast (\cJ \eta)x^\ast,\qquad x,y\in M,\eta\in\cH_\delta
\end{equation*}
and $\cJ(\delta(x))=\delta(x^\ast)$ for $x\in\dom(\delta)$.

If $\delta$ is a closable real derivation, then $e^{-t\delta^\ast\bar\delta}(M)\subset M$ and $e^{-t\delta^\ast\bar\delta}|_M$ is unital completely positive for all $t\geq 0$ \cite{cipsauv}. We say that a positive self-adjoint operator $L$ in $L^2(M)$ is a \emph{Markov generator} if $e^{-tL}(M)\subset M$ and $e^{-tL}|_M$ is unital completely positive for all $t\geq 0$. By the work of Cipriani--Sauvageot~\cite{cipsauv}, for every Markov generator $L$ there exists a real closable derivation $\delta$ such that $L=\delta^\ast\bar\delta$.

\begin{definition}
Let $K\in\IR$, let $\delta\colon \dom(\delta)\subset L^2(M)\to \cH$ be a real closable derivation and let $L=\delta^\ast\bar\delta$. We say that $L$ satisfies the \emph{geometric Ricci condition} $\GRic(K)$ if there exist a finite tracial von Neumann algebra $(\widehat M,\widehat\tau)$ containing $(M,\tau)$, an inclusion $\cH\subset L^2(\widehat M)$ as $M$-bimodules, a Markov generator $\widehat L$ in $L^2(\widehat M)$ such that $\cH$ is invariant under $e^{-t\widehat L}$ and $e^{-t\widehat L}|_M=e^{-tL}|_M$ for $t\geq0$, and a bounded self-adjoint $M$-bimodule map $\Ric\colon\cH\to\cH$ such that
\begin{equation*}
    \bar\delta e^{-tL}
    =e^{-t(\widehat L|_{\cH}+\Ric)}\bar\delta
    \quad\text{on }\dom(\bar\delta),\qquad t\geq0,
\end{equation*}
and $\Ric\geq K I_{\cH}$.
\end{definition}

In the work of Li, Junge and LaRacuente~\cite{LJLR}, the geometric Ricci condition is formulated in differentiated form. The following lemma shows that both variants coincide under suitable domain conditions.
\begin{lemma}\label{lem:intertwining_semigroups}
    If $H$, $K$ are Hilbert spaces, $A$ is a positive self-adjoint operator in $H$, $B$ is a self-adjoint operator in $K$ bounded below and $S\colon\dom S\subset H\to K$ is a closed densely defined operator such that $S^\ast S=A$, then the following are equivalent:
    \begin{enumerate}[(i)]
        \item $S(\dom(A^{3/2}))\subset \dom(B)$ and $BS=SA$ on $\dom(A^{3/2})$;
        \item $e^{-tB}S=Se^{-tA}$ on $\dom(A^{1/2})$ for all $t\geq 0$.
    \end{enumerate}
\end{lemma}
\begin{proof}
    Let $S=VA^{1/2}$ be the polar decomposition of $S$.
    
    (ii)$\implies$(i): If $\eta\in \dom(A^{3/2})$, then (ii) implies
    \begin{align*}
        \frac1t(S\eta-e^{-tB}S\eta)
        &=\frac1t(S\eta-Se^{-tA}\eta)\\
        &=\frac1t V(A^{1/2}\eta-e^{-tA}A^{1/2}\eta)
        \longrightarrow VA^{3/2}\eta=SA\eta.
    \end{align*}
    Thus $S\eta\in \dom(B)$ and $BS\eta=SA\eta$.

    (i)$\implies$(ii): Let $\eta\in\dom(A^{3/2})$ and set $u(t)=Se^{-tA}\eta$. By spectral calculus and (i), $u(t)\in\dom(B)$ and
    \begin{equation*}
        u'(t)=-SAe^{-tA}\eta=-Bu(t),
        \qquad u(0)=S\eta.
    \end{equation*}
    Uniqueness for this evolution equation gives $u(t)=e^{-tB}S\eta$. Since $\dom(A^{3/2})$ is a core for $A^{1/2}$, approximation in the graph norm of $A^{1/2}$ extends the identity to every $\eta\in\dom(A^{1/2})$.
\end{proof}

We will next collect some consequences of the geometric Ricci condition. For that purpose, let us fix some notation. Denote by $E$ the trace-preserving conditional expectation onto the fixed-point space of $(e^{-tL}|_M)_{t\geq 0}$, which is given by $E(x)=\text{SOT-}\lim_{t\to\infty}e^{-tL}(x)$ for $x\in M$. In particular, $E(x)=\tau(x)1$ if $\ker L=\IC 1$.
\begin{definition}[Quantum relative entropy and Fisher information]
The quantum relative entropy is defined by
\begin{equation*}
    D(\rho\Vert \sigma)=\begin{cases}\tau(\rho(\log\rho-\log\sigma))&\text{if } s(\rho)\leq s(\sigma),\\ \infty&\text{otherwise}\end{cases}
\end{equation*}
for $\rho,\sigma\in L^1_+(M,\tau)$ with $\tau(\rho)=\tau(\sigma)=1$, where $s(\rho)$ denotes the support projection and the expression is interpreted in the extended sense. The quantum Fisher information is defined by
\begin{equation*}
    \cI(\rho)=\langle \bar\delta(\rho),\bar\delta(\log\rho)\rangle
\end{equation*}
for $\rho\in \dom(\bar\delta)\cap M_{++}$ with $\tau(\rho)=1$, where $M_{++}$ denotes the positive invertible elements of $M$.    
\end{definition}

A function $\Lambda\colon \mathbb B(\mathcal H)_+\times \mathbb B(\mathcal H)_+\to \mathbb B(\mathcal H)_+$ is called an operator mean \cite{KA80} if it satisfies the following four properties:
\begin{itemize}
    \item If $A_1,A_2,B_1,B_2\in\mathbb B(\mathcal H)_+$ with $A_1\leq A_2$ and $B_1\leq B_2$, then $\Lambda( A_1, B_1)\leq\Lambda(A_2,B_2)$.
    \item If $A,B,C\in\mathbb B(\mathcal H)_+$, then $C^\ast \Lambda(A,B)C\leq \Lambda(C^\ast A C,C^\ast B C)$.
    \item If $A_n\searrow A$ and $B_n\searrow B$, then $\Lambda(A_n,B_n)\searrow \Lambda(A,B)$.
    \item $\Lambda(1,1)=1$.
\end{itemize}
For $x\in M$ we define $L_x,R_x\in \mathbb B(\cH)$ by $L_x \eta=x\eta$ and $R_x\eta=\eta x$. If $\Lambda$ is an operator mean, we say that $(e^{-tL})_{t\geq 0}$ satisfies the gradient estimate $\mathrm{GE}(K,\infty)$ if
\begin{equation*}
    \langle \bar\delta(e^{-tL}x),\Lambda(L_\rho,R_\rho)\bar\delta(e^{-tL}x)\rangle\leq e^{-2Kt}\langle \bar\delta(x),\Lambda(L_{e^{-tL}\rho},R_{e^{-tL}\rho})\bar\delta(x)\rangle
\end{equation*}
for $\rho\in M_+$, $x\in\dom(\bar\delta)$ and $t\geq0$.

If $M$ is commutative and $L$ is the generator of a diffusion semigroup, then the gradient estimate $\mathrm{GE}(K,\infty)$ reduces to the classical Bakry--Émery bound
\begin{equation*}
    \Gamma(e^{-tL}f)\leq e^{-2Kt}e^{-tL}\Gamma(f),
\end{equation*}
independently of the choice of the operator mean $\Lambda$. In general, the gradient estimate $\mathrm{GE}(K,\infty)$ depends on the choice of the operator mean. 

The following proposition records some consequences of the geometric
Ricci condition. The first notable advantage of the geometric Ricci condition over other noncommutative Ricci curvature notions is that it is stable under amplification. Moreover, it implies the gradient
estimate $\mathrm{GE}(K,\infty)$ for every operator mean. When the curvature lower bound is
positive, these estimates yield a modified logarithmic Sobolev inequality,
which also holds after amplification. 

We include the proof for the sake of exposition; see also \cite{BGJ2022,BGJ2023,MWZ2024}.

\begin{proposition}\label{gric_consequences}
Suppose that $L$ satisfies $\GRic(K)$ for some $K\in\mathbb R$, and write
$P_t=e^{-tL}$.
\begin{enumerate}[(a)]
    \item $L\otimes\id_N$ satisfies $\GRic(K)$ on $M\bar\otimes N$
    for every finite tracial von Neumann algebra $(N,\tau_N)$.

    \item $(P_t)_{t\geq 0}$ satisfies the gradient estimate
    $\mathrm{GE}(K,\infty)$ for every operator mean.

    \item If $K>0$, then $L$ satisfies the modified logarithmic
    Sobolev inequality
    \begin{equation*}
        2K D(\rho\Vert E(\rho))\leq \cI(\rho),
        \qquad
        \rho\in\dom(\bar\delta)\cap M_{++},\quad \tau(\rho)=1.
    \end{equation*}
\end{enumerate}
In particular, if $K>0$, then $L$ satisfies the complete modified
logarithmic Sobolev inequality with the same constant.
\end{proposition}

\begin{proof}
(a) For $L\otimes\id_N$, one can take the extension algebra
$\widehat M\bar\otimes N$, the bimodule $\cH\otimes L^2(N)$, the derivation
$\delta\otimes\id_N$, the Markov generator $\widehat L\otimes\id_N$,
and the Ricci operator $\Ric\otimes\id_N$. The intertwining identity
and the lower bound are preserved, so $\GRic(K)$ still holds.

\medskip

(b) We work on $L^2(\widehat M)$, extending $\Ric$ by $K I$ on
$\cH^\perp$. This preserves its lower bound and bimodularity, and
does not alter the intertwining identity on gradient vectors.
The left and right multiplication operators are also understood
on $L^2(\widehat M)$. Write
\begin{equation*}
    \widehat P_t=e^{-t\widehat L},
    \qquad
    T_t=e^{-t(\widehat L+\Ric)}.
\end{equation*}
By $\GRic(K)$ and the Lie--Trotter product formula,
\begin{equation*}
    \bar\delta P_t x=T_t\bar\delta x,
    \qquad
    T_t=\operatorname*{s-lim}_{n\to\infty}
    \bigl(\widehat P_{t/n}e^{-t\Ric/n}\bigr)^n.
\end{equation*}
It therefore suffices to show that
\begin{equation*}
    \widehat P_s\Lambda(L_\rho,R_\rho)\widehat P_s
    \leq \Lambda(L_{P_s\rho},R_{P_s\rho})
\end{equation*}
and
\begin{equation*}
    e^{-s\Ric}\Lambda(L_\rho,R_\rho)e^{-s\Ric}
    \leq e^{-2Ks}\Lambda(L_\rho,R_\rho)
\end{equation*}
for every $\rho\in M_+$ and $s\geq 0$.

The second inequality follows from bimodularity and the bound
$\Ric\geq K I$: the operator $e^{-s\Ric}$ commutes with
$\Lambda(L_\rho,R_\rho)$ and satisfies
$0\leq e^{-s\Ric}\leq e^{-Ks}I$.

For the first inequality, initially let $\eta\in\widehat M$.
By the Kadison--Schwarz inequality, symmetry of $\widehat P_s$,
and the extension property $\widehat P_s|_M=P_s$, we have
\begin{align*}
    \langle \widehat P_s\eta,R_\rho\widehat P_s\eta\rangle
    &=\widehat\tau\bigl((\widehat P_s\eta)^*(\widehat P_s\eta)\rho\bigr)\\
    &\leq \widehat\tau\bigl(\widehat P_s(\eta^*\eta)\rho\bigr)\\
    &=\widehat\tau\bigl(\eta^*\eta P_s\rho\bigr)\\
    &=\langle \eta,R_{P_s\rho}\eta\rangle.
\end{align*}
By approximation, this holds for every $\eta\in L^2(\widehat M)$.
Hence
\begin{equation*}
    \widehat P_sR_\rho\widehat P_s\leq R_{P_s\rho}.
\end{equation*}
An analogous argument gives
$\widehat P_sL_\rho\widehat P_s\leq L_{P_s\rho}$.
The transformer inequality and monotonicity of operator means
therefore imply
\begin{align*}
    \widehat P_s\Lambda(L_\rho,R_\rho)\widehat P_s
    &\leq
    \Lambda\bigl(\widehat P_sL_\rho\widehat P_s,
                 \widehat P_sR_\rho\widehat P_s\bigr)\\
    &\leq \Lambda(L_{P_s\rho},R_{P_s\rho}).
\end{align*}
This proves the first inequality. Iterating these two estimates
and passing to the strong limit in the Lie--Trotter formula yields
\begin{equation}\label{eq:gric_weighted_intertwining}
    T_t\Lambda(L_\rho,R_\rho)T_t
    \leq e^{-2Kt}\Lambda(L_{P_t\rho},R_{P_t\rho}).
\end{equation}
Evaluating this inequality at $\bar\delta x$ and using
$\bar\delta P_t x=T_t\bar\delta x$ gives
$\mathrm{GE}(K,\infty)$.

\medskip

(c) Assume $K>0$ and let
$\rho\in\dom(\bar\delta)\cap M_{++}$ with $\tau(\rho)=1$.
Take $\Lambda$ to be the logarithmic operator mean, and set
\begin{equation*}
    \rho_t=P_t\rho,
    \qquad
    \widehat\rho_t
    =\Lambda(L_{\rho_t},R_{\rho_t})
    =\int_0^1 L_{\rho_t}^{\,s}R_{\rho_t}^{\,1-s}\,ds,
    \qquad
    \widehat\rho=\widehat\rho_0.
\end{equation*}
By \eqref{eq:gric_weighted_intertwining},
\begin{equation*}
    T_t\widehat\rho T_t\leq e^{-2Kt}\widehat\rho_t.
\end{equation*}
Since $\rho\geq\varepsilon 1$ for some $\varepsilon>0$,
we also have $\rho_t\geq\varepsilon 1$ and
$\widehat\rho_t\geq\varepsilon I$ for all $t\geq 0$.
Thus, with
$U=\widehat\rho_t^{-1/2}T_t\widehat\rho^{1/2}$, the preceding inequality
gives $UU^*\leq e^{-2Kt}I$, and hence $U^*U\leq e^{-2Kt}I$.
Consequently,
\begin{equation*}
    T_t\widehat\rho_t^{-1}T_t
    \leq e^{-2Kt}\widehat\rho^{-1}.
\end{equation*}

The noncommutative chain rule for $\bar\delta$ gives
\begin{equation*}
    \bar\delta(\log\rho_t)
    =\widehat\rho_t^{-1}\bar\delta(\rho_t).
\end{equation*}
Using the intertwining identity, we obtain
\begin{align*}
    \cI(\rho_t)
    &=\langle \bar\delta(\rho_t),
              \widehat\rho_t^{-1}\bar\delta(\rho_t)\rangle\\
    &=\langle \bar\delta(\rho),
              T_t\widehat\rho_t^{-1}T_t\bar\delta(\rho)\rangle\\
    &\leq e^{-2Kt}
        \langle \bar\delta(\rho),
                \widehat\rho^{-1}\bar\delta(\rho)\rangle\\
    &=e^{-2Kt}\cI(\rho).
\end{align*}
Finally, $\rho_t\to E(\rho)$ in $L^2(M)$ as $t\to\infty$.
Since
$\varepsilon 1\leq\rho_t\leq\|\rho\|_\infty 1$,
it follows that $D(\rho_t\Vert E(\rho))\to 0$.
The de Bruijn identity therefore yields
\begin{equation*}
    D(\rho\Vert E(\rho))
    =\int_0^\infty \cI(\rho_t)\,dt
    \leq \cI(\rho)\int_0^\infty e^{-2Kt}\,dt
    =\frac{1}{2K}\cI(\rho).
\end{equation*}
Applying this to $L\otimes\id_N$ by (a), with fixed-point
conditional expectation $E\otimes\id_N$, gives the complete
modified logarithmic Sobolev inequality.
\end{proof}

The modified logarithmic Sobolev inequality also gives a concentration bound for the trace $\tau$. Concentration estimates of this kind were obtained by Gao, Junge and LaRacuente~\cite[Section~6]{GJL20}, allowing for a non-trivial fixed-point algebra. See also Gao, Junge, LaRacuente and Li~\cite[Theorem~5.12 and Corollary~5.15]{GJLL25}. We give the short proof in the ergodic case, keeping track of the constant. In our setting, Voiculescu's free Poincaré inequality~\cite{Voipub} ensures that $\ker\Delta=\IC1$.

The formulation of the result relies on the notion of gradient form or carré du champ. For $x\in\dom(\bar\delta)\cap M$, let $\Gamma(x)\in L^1(M)_+$ be the \emph{gradient form} determined by
\begin{equation*}
    \tau(\Gamma(x)\rho)
    =\langle\bar\delta x,R_\rho\bar\delta x\rangle,
    \qquad \rho\in M_+.
\end{equation*}
By reality, $\langle\bar\delta x,L_\rho\bar\delta x\rangle=\tau(\Gamma(x^\ast)\rho)$, which equals $\tau(\Gamma(x)\rho)$ for self-adjoint $x$.

\begin{corollary}
    If $L$ satisfies $\GRic(K)$ for $K>0$, $\ker L=\IC1$ and $x=x^\ast\in\dom(\bar\delta)\cap M$ with $\tau(x)=0$ and $\norm{\Gamma(x)}_\infty\leq\ell^2$ for some $\ell>0$, then
    \begin{equation*}
        \tau(1_{[r,\infty)}(x))\leq\exp\left(-\frac{Kr^2}{2\ell^2}\right),\qquad r>0.
    \end{equation*}
\end{corollary}
\begin{proof}
    For $s>0$ let $\rho_s=\frac{e^{sx}}{\tau(e^{sx})}$. By the chain rule, $\rho_s\in\dom(\bar\delta)$ and
    \begin{equation*}
        \bar\delta(\rho_s)=\frac{s}{\tau(e^{sx})}\int_0^1e^{srx}\bar\delta(x)e^{(1-r)sx}\,dr
        =s\int_0^1\rho_s^r\bar\delta(x)\rho_s^{1-r}\,dr.
    \end{equation*}
    Since the logarithmic operator mean satisfies
    \begin{equation*}
        \Lambda(L_\sigma,R_\sigma)
        =\int_0^1L_\sigma^rR_\sigma^{1-r}\,dr
        \leq\frac12(L_\sigma+R_\sigma),\qquad \sigma\in M_+,
    \end{equation*}
    we obtain
    \begin{align*}
        \cI(\rho_s)&=\langle\bar\delta(\rho_s),\bar\delta(sx)\rangle\\
        &=s^2\langle\Lambda(L_{\rho_s},R_{\rho_s})\bar\delta(x),\bar\delta(x)\rangle\\
        &\leq\frac{s^2}{2}\langle(L_{\rho_s}+R_{\rho_s})\bar\delta(x),\bar\delta(x)\rangle\\
        &=s^2\tau(\Gamma(x)\rho_s)\\
        &\leq s^2\ell^2.
    \end{align*}
    Set $f(s)=\log\tau(e^{sx})$. Then $f'(s)=\frac{\tau(xe^{sx})}{\tau(e^{sx})}$, and the modified logarithmic Sobolev inequality gives
    \begin{equation*}
        \frac{d}{ds}\left(\frac{f(s)}s\right)
        =\frac{sf'(s)-f(s)}{s^2}
        =\frac{D(\rho_s\Vert1)}{s^2}
        \leq\frac{\ell^2}{2K}.
    \end{equation*}
    Since $f(0)=f'(0)=0$, integration yields
    \begin{equation*}
        \frac{f(s)}s
        =\lim_{\epsilon\downarrow0}\int_\epsilon^s
            \frac{d}{dr}\left(\frac{f(r)}r\right)\,dr
        \leq\frac{\ell^2s}{2K}.
    \end{equation*}
    Hence $\tau(e^{sx})\leq\exp(\ell^2s^2/(2K))$. By Markov's inequality,
    \begin{equation*}
        \tau(1_{[r,\infty)}(x))
        \leq\frac{\tau(e^{sx})}{e^{sr}}
        \leq\exp\left(\frac{\ell^2s^2}{2K}-sr\right).
    \end{equation*}
    Choosing $s=Kr/\ell^2$ proves the assertion.
\end{proof}

\section{Shlyakhtenko's operator-valued free Gaussian construction}
\label{sec:free Gaussian_construction}

In~\cite{ShlyakA}, Shlyakhtenko introduced an operator-valued free Gaussian construction which generalizes Voiculescu's free Gaussian functor~\cite{Voic83}. In the tracial setting, it realizes a symmetric Hilbert $M$-$M$ bimodule as the first homogeneous component of the $L^2$-space of a larger tracial von Neumann algebra. We recall the construction and apply it to a finite direct sum of coarse correspondences. This will provide the extension algebra needed for the geometric Ricci condition.

Let $(M,\tau)$ be a finite von Neumann algebra equipped with a
faithful normal tracial state. Let $\cH$ be a Hilbert
$M$-$M$ bimodule and let $\cJ\colon\cH\to\cH$ be an anti-unitary
involution satisfying
\begin{equation*}
    \cJ(x\eta y)=y^*(\cJ\eta)x^*,
    \qquad x,y\in M,\quad \eta\in\cH.
\end{equation*}
The pair $(\cH,\cJ)$ is called a \emph{symmetric} $M$-$M$ bimodule. Note that this is exactly the condition on the range bimodule of a real derivation.

The full Fock bimodule over $\mathcal H$ is
\begin{equation*}
    \cF({_M\cH_M})
    =L^2(M,\tau)\oplus
      \bigoplus_{m=1}^{\infty}\cH^{\otimes_\tau m},
\end{equation*}
where $\otimes_\tau$ denotes the relative tensor product over $M$.

We call $\eta\in\cH$ \emph{left bounded} if the map
$x\Omega_\tau\mapsto\eta x$, initially defined for $x\in M$,
extends to a bounded operator from $L^2(M,\tau)$ to $\cH$.
For such a vector, the left creation operator $a^*(\eta)$ on
$\cF({_M\cH_M})$ is determined by
\begin{align*}
    a^*(\eta)(x\Omega_\tau)
    &=\eta x,
    &&x\in M,\\
    a^*(\eta)\zeta
    &=\eta\otimes_\tau\zeta,
    &&\zeta\in\cH^{\otimes_\tau m},\quad m\geq 1.
\end{align*}
The corresponding annihilation and field operators are
\begin{equation*}
    a(\eta)=a^*(\eta)^*,
    \qquad
    s(\eta)=a^*(\eta)+a(\eta).
\end{equation*}
The algebra $M$ acts on the Fock bimodule by left multiplication
on each homogeneous component. We define
\begin{equation*}
    \widehat M
    =\Gamma({_M\cH_M},\cJ)
    :=M\vee
      \{s(\eta):\eta\in\cH\text{ left bounded},\
                  \cJ\eta=\eta\}^{\prime\prime}.
\end{equation*}

The vacuum vector
\begin{equation*}
    \Omega_{\widehat\tau}
    =(\Omega_\tau,0,0,\ldots)
\end{equation*}
is cyclic and separating for $\widehat M$, and its vector state
$\widehat\tau$ is a faithful normal tracial state extending $\tau$.
Consequently, there is a canonical identification
\begin{equation*}
    L^2(\widehat M,\widehat\tau)
    \cong \cF({_M\cH_M})
\end{equation*}
as Hilbert $M$-$M$ bimodules. In particular,
$\cH\subset L^2(\widehat M,\widehat\tau)$, and the adjoint operation
on this subspace agrees with $\cJ$.

We now specialize to the coarse correspondence with finite
multiplicity. This is the bimodule in which the free difference
quotients take their values. Let $d\geq 1$ and set $\cH=L^2(M)\otimes L^2(M)\otimes\mathbb C^d$,
with the outer $M$-$M$ bimodule actions and the real structure
\begin{equation*}
    \cJ(a\Omega_\tau\otimes b\Omega_\tau\otimes e_j)
    =b^*\Omega_\tau\otimes a^*\Omega_\tau\otimes e_j,
    \qquad a,b\in M,\quad 1\leq j\leq d,
\end{equation*}
extended anti-linearly. Here $(e_1,\ldots,e_d)$ is the standard
basis of $\mathbb C^d$. Set
\begin{equation*}
    \varepsilon_j
    =\Omega_\tau\otimes\Omega_\tau\otimes e_j,
    \qquad
    s_j=s(\varepsilon_j).
\end{equation*}
Since the vectors $\varepsilon_1,\ldots,\varepsilon_d$ generate
$\cH$ as a Hilbert $M$-$M$ bimodule, the corresponding algebra is
\begin{equation*}
    \widehat M=W^*(M,s_1,\ldots,s_d).
\end{equation*}
By Shlyakhtenko's construction~\cite{ShlyakA},
$(s_1,\ldots,s_d)$ is a standard free Gaussian family free from $M$.
Thus, as tracial von Neumann algebras containing $M$,
\begin{equation}\label{eq:coarse_free_product}
    (\widehat M,\widehat\tau)
    \cong (M,\tau)*(W^\ast(s_1,\dots,s_d),\widehat\tau)\cong (M,\tau)\ast
          \bigl(L(\mathbb F_d),\tau_{\mathbb F_d}\bigr).
\end{equation}
Under the canonical Fock-space identification, the first
homogeneous component is given by
\begin{equation}\label{eq:first_chaos_identification}
    a\Omega_\tau\otimes b\Omega_\tau\otimes e_j
    \longleftrightarrow
    a s_j b\,\Omega_{\widehat\tau},
    \qquad a,b\in M,\quad 1\leq j\leq d.
\end{equation}

\section{The geometric Ricci condition for free difference quotients}
In this section, we describe the setting given by closable free difference quotients, more precisely when the conjugate variables are \emph{Lipschitz} in the sense introduced by Dabrowski~\cite{Dab14}. We consider a finite self-adjoint tuple $X=(x_1,\ldots,x_d)\in\mathcal M_{\mathrm{sa}}^d$ in a tracial von Neumann algebra $(\mathcal M,\tau)$, and we set $M=W^*(x_1,\ldots,x_d)$ and $M_0=\mathbb C\langle x_1,\ldots,x_d\rangle$. Whenever the free difference quotients are considered, the tuple is always assumed algebraically free.
\begin{definition}[Partial free difference quotients]
The \emph{partial free difference quotients} are defined as the derivations
\begin{equation*}
\partial_i:M_0\to L^2(M)\bar\otimes L^2(M^{op}),
\end{equation*}
which are determined on the generators by
\(
\partial_i(x_j)=\delta_{ij}(1\otimes1).
\)

We recall that the free difference quotients are \emph{real} derivations: for every $x\in M_0$,
\begin{equation*}
\partial_i(x^*)=(\partial_i(x))^\dagger,
\end{equation*}
where $(a\otimes b)^\dagger:=b^*\otimes a^*$.
\end{definition}

\begin{remark}\label{real}
Suppose that each $\partial_i$ is closable, viewed as an unbounded operator
\(
L^2(M)\to L^2(M)\bar\otimes L^2(M^{op}),
\)
and denote by $\bar\partial_i$ its closure. The row operator $\partial=(\partial_1,\ldots,\partial_d)$ on $M_0$ is also closable; throughout the paper, $\bar\partial$ denotes its closure. Thus $M_0$ is a core for $\bar\partial$, and
\begin{equation*}
\dom(\bar\partial)\subseteq\bigcap_{i=1}^d\dom(\bar\partial_i),
\qquad
\bar\partial x=(\bar\partial_1x,\ldots,\bar\partial_dx),
\quad x\in\dom(\bar\partial).
\end{equation*}
The real property of the free difference quotients then gives, by the usual double-adjoint argument, that $\dom(\bar\partial)$ is $\ast$-stable and
\begin{equation}\label{adjunc}
\bar\partial_i(x^*)=(\bar\partial_i(x))^\dagger,
\qquad x\in\dom(\bar\partial).
\end{equation}
\end{remark}

\begin{definition}[{Conjugate variables and free Fisher information,
    Voiculescu~\cite[Definition~6.1]{Voic}}]
    If $1\otimes1\in\dom(\partial_i^\ast)$ for every
    $1\leq i\leq d$, the elements
    \begin{equation*}
        \xi_i:=\partial_i^\ast(1\otimes1)\in L^2(M),
        \qquad 1\leq i\leq d,
    \end{equation*}
    are called the \emph{conjugate variables} of
    $(x_1,\ldots,x_d)$. In this case, we define the
    \emph{free Fisher information} by
    \begin{equation*}
        \Phi^\ast(x_1,\ldots,x_d)
        :=
        \sum_{i=1}^d\norm{\xi_i}_2^2.
    \end{equation*}
    Otherwise, we set $\Phi^\ast(x_1,\ldots,x_d)=+\infty$.
\end{definition}
\begin{definition}[{Dabrowski~\cite[Definition~1]{Dab14}}]\label{lip}
Let $M=W^*(x_1,\ldots,x_d)$ be equipped with a faithful normal tracial state $\tau$. We say that the tuple $(x_1,\ldots,x_d)$ satisfies the \emph{Lipschitz conjugate variable condition} whenever:
\begin{enumerate}
\item the partial free difference quotients $\partial_i$ are densely defined and closable,
\item the conjugate variables $\xi_i:=\partial_i^*(1\otimes1)$ exist in $L^2(M)$ for every $i=1,\ldots,d$, belong to $\dom(\bar\partial)$, and satisfy
\begin{align*}
\bar\partial_j\partial_i^*(1\otimes1)
&\in M\bar\otimes M^{op}
\subset L^2(M\bar\otimes M^{op})\\
&\cong L^2(M)\bar\otimes L^2(M^{op})
\cong L^2(M)\bar\otimes L^2(M)
\end{align*}
for every $i,j=1,\ldots,d$.
\end{enumerate}
\end{definition}
 
Suppose that $X=(x_1,\dots,x_d)$ admits Lipschitz conjugate variables $\xi_1,\dots,\xi_d$. We write $\Delta:=\partial^\ast\bar \partial$ for the generator of the Dirichlet form associated to the pair $(\partial, X)$.

As before, let $\widehat M$ be the free Gaussian algebra over the direct sum of the coarse correspondence
$\cH=(L^2(M)\otimes L^2(M))^{\oplus d}$.
Since $\widehat M\cong M\ast L(\mathbb F_d)$, there exists a Markov
generator $\widehat L$ in $L^2(\widehat M,\widehat\tau)$ such that
\begin{align*}
    &e^{-t\widehat L}
    \bigl(y_1s_{j_1}\cdots y_m s_{j_m}y_{m+1}
          \Omega_{\widehat\tau}\bigr)=
    e^{-t\Delta}(y_1)s_{j_1}\cdots
    e^{-t\Delta}(y_m)s_{j_m}
    e^{-t\Delta}(y_{m+1})\Omega_{\widehat\tau},
\end{align*}
for $m\geq 1$, $j_1,\ldots,j_m\in\{1,\ldots,d\}$, and
$y_1,\ldots,y_{m+1}\in M$ satisfying
$\tau(y_k)=0$ for $2\leq k\leq m$.
The semigroup $(e^{-t\widehat L})_{t\geq 0}$ is the $L^2$-implementation
of the free product semigroup $e^{-t\Delta}\ast\mathrm{id}$.

In particular, under the canonical identification
$L^2(\widehat M,\widehat\tau)\cong\cF({_M\cH_M})$, we have
\begin{equation*}
    e^{-t\widehat L}|_{\cH}
    =e^{-t\Delta}\otimes e^{-t\Delta}
       \otimes\mathrm{id}_{\IC^d}.
\end{equation*}
With the notation
$\Delta^\otimes
=\overline{\Delta\otimes\mathrm{id}
          +\mathrm{id}\otimes\Delta}$,
this can be rewritten as
\begin{equation*}
    e^{-t\widehat L}|_{\cH}
    =e^{-t(\Delta^\otimes\otimes\mathrm{id}_{\IC^d})}.
\end{equation*}

\begin{proposition}[{Dabrowski's almost-commutation~\cite[Lemma~19]{Dab14}}]\label{almostcom}
    If $x\in \dom(\Delta^{3/2})$, then $\bar\partial_i(x)\in\dom(\Delta^{\otimes})$ and
    \begin{equation*}
        \bar\partial_i (\Delta(x))=\Delta^\otimes(\bar\partial_i(x))+\sum_{j=1}^d \bar\partial_j(x)\#(\bar\partial_i \xi_j)
    \end{equation*}
    for $i\in \{1,\dots,d\}$.
\end{proposition}
Following Diez~\cite{DiezObata}, we say that $x_1,\ldots,x_d$
satisfy $\mathrm{CD}(K,\infty)$ if the noncommutative Jacobian
of their conjugate variables
is bounded below by $K$ in the $C^*$-order, that is,
\begin{equation*}
    \mathscr J\xi
    :=(\bar\partial_j\xi_i)_{i,j=1}^d
    \geq K I_d
    \qquad\text{in }
    M_d(M\bar\otimes M^{\mathrm{op}}).
\end{equation*}

The following corollary shows that this condition gives a
geometric Ricci bound for the free difference quotient Laplacian.

\begin{corollary}
If $x_1,\ldots,x_d$ satisfy $\mathrm{CD}(K,\infty)$,
then $\Delta$ satisfies $\GRic(K)$.
\end{corollary}

\begin{proof}
As we have seen above, the subspace
$\cH=L^2(M)\otimes L^2(M)\otimes\IC^d$
reduces $\widehat L$, and
\begin{equation*}
    \widehat L|_{\cH}
    =\Delta^\otimes\otimes\id_{\IC^d}.
\end{equation*}
Moreover, since $\xi_1,\ldots,\xi_d$ are Lipschitz conjugate
variables, we have
$\bar\partial_i\xi_j\in M\bar\otimes M^{\mathrm{op}}$.
Hence the operator $\Ric$ on $\cH$ given by
\begin{equation*}
    \Ric(\eta\otimes\ket{j})
    =\sum_{i=1}^d
      \eta\#(\bar\partial_i\xi_j)\otimes\ket{i},
    \qquad
    \eta\in L^2(M)\otimes L^2(M),\quad 1\leq j\leq d,
\end{equation*}
is a bounded $M$-bimodule map.
With our convention for $\mathscr J\xi$, this is precisely
its right action on row vectors. Since this action is a unital
$*$-anti-representation, it preserves positivity; see~\cite[Proposition~2.18]{DiezObata}.
The curvature-dimension condition $\mathrm{CD}(K,\infty)$
therefore implies
\begin{equation*}
    \Ric\geq K I_{\cH}.
\end{equation*}

By Proposition~\ref{almostcom}, if
$x\in\dom(\Delta^{3/2})$, then
\begin{equation*}
    \bar\partial x
    \in\dom(\Delta^\otimes\otimes\id_{\IC^d})
\end{equation*}
and
\begin{equation*}
    \bar\partial(\Delta x)
    =\bigl(\Delta^\otimes\otimes\id_{\IC^d}+\Ric\bigr)
       \bar\partial x.
\end{equation*}
The operator
$\Delta^\otimes\otimes\id_{\IC^d}+\Ric$
is self-adjoint and bounded below.
Lemma~\ref{lem:intertwining_semigroups} therefore gives
\begin{equation*}
    \bar\partial e^{-t\Delta}
    =e^{-t(\Delta^\otimes\otimes\id_{\IC^d}+\Ric)}
       \bar\partial
\end{equation*}
on $\dom(\bar\partial)$ for all $t\geq 0$.

Finally, extend $\Ric$ to $L^2(\widehat M,\widehat\tau)$ by setting
$\Ric=K I$ on $\cH^\perp$. Since
\begin{equation*}
    e^{-t\widehat L}|_{\cH}
    =e^{-t(\Delta^\otimes\otimes\id_{\IC^d})},
\end{equation*}
the Lie--Trotter product formula yields
\begin{equation*}
    \bar\partial e^{-t\Delta}
    =e^{-t(\widehat L+\Ric)}\bar\partial
\end{equation*}
on $\dom(\bar\partial)$ for all $t\geq 0$.
This proves $\GRic(K)$.
\end{proof}

In particular, if $K>0$, Proposition~\ref{gric_consequences} gives, for every finite tracial von Neumann algebra $B$,
\begin{equation*}
    2K D\bigl(\rho\Vert 1\otimes(\tau\otimes\id_B)(\rho)\bigr)
    \leq \cI_{\Delta\otimes\id_B}(\rho)
\end{equation*}
for every positive invertible density $\rho$ in the form domain of $\Delta\otimes\id_B$. Indeed, the fixed-point algebra is $1\otimes B$. Taking $B=M_m(\IC)$ gives the matrix-valued inequality for every $m\geq1$.

For two such generators with curvature bounds $K_1,K_2>0$, the product semigroup satisfies the complete modified logarithmic Sobolev inequality with constant $2\min\{K_1,K_2\}$. Indeed, let $E_i$ be the partial trace in the $i$th factor, leaving an arbitrary auxiliary algebra $B$ unchanged. By the chain rule and monotonicity of relative entropy,
\begin{align*}
    D(\rho\Vert E_1E_2\rho)
    &=D(\rho\Vert E_1\rho)+D(E_1\rho\Vert E_1E_2\rho)\\
    &\leq D(\rho\Vert E_1\rho)+D(\rho\Vert E_2\rho).
\end{align*}
Applying the amplified modified logarithmic Sobolev inequality to each term gives the assertion, since the two Fisher informations add.

We conclude by relating the curvature-dimension condition
for free difference quotients to the geodesic convexity
of the entropy. To this end, we briefly recall the
construction of the noncommutative transport distance
introduced by the second-named author in~\cite{Wir18},
specialized to the differential calculus associated with
the free difference quotients.

Let $M=W^\ast(x_1,\ldots,x_d)$ and denote by
\begin{equation*}
    \mathcal D(M,\tau)
    =
    \{\rho\in L^1(M)_+\mid\tau(\rho)=1\}
\end{equation*}
the space of density operators on $M$. For
$\rho\in\mathcal D(M,\tau)$, let
\begin{equation*}
    \hat\rho
    =
    \Lambda_{\log}(L_\rho,R_\rho)
    =
    \int_0^1 L_\rho^sR_\rho^{1-s}\,ds
\end{equation*}
be the logarithmic mean of the left and right multiplication
operators on the coarse correspondence
$\cH=(L^2(M)\otimes L^2(M))^{\oplus d}$, defined by
joint spectral calculus.

The choice of the logarithmic mean is motivated by the
chain rule
\begin{equation*}
    \hat\rho\,\bar\partial(\log\rho)
    =
    \bar\partial\rho,
    \qquad
    \rho\in\dom(\bar\partial)\cap M_{++},
\end{equation*}
which we have already used in the proof of
Proposition~\ref{gric_consequences}. This is the
noncommutative counterpart of the identity
$\rho\nabla\log\rho=\nabla\rho$ underlying the
Wasserstein gradient flow formulation of the heat
equation.

Let now $
    \mathcal A_\Gamma
    =
    \{a\in\dom(\bar\partial)\cap M
    \mid \Gamma(a),\Gamma(a^\ast)\in M\}$,
where $\Gamma$ denotes the carr\'e du champ associated
with $\Delta=\partial^\ast\bar\partial$.
For $a\in\mathcal A_\Gamma$ and
$\rho\in\mathcal D(M,\tau)$, we set
\begin{equation*}
    \norm{\bar\partial a}_\rho^2
    =
    \norm{\hat\rho^{1/2}\bar\partial a}_2^2.
\end{equation*}
Since the logarithmic mean is dominated by the
arithmetic mean, we have
\begin{equation*}
    \norm{\bar\partial a}_\rho^2
    \leq
    \frac12\tau\bigl(
        (\Gamma(a)+\Gamma(a^\ast))\rho
    \bigr)
    <\infty.
\end{equation*}

The noncommutative transport distance admits the following
variational characterization; see~\cite[Remark~4.5,
Definition~4.12 and Corollary~4.23]{Wir18}.

\begin{definition}[Noncommutative Wasserstein distance]
    For $\rho,\sigma\in\mathcal D(M,\tau)$, we set
    \begin{equation*}
        \mathcal W(\rho,\sigma)^2
        =
        \inf_{(\rho_t),g}
        \int_0^1 g(t)^2\,dt,
    \end{equation*}
    where the infimum is taken over all weakly measurable
    curves $(\rho_t)_{t\in[0,1]}$ in $\mathcal D(M,\tau)$
    with $\rho_0=\rho$ and $\rho_1=\sigma$, and all
    nonnegative functions $g\in L^2([0,1])$ such that
    \begin{equation}\label{eq:admissible_wasserstein}
        \abs{\tau(a(\rho_t-\rho_s))}
        \leq
        \int_s^t g(r)\norm{\bar\partial a}_{\rho_r}\,dr
    \end{equation}
    for every $a\in\mathcal A_\Gamma$ and
    $0\leq s\leq t\leq1$.
    As usual, the infimum of the empty set is $+\infty$.
\end{definition}

We denote by $\operatorname{Ent}$ the entropy functional
on $\mathcal D(M,\tau)$ given by
\begin{equation*}
    \operatorname{Ent}(\rho)
    =
    \tau(\rho\log\rho)\in[0,\infty],
\end{equation*}
with the convention $0\log0=0$, and by
$\dom(\operatorname{Ent})$ its effective domain.

The following consequence of the geometric Ricci
condition identifies the semigroup generated by the
free Laplacian as the gradient flow of the entropy
with respect to $\mathcal W$.

\begin{proposition}[$\mathrm{EVI}_K$ under $\mathrm{CD}(K,\infty)$]
\label{prop:free_evi}
    Suppose that $x_1,\ldots,x_d$ admit Lipschitz
    conjugate variables and satisfy $\mathrm{CD}(K,\infty)$
    for some $K>0$. Let $\Delta=\partial^\ast\bar\partial$
    and $P_t=e^{-t\Delta}$.
    Then $(P_t)_{t\geq0}$ is the $\mathrm{EVI}_K$
    gradient flow of the entropy with respect to
    $\mathcal W$. More precisely, for every
    $\rho,\sigma\in\dom(\operatorname{Ent})$ with
    $\mathcal W(\rho,\sigma)<\infty$, one has
    \begin{equation}\label{eq:free_evi}
        \frac12\frac{d}{dt}
        \mathcal W(P_t\rho,\sigma)^2
        +\frac K2\mathcal W(P_t\rho,\sigma)^2
        +\operatorname{Ent}(P_t\rho)
        \leq\operatorname{Ent}(\sigma)
    \end{equation}
    for almost every $t>0$.
    \newline
    Moreover, any two elements of
    $\dom(\operatorname{Ent})$ at finite transport
    distance can be joined by a constant-speed
    $\mathcal W$-geodesic in $\dom(\operatorname{Ent})$.
    Along every such geodesic $(\rho_t)_{t\in[0,1]}$,
    one has
    \begin{equation*}
        \operatorname{Ent}(\rho_t)
        \leq
        (1-t)\operatorname{Ent}(\rho_0)
        +t\operatorname{Ent}(\rho_1)
        -\frac K2t(1-t)
        \mathcal W(\rho_0,\rho_1)^2,
        \qquad t\in[0,1].
    \end{equation*}
    Finally,
    \begin{equation}\label{eq:free_wasserstein_contraction}
        \mathcal W(P_t\rho,P_t\sigma)
        \leq e^{-Kt}\mathcal W(\rho,\sigma),
        \qquad
        \rho,\sigma\in\mathcal D(M,\tau),\quad t\geq0.
    \end{equation}
    The same is true for every matrix
    amplification.
\end{proposition}

\begin{proof}
    As shown above, the condition $\mathrm{CD}(K,\infty)$
    implies $\GRic(K)$ for $\Delta$. Thus
    Proposition~\ref{gric_consequences} gives the complete
    gradient estimate $\mathrm{CGE}(K,\infty)$ for every
    operator mean. The estimates extend from bounded
    positive elements to arbitrary densities by
    truncation and~\cite[Corollary~3.26]{Wir18}.
    In particular, the gradient estimates hold for both
    the arithmetic and the logarithmic means. Hence the
    logarithmic mean is regular by
    \cite[Proposition~6.12]{Wir18}.
    Moreover, the left and right actions of $M$ on the
    coarse correspondence are normal, so that the
    associated Dirichlet form is $\Gamma$-regular.
    Since $M$ is finitely generated, $L^1(M,\tau)$ is
    separable. The evolution variational inequality
    and the assertions concerning geodesics and
    $K$-convexity of the entropy therefore follow
    from~\cite[Theorem~7.12]{Wir18}.

    For completeness, we give the short proof of
    \eqref{eq:free_wasserstein_contraction}.
    Let $(\rho_r)_{r\in[0,1]}$ and $g\in L^2([0,1])_+$
    satisfy~\eqref{eq:admissible_wasserstein}, and fix
    $t\geq0$. The gradient estimate for the arithmetic
    mean implies that $P_t(\mathcal A_\Gamma)
    \subset\mathcal A_\Gamma$. Thus, by symmetry of
    $P_t$ and the gradient estimate for the logarithmic
    mean, we have
    \begin{align*}
        \abs{\tau(a(P_t\rho_v-P_t\rho_u))}
        &=
        \abs{\tau(P_t(a)(\rho_v-\rho_u))}\\
        &\leq
        \int_u^v
            g(r)\norm{\bar\partial P_t(a)}_{\rho_r}\,dr\\
        &\leq
        e^{-Kt}\int_u^v
            g(r)\norm{\bar\partial a}_{P_t\rho_r}\,dr
    \end{align*}
    for every $a\in\mathcal A_\Gamma$ and
    $0\leq u\leq v\leq1$. Consequently, the curve
    $(P_t\rho_r)_{r\in[0,1]}$ and the function
    $e^{-Kt}g$ satisfy~\eqref{eq:admissible_wasserstein}.
    Taking the infimum gives
    \eqref{eq:free_wasserstein_contraction}.

    Finally, by Proposition~\ref{gric_consequences},
    $\Delta\otimes\id_{M_m(\IC)}$ satisfies $\GRic(K)$
    on $M\bar\otimes M_m(\IC)$ for every $m\geq1$.
    The same argument therefore applies to
    $(P_t\otimes\id_{M_m(\IC)})_{t\geq0}$ with respect
    to the corresponding transport distance and the
    normalized trace $\tau\otimes\operatorname{tr}_m$.
\end{proof}
\section{Sobolev inequalities under \texorpdfstring{$\mathrm{CD}(K,\infty)$}{CD(K,infinity)}}
\label{sec:sobolev}

In this section, we follow the setup from the proof of \cite[Theorem 4.2]{Diez2026} (see also \cite[Section 2.1]{Dab14}). Let $M$ be a finite von Neumann algebra with faithful normal tracial state $\tau$. Let $x_1,\dots,x_d$ be self-adjoint generators of $M$ and assume that they have Lipschitz conjugate variables $\xi_1,\dots,\xi_d$ and satisfy $\mathrm{CD}(K,\infty)$ for $K>0$.

Let $N=\Gamma_0(L^2(\IR_+)\otimes \IR^d)$ and $S^{(j)}_t=s(1_{[0,t]}\otimes e_j)$ for $t\geq 0$ and $1\leq j\leq d$. Then $(S^{(1)}_t)_{t\geq 0},\dots,(S^{(d)}_t)_{t\geq 0}$ are free Brownian motions and $N=W^\ast(\{S^{(j)}_t\mid t\geq 0,\,1\leq j\leq d\})$. Let $\widetilde M$ be the tracial free product of $M$ and $N$. For $0\leq s<t$, set
\begin{equation*}
    \widetilde M_s
    =M\ast W^*(S_r^{(j)}:0\leq r\leq s,\ 1\leq j\leq d),
    \qquad S_{s,t}^{(j)}=S_t^{(j)}-S_s^{(j)}.
\end{equation*}
We use the filtration $(\widetilde M_s)_{s\geq0}$ and write $\varphi_t=e^{-t\Delta}$.

The free difference quotients extend to closable real derivations $\delta_j$ on the algebraic free product of $\IC\langle x_1,\dots,x_d\rangle$ and $\mathbb C\langle S^{(j)}_t\mid t\geq0,\,1\leq j\leq d\rangle$ with values in $L^2(\widetilde M)\otimes L^2(\widetilde M)$ such that $\delta_j(x)=\partial_j(x)$ for $x\in \mathbb C\langle x_1,\dots,x_d\rangle$ and $\delta_j(S^{(k)}_t)=0$. We let $\delta=(\delta_1,\dots,\delta_d)$ and $\widetilde \Delta=\delta^\ast\bar\delta$. The resulting quantum Markov semigroup $(\widetilde \varphi_t)_{t\geq 0}$ is given by $\widetilde \varphi_t=\varphi_t\ast \id_N$.

For $T>0$ let $\cB^a_{2,\widetilde \Delta}([0,T])$ be the completion of the simple adapted processes with values in $\dom(\widetilde \Delta)$ with respect to the norm
\begin{equation*}
    \norm{X}_{\cB^a_{2,\widetilde\Delta}([0,T])}=\left(\int_0^T (\norm{X_s}_2^2+\norm{\widetilde\Delta X_s}_2^2)\,ds\right)^{1/2}.
\end{equation*}

The following proposition collects the properties of the free stochastic differential equation used below.
\begin{equation*}
    dY_t=-\frac 1 2\widetilde \Delta Y_t\,dt+\sum_{j=1}^d \bar\delta_j Y_t\#dS^{(j)}_t.
\end{equation*}

\begin{proposition}\label{prop:properties_SDE}
    For $t\geq 0$ let $\widetilde \varphi_t=e^{-t\widetilde \Delta}$ and $\widetilde \varphi_t^\otimes=\widetilde \varphi_t\otimes \widetilde \varphi_t$.
    \begin{enumerate}[(a)]
        \item For every $\epsilon\in (0,1)$ and every $x\in \IC\langle x_1,\dots,x_d\rangle$ there exists an adapted process $(\Phi_t^\epsilon(x))_{t\geq 0}$ with $(\Phi_t^\epsilon(x))_{[0,T]}\in \cB^a_{2,\widetilde\Delta}([0,T])$ for all $T>0$ such that
        \begin{equation*}
            \Phi_t^\epsilon(x)=\widetilde\varphi_{t/2}(x)+(1-\epsilon)\sum_{j=1}^d \int_0^t \widetilde\varphi_{(t-s)/2}^{\otimes}(\bar\delta_j \Phi_s^\epsilon(x))\#d S^{(j)}_s,\qquad t\geq 0.
        \end{equation*}
        \item For every $\epsilon\in (0,1)$, $x\in M_0$ and $t>0$ one has
        \begin{align*}
            \norm{x}_2^2+((1-\epsilon)^2-1)\int_0^t \norm{\bar\delta \Phi_s^\epsilon(x)}_2^2\,ds&=\norm{\Phi_t^\epsilon(x)}_2^2,\\
            \norm{\bar\delta \Phi_t^\epsilon(x)}_2^2+K\int_0^t \norm{\bar\delta \Phi_s^\epsilon(x)}_2^2\,ds&\leq \norm{\bar\partial(x)}_2^2.
        \end{align*}
        \item For every $t\geq 0$ there exists a trace-preserving $\ast$-homomorphism $\Phi_t\colon M\to\widetilde M$ such that $\Phi_t^\epsilon(x)\to \Phi_t(x)$ in $L^2(\widetilde M)$ as $\epsilon\downarrow0$ for all $x\in \IC\langle x_1,\dots,x_d\rangle$.
        \item There exists a trace-preserving $\ast$-homomorphism $\Phi_\infty\colon M\to N$ such that $\Phi_t(x)\to \Phi_\infty(x)$ in the strong operator topology as $t\to\infty$ for all $x\in M$.
    \end{enumerate}
\end{proposition}
\begin{proof}
    (a) This follows from \cite[Theorems~11(ii) and~17]{Dab14}.

    (b) In the proof of \cite[Theorem 11]{Dab14}, it is shown (displayed equation below Equation (10)) that
    \begin{equation*}
        \norm{\Phi_T^\epsilon(x)}_2^2=\norm{x}_2^2+(1-\epsilon)^2\left\lVert\sum_{j=1}^d\int_0^T \bar\delta_j\Phi_t^\epsilon(x)\#dS^{(j)}_t\right\rVert_2^2-\int_0^T \norm{\bar\delta \Phi_t^\epsilon(x)}_2^2\,dt.
    \end{equation*}
    Now the first identity follows from the free It\^o isometry (see \cite[Eq. (3.19)]{KNPS12} or~\cite{BS} for example).

    The second estimate is shown in the proof of \cite[Theorem 4.2]{Diez2026} (displayed equation below Equation (17)).

    (c) This follows from \cite[Theorems~11(ii) and~17, and Propositions~23--24]{Dab14}.

    (d) This is shown in the proof of \cite[Theorem 4.2]{Diez2026}.
\end{proof}

Consider the Ornstein--Uhlenbeck semigroup $(\Gamma(e^{-t}))_{t\geq 0}$ on $N$. By \cite[Theorem 3.8]{BD01}, one can form the tracial free product $\id_M\ast \Gamma(e^{-t})$ and it is not hard to see that these maps form a tracially symmetric quantum Markov semigroup $(\widetilde\Psi_t)$ on $\widetilde M$. As before, we write $\widetilde\Psi_t^{\otimes}$ for $\widetilde\Psi_t\otimes\widetilde\Psi_t$.

Let $\widetilde L$ be the positive self-adjoint operator in $L^2(\widetilde M)$ such that $\widetilde\Psi_t(y)=e^{-t\widetilde L}y$ for $y\in\widetilde M$, and write $\Psi_t=\widetilde\Psi_t|_N$.

The next two lemmas describe the compatibility of the
Ornstein--Uhlenbeck semigroup with stochastic integration
and its intertwining relation with the extended free
difference quotients.

\begin{lemma}\label{lem:ou_increment}
    If $U\in L^2(\widetilde M_s)\otimes L^2(\widetilde M_s)$, $0\leq s<t$ and $1\leq j\leq d$, then, for every $r\geq0$,
    \begin{equation*}
        \widetilde\Psi_r(U\#S_{s,t}^{(j)})
        =e^{-r}\widetilde\Psi_r^\otimes(U)\#S_{s,t}^{(j)}.
    \end{equation*}
\end{lemma}
\begin{proof}
    The reduced-word decomposition shows that $\widetilde\Psi_r$ preserves $L^2(\widetilde M_s)$ and acts diagonally according to the total Brownian degree. It suffices to consider $U=x\otimes y$, where $x,y\in\widetilde M_s$ are finite sums of reduced words homogeneous of degrees $m,n$, respectively. Since $S_{s,t}^{(j)}$ is free from $\widetilde M_s$ and has degree $1$, the product $xS_{s,t}^{(j)}y$ has degree $m+n+1$. Therefore,
    \begin{align*}
        \widetilde\Psi_r(U\#S_{s,t}^{(j)})
        &=e^{-(m+n+1)r}xS_{s,t}^{(j)}y\\
        &=e^{-r}\widetilde\Psi_r^\otimes(U)\#S_{s,t}^{(j)}.
    \end{align*}
    The general case follows by density and the free It\^o isometry.
\end{proof}

\begin{lemma}\label{lem:intertwining_number_op}
    For $t\geq 0$ one has $e^{-t\widetilde L}(\dom \bar\delta_j)\subset \dom\bar\delta_j$ and $\bar\delta_j e^{-t\widetilde L}=(e^{-t\widetilde L}\otimes e^{-t\widetilde L})\bar\delta_j$ on $\dom(\bar\delta_j)$.
\end{lemma}
\begin{proof}
    Let $M_0=\IC\langle x_1,\dots,x_d\rangle$ and $N_0=\IC\langle S_t^{(j)}:t\geq0,\ 1\leq j\leq d\rangle$. The algebraic free product $M_0\ast N_0$ is a core for $\bar\delta_j$. On reduced words, $e^{-t\widetilde L}$ acts as the identity on the $M_0$-letters and as $\Gamma(e^{-t})$ on the $N_0$-letters. The derivation $\delta_j$ acts only on the $M_0$-letters. The product rule therefore gives
    \begin{equation*}
        \delta_j e^{-t\widetilde L}x
        =(e^{-t\widetilde L}\otimes e^{-t\widetilde L})\delta_jx,
        \qquad x\in M_0\ast N_0.
    \end{equation*}
    Both semigroups are bounded on the corresponding $L^2$-spaces. Then, approximation in the graph norm of $\bar\delta_j$ and using closedness of $\bar\delta_j$ give the domain inclusion and the asserted identity.
\end{proof}

Applying these identities to the regularized stochastic equation gives an estimate for the Ornstein--Uhlenbeck energy of the limiting embedding.

\begin{lemma}\label{lem:appl_Ito_formula}
    Let $x\in \IC\langle x_1,\dots,x_d\rangle$, $\epsilon\in (0,1)$ and let $Y_t^\epsilon=\Phi_t^\epsilon(x)$ for $t\geq 0$. For $s,T>0$ one has
    \begin{align*}
        \langle Y_T^\epsilon,\widetilde\Psi_s Y_T^\epsilon\rangle&=\norm{x}_2^2+((1-\epsilon)^2e^{-s}-1)\sum_{j=1}^d\int_0^T \langle \bar\delta_j Y_t^\epsilon,\widetilde\Psi_s^{\otimes}\bar\delta_j Y_t^\epsilon\rangle\,dt.
    \end{align*}
\end{lemma}
\begin{proof}
    By definition, $\widetilde \varphi_t$ and $\widetilde\Psi_s$ commute for all $s,t\geq 0$ and $\widetilde \Psi_{s/2}(x)=x$. Together with Lemmas~\ref{lem:ou_increment} and~\ref{lem:intertwining_number_op}, this implies
    \begin{align*}
        \widetilde\Psi_{s/2} Y_T^\epsilon&=\widetilde\varphi_{T/2}(\widetilde \Psi_{s/2}(x))+(1-\epsilon)e^{-s/2}\sum_{j=1}^d \int_0^T \widetilde\varphi_{(T-t)/2}^\otimes(\widetilde\Psi_{s/2}^\otimes(\bar\delta_j Y_t^\epsilon))\#dS^{(j)}_t\\
        &=\widetilde\varphi_{T/2}(x)+(1-\epsilon)e^{-s/2}\sum_{j=1}^d \int_0^T \widetilde\varphi_{(T-t)/2}^\otimes(\bar\delta_j \widetilde\Psi_{s/2}( Y_t^\epsilon))\#dS^{(j)}_t.
    \end{align*}
    The uniqueness of mild solutions of the SDE \cite[Theorems 11, 17]{Dab14} implies $\widetilde \Psi_{s/2}(Y_T^\epsilon)=\Phi_T^{\epsilon'}(x)$ for $\epsilon^\prime=1-(1-\epsilon)e^{-s/2}$. Now the claim follows from Proposition~\ref{prop:properties_SDE} (b) and another application of Lemma~\ref{lem:intertwining_number_op}.
\end{proof}

\begin{lemma}\label{lem:bound_energy_number_op}
    For $x\in\dom(\bar\partial)$ one has $\Phi_\infty(x)\in\dom(\widetilde L^{1/2})$ and
    \begin{equation*}
        \norm{\widetilde L^{1/2}\Phi_\infty(x)}_2^2\leq \frac 1 K \norm{\bar\partial(x)}_2^2.
    \end{equation*}
\end{lemma}
\begin{proof}
    First let $x\in M_0$, and set $Y_t^\epsilon=\Phi_t^\epsilon(x)$ and $\widetilde L^{\otimes}=\overline{\widetilde L\otimes 1+1\otimes \widetilde L}$. Note that $e^{-t\widetilde L^{\otimes}}=e^{-t\widetilde L}\otimes e^{-t\widetilde L}$.
    
    For $s>0$ let $f_s(n)=\frac 1 s(1-e^{-sn})$ on $\IN_0$. From Lemma~\ref{lem:appl_Ito_formula} we deduce
    \begin{align*}
        \langle Y_T^\epsilon,f_s(\widetilde L)Y_T^\epsilon\rangle&=\sum_{j=1}^d\int_0^T \left\langle \bar\delta_j Y_t^\epsilon,\left((1-\epsilon)^2f_s(\widetilde L^\otimes+1)-f_s(\widetilde L^\otimes)\right)\bar\delta_j Y_t^\epsilon\right\rangle\,dt.
    \end{align*}
    Since
    \begin{equation*}
        (1-\epsilon)^2f_s(n+1)-f_s(n)
        \leq f_s(n+1)-f_s(n)
        =e^{-sn}\frac{1-e^{-s}}s\leq1,
    \end{equation*}
    functional calculus gives $(1-\epsilon)^2f_s(\widetilde L^\otimes+1)-f_s(\widetilde L^\otimes)\leq I$. Thus
    \begin{equation*}
         \langle Y_T^\epsilon,f_s(\widetilde L) Y_T^\epsilon\rangle\leq \int_0^T \norm{\bar\delta Y_t^\epsilon}_2^2\,dt.
    \end{equation*}
    It follows from Proposition~\ref{prop:properties_SDE}(b) that
    \begin{equation*}
        \langle Y_T^\epsilon,f_s(\widetilde L) Y_T^\epsilon\rangle\leq\frac 1K \norm{\bar\partial(x)}_2^2.
    \end{equation*}
    Taking $\epsilon\downarrow0$ and then $T\to\infty$ is justified by boundedness of $f_s(\widetilde L)$. Monotone convergence in the spectral theorem as $s\downarrow0$ gives the assertion for $x\in M_0$.

    For general $x\in\dom(\bar\partial)$, choose $x_n\in M_0$ converging to $x$ in the form norm. The preceding estimate, applied to $x_n-x_m$, shows that $(\widetilde L^{1/2}\Phi_\infty(x_n))_n$ is Cauchy in $L^2$. Since $\Phi_\infty$ extends isometrically to $L^2(M)$, closedness of $\widetilde L^{1/2}$ gives the assertion.
\end{proof}

We can now transfer the Sobolev and logarithmic Sobolev inequalities on the free Gaussian algebra to the free difference quotient form.

\begin{theorem}[Sobolev inequality]\label{thm:sobolev}
    There exists a universal constant $C_{\mathrm{sc}}>0$ such that if $x_1,\dots,x_d$ satisfy $\mathrm{CD}(K,\infty)$ for some $K>0$, then
    \begin{equation*}
        KC_{\mathrm{sc}}\norm{x}_3^2\leq \norm{\bar\partial(x)}_2^2,\qquad x\in \mathbb C\langle x_1,\dots,x_d\rangle,\,\tau(x)=0.
    \end{equation*}
\end{theorem}
\begin{proof}
    The Sobolev inequality for free Gaussian algebras~\cite{Bozejko} states that
    \begin{equation*}
        C_{\mathrm{sc}}\norm{y}_3^2\leq \norm{\widetilde L^{1/2}y}_2^2,\qquad y\in \dom(\widetilde L^{1/2})\cap N,\,\tau(y)=0
    \end{equation*}
    with a constant $C_{\mathrm{sc}}>0$.
    
    Now let $x\in \IC\langle x_1,\dots,x_d\rangle$ with $\tau(x)=0$ and note that $\Phi_\infty$ preserves all $L^p$ norms. Thus we get from Lemma~\ref{lem:bound_energy_number_op} that
    \begin{equation*}
        \norm{x}_3^2=\norm{\Phi_\infty(x)}_3^2\leq \frac 1{C_{\mathrm{sc}}}\norm{\widetilde L^{1/2} \Phi_\infty(x)}_2^2\leq \frac 1{K C_{\mathrm{sc}}}\norm{\bar\partial(x)}_2^2.\qedhere
    \end{equation*}
\end{proof}

The same energy comparison gives a logarithmic Sobolev inequality in the sense of Gross.

\begin{theorem}[Logarithmic Sobolev inequality]\label{thm:gross_lsi}
    Let $K>0$ and suppose that $x_1,\dots,x_d$ satisfy
    $\mathrm{CD}(K,\infty)$. Then
    \begin{equation*}
        K\tau(x^2\log\abs{x})
        \leq \norm{\bar\partial(x)}_2^2
    \end{equation*}
    for every $x=x^\ast\in\mathbb C\langle x_1,\dots,x_d\rangle$
    with $\tau(x^2)=1$.
\end{theorem}

\begin{proof}
    Let $x=x^\ast\in\mathbb C\langle x_1,\dots,x_d\rangle$
    with $\tau(x^2)=1$. By Lemma~\ref{lem:bound_energy_number_op},
    $\Phi_\infty(x)\in\dom(\widetilde L^{1/2})\cap N$ and
    \begin{equation*}
        \norm{\widetilde L^{1/2}\Phi_\infty(x)}_2^2\leq\frac1K\norm{\bar\partial(x)}_2^2.
    \end{equation*}
    Since $\Phi_\infty$ is a trace-preserving
    $\ast$-homomorphism, $\Phi_\infty(x)$ is self-adjoint
    and $\tau(\Phi_\infty(x)^2)=1$. Biane's free logarithmic
    Sobolev inequality~\cite{Biane1997} therefore gives
    \begin{align*}
        \tau(x^2\log\abs{x})
        &=
        \tau\bigl(
            \Phi_\infty(x)^2\log\abs{\Phi_\infty(x)}
        \bigr)\\
        &\leq
        \norm{\widetilde L^{1/2}\Phi_\infty(x)}_2^2\\
        &\leq
        \frac1K\norm{\bar\partial(x)}_2^2.
        \qedhere
    \end{align*}
\end{proof}

\begin{remark}
    For $h\in L^1(M)_+$, let
    \begin{equation*}
        \operatorname{Ent}_\tau(h)
        :=
        \tau(h\log h)-\tau(h)\log\tau(h),
    \end{equation*}
    with the convention $0\log0=0$. By approximation in
    the form norm and lower semicontinuity of the entropy,
    the preceding inequality extends to
    \begin{equation*}
        2K\tau(\rho\log\rho)
        \leq
        4\norm{\bar\partial(\sqrt\rho)}_2^2,
        \qquad
        \rho\in L^1(M)_+,\quad
        \tau(\rho)=1,\quad
        \sqrt\rho\in\dom(\bar\partial).
    \end{equation*}
\end{remark}

Set $P_t=e^{-t\Delta}$. The corresponding hypercontractive estimate follows from the tracial Gross argument; see~\cite{gross,OZ1999}.

\begin{corollary}[Hypercontractivity]
\label{cor:free_hypercontractivity}
    Under the same assumptions, for $1<p\leq q<\infty$
    and $t\geq0$,
    \begin{equation*}
        \norm{P_tf}_q\leq\norm{f}_p,
        \qquad f\in L^p(M),
    \end{equation*}
    whenever $q-1\leq(p-1)e^{2Kt}$.
\end{corollary}
 
The preceding hypercontractive estimate and the spectral gap bound yield a family of Beckner inequalities~\cite{Beckner}. For positive elements, the case $p=1$ is the Poincar\'e inequality, while the limit $p\uparrow2$ gives the logarithmic Sobolev inequality. The spectral gap bound $C_P(X)\leq1/K$ was obtained in~\cite[Theorem~2.20]{DiezObata}.

\begin{proposition}[Beckner inequalities]\label{prop:beckner}
    Suppose that $x_1,\dots,x_d$ satisfy
    $\mathrm{CD}(K,\infty)$ for some $K>0$.
    Then, for every $1\leq p<2$,
    \begin{equation}\label{eq:beckner}
        \frac{K}{2-p}
        (\norm{x}_2^2-\norm{x}_p^2)
        \leq
        \norm{\bar\partial(x)}_2^2,
        \qquad x\in\dom(\bar\partial).
    \end{equation}
\end{proposition}

\begin{proof}
    Let $1<p<2$ and set $t_p=-\frac{\log(p-1)}{2K}$.
    By Corollary~\ref{cor:free_hypercontractivity},
    $\norm{P_{t_p}(x)}_2\leq\norm{x}_p$.
    Moreover, the spectral gap estimate gives
    \begin{equation*}
        \norm{\bar\partial(P_s(x))}_2^2
        \leq
        e^{-2Ks}\norm{\bar\partial(x)}_2^2,
        \qquad s\geq0.
    \end{equation*}
    Hence
    \begin{align*}
        \norm{x}_2^2-\norm{x}_p^2
        &\leq
        \norm{x}_2^2-\norm{P_{t_p}(x)}_2^2\\
        &=
        2\int_0^{t_p}
            \norm{\bar\partial(P_s(x))}_2^2\,ds\\
        &\leq
        2\norm{\bar\partial(x)}_2^2
        \int_0^{t_p}e^{-2Ks}\,ds\\
        &=
        \frac{1-e^{-2Kt_p}}{K}
        \norm{\bar\partial(x)}_2^2\\
        &=
        \frac{2-p}{K}\norm{\bar\partial(x)}_2^2.
    \end{align*}
    The case $p=1$ follows by letting $p\downarrow1$.
\end{proof}
\begin{remark}
For the free Gaussian and $q$-Gaussian number operators, the same argument gives these inequalities with $K=1$, using Biane's hypercontractivity theorem~\cite{Biane1997} and the spectral gap of the number operator. The constant $1$ is optimal, as follows by applying the inequality to $1+\epsilon y$ with $y$ a nonzero self-adjoint first-chaos element and letting $\epsilon\to0$. It is independent of the deformation parameter $q\in(-1,1)$ and also of the dimension. These inequalities therefore also hold for countably many generators.
\end{remark}
\section{Haagerup inequalities and ultracontractivity}\label{sec:haagerup}

In this section, we prove that the semigroup generated by
$\Delta$ is ultracontractive under $\mathrm{CD}(K,\infty)$
with $K>0$. This complements the hypercontractivity obtained
in the preceding section. The proof combines the Haagerup
inequality on the free Brownian algebra with the Gaussian energy
comparison. The short-time upper bounds have the same exponent $3/2$
as those for free Gaussian algebras and, more generally,
$q$-Gaussian algebras with $-1<q<1$; see~\cite{BS,Bozejko}.
As a consequence, we obtain a Haagerup inequality for the
eigenspaces of $\Delta$. In particular, every $L^2$-eigenvector
of $\Delta$ is bounded.

Throughout this section, we retain the setting and regularity
assumptions of the preceding section and assume that
$x_1,\dots,x_d$ satisfy $\mathrm{CD}(K,\infty)$ with $K>0$.
We write $P_t=e^{-t\Delta}$ and recall that
$\widetilde\Psi_t=\id_M\ast\Gamma(e^{-t})$ is the semigroup on
$\widetilde M=M\ast N$ with positive generator $\widetilde L$.
Its restriction $\Psi_t$ to $N$ is the free Ornstein--Uhlenbeck
semigroup, and $\widetilde L$ restricts to the number operator
on $L^2(N)$.

The trace-preserving $\ast$-homomorphism
$\Phi_\infty\colon M\to N$ satisfies
\begin{equation}\label{energy-semi}
    \norm{\widetilde L^{1/2}\Phi_\infty(x)}_2^2
    \leq
    \frac1K\norm{\bar\partial(x)}_2^2,
    \qquad x\in\dom(\bar\partial).
\end{equation}
Here $\Phi_\infty$ also denotes its isometric extensions to
$L^1(M)$ and $L^2(M)$. The estimate extends from the polynomial
core to $\dom(\bar\partial)$ by approximation in the form norm
and closedness of $\widetilde L^{1/2}$.

For $k\geq0$, let
\begin{equation*}
    \mathcal H_k
    =
    \ker(\widetilde L-k\id)\cap L^2(N),
\end{equation*}
and let $\mathcal Q_k$ be the orthogonal projection from
$L^2(N)$ onto $\mathcal H_k$. Thus $\mathcal H_k$ is the
$k$th homogeneous Wigner chaos and
\begin{equation*}
    L^2(N)=\bigoplus_{k=0}^\infty\mathcal H_k,
    \qquad
    \Psi_t(y)=e^{-kt}y,
    \quad y\in\mathcal H_k.
\end{equation*}
We refer to~\cite{BS} for the construction of this
decomposition.

\begin{proposition}[{Haagerup inequality~\cite[Theorem~5.3.4]{BS}}]
\label{haagerup}
    For every $k\geq0$ and $y\in\mathcal H_k$, one has
    $y\in N$ and
    \begin{equation}\label{semihaagerup}
        \norm{y}\leq(k+1)\norm{y}_2.
    \end{equation}
\end{proposition}

Here and below, $\norm{\cdot}$ denotes the operator norm.
For $t>0$ and $y\in L^2(N)$, the preceding inequality gives
\begin{align*}
    \sum_{k=0}^\infty e^{-kt}\norm{\mathcal Q_k y}
    &\leq
    \sum_{k=0}^\infty
        (k+1)e^{-kt}\norm{\mathcal Q_k y}_2\\
    &\leq
    \left(
        \sum_{k=0}^\infty(k+1)^2e^{-2kt}
    \right)^{1/2}\norm{y}_2\\
    &=
    \left(
        \frac{1+e^{-2t}}{(1-e^{-2t})^3}
    \right)^{1/2}\norm{y}_2.
\end{align*}
Consequently, the chaos expansion of $\Psi_t(y)$ converges
in operator norm. By symmetry and $L^1$--$L^\infty$ duality, for every $x\in N$, we have
\begin{align*}
    \norm{\Psi_t(x)}_2
    &=
    \sup_{\substack{y\in L^2(N)\\ \norm{y}_2\leq1}}
        \abs{\tau(y^\ast\Psi_t(x))}\\
    &=
    \sup_{\substack{y\in L^2(N)\\ \norm{y}_2\leq1}}
        \abs{\tau(\Psi_t(y)^\ast x)}\\
    &\leq
    \norm{\Psi_t}_{L^2(N)\to N}\norm{x}_1.
\end{align*}
Thus $\Psi_t$ extends to a bounded operator from $L^1(N)$
to $L^2(N)$. Taking the supremum over $\norm{x}_1\leq1$
in the second equality and applying duality gives
\begin{equation}\label{haagerup-smoo}
    \norm{\Psi_t}_{L^1(N)\to L^2(N)}
    =
    \norm{\Psi_t}_{L^2(N)\to N}
    \leq
    \left(
        \frac{1+e^{-2t}}{(1-e^{-2t})^3}
    \right)^{1/2},
    \qquad t>0.
\end{equation}

We next transfer this estimate to the Dirichlet form
associated with $\Delta$. This gives a super-Poincar\'e
inequality and a corresponding Nash inequality.
Super-Poincar\'e inequalities were introduced by
Wang~\cite{Wang} in the study of the essential spectrum
of symmetric diffusion generators.

\begin{proposition}[Super-Poincar\'e inequality]
\label{super-poincare}
    For every $x\in\dom(\bar\partial)$ and $0<s<1$,
    \begin{equation}\label{suppoinc}
        \norm{x}_2^2
        \leq
        \frac{s}{K}\norm{\bar\partial(x)}_2^2
        +\frac{2-s}{s^3}\norm{x}_1^2.
    \end{equation}
    If $\norm{x}_2^2\geq8\norm{x}_1^2$, then
    \begin{equation}\label{nash}
        \norm{x}_2^{8/3}
        \leq
        \frac{8}{3K}
        \norm{\bar\partial(x)}_2^2\norm{x}_1^{2/3}.
    \end{equation}
    Consequently, we have the following Nash inequality
    \begin{equation}\label{nash-free}
        \norm{x}_2^{8/3}
        \leq
        \frac83
        \left(
            \frac1K\norm{\bar\partial(x)}_2^2+\norm{x}_2^2
        \right)
        \norm{x}_1^{2/3},
        \qquad x\in\dom(\bar\partial).
    \end{equation}
\end{proposition}
\begin{proof}
    Let $x\in\dom(\bar\partial)$ and set
    $y=\Phi_\infty(x)$. The chaos decomposition gives
    \begin{equation*}
        \sum_{k=0}^\infty k\norm{\mathcal Q_k y}_2^2
        =\norm{\widetilde L^{1/2}y}_2^2.
    \end{equation*}
    Since $1-e^{-2kt}\leq k(1-e^{-2t})$ for $k\geq0$
    and $t>0$, \eqref{haagerup-smoo} and \eqref{energy-semi}
    imply
    \begin{align*}
        \norm{x}_2^2
        &=\norm{y}_2^2\\
        &=
        \sum_{k=0}^\infty
            (1-e^{-2kt})\norm{\mathcal Q_k y}_2^2
        +\norm{\Psi_t(y)}_2^2\\
        &\leq
        (1-e^{-2t})\sum_{k=0}^\infty k\norm{\mathcal Q_k y}_2^2
        +\norm{\Psi_t(y)}_2^2\\
        &\leq
        (1-e^{-2t})\norm{\widetilde L^{1/2}y}_2^2
        +
        \frac{1+e^{-2t}}{(1-e^{-2t})^3}\norm{y}_1^2\\
        &\leq
        \frac{1-e^{-2t}}{K}\norm{\bar\partial(x)}_2^2
        +
        \frac{1+e^{-2t}}{(1-e^{-2t})^3}\norm{x}_1^2.
    \end{align*}
    Here we used that $\Phi_\infty$ preserves the $L^1$
    and $L^2$ norms. Taking $s=1-e^{-2t}$ proves
    \eqref{suppoinc}. Letting $s\uparrow1$ shows that
    the estimate also holds for $s=1$.

    To obtain the Nash inequalities, we may assume that
    $x\ne0$. Using $2-s\leq2$ and rearranging
    \eqref{suppoinc}, we obtain
    \begin{equation*}
        \frac1K\norm{\bar\partial(x)}_2^2
        \geq
        \frac{\norm{x}_2^2}{s}
        -
        \frac{2\norm{x}_1^2}{s^4},
        \qquad 0<s\leq1.
    \end{equation*}
    The expression on the right is maximized over $s>0$ at
    \begin{equation*}
        s=
        \left(
            \frac{8\norm{x}_1^2}{\norm{x}_2^2}
        \right)^{1/3}
        =
        2\left(
            \frac{\norm{x}_1^2}{\norm{x}_2^2}
        \right)^{1/3}.
    \end{equation*}
    This choice belongs to $(0,1]$ precisely when
    $\norm{x}_2^2\geq8\norm{x}_1^2$. Under this assumption,
    we have
    \begin{equation*}
        \frac{2\norm{x}_1^2}{s^3}
        =
        \frac14\norm{x}_2^2,
    \end{equation*}
    and hence
    \begin{equation*}
        \frac1K\norm{\bar\partial(x)}_2^2
        \geq
        \frac{3}{4s}\norm{x}_2^2
        =
        \frac38
        \frac{\norm{x}_2^{8/3}}{\norm{x}_1^{2/3}}.
    \end{equation*}
    This proves \eqref{nash}.

    If instead $\norm{x}_2^2\leq8\norm{x}_1^2$, then
    \begin{equation*}
        \norm{x}_2^{8/3}
        =
        \norm{x}_2^2
        \bigl(\norm{x}_2^2\bigr)^{1/3}
        \leq
        2\norm{x}_2^2\norm{x}_1^{2/3}.
    \end{equation*}
    Combining the two cases and using $2\leq8/3$ gives
    \eqref{nash-free}.
\end{proof}

The Nash inequality implies ultracontractivity of
$(P_t)_{t\geq0}$, with constants independent of
the number of generators.

\begin{theorem}[Ultracontractivity]
\label{ultracontractivity}
    For every $t>0$,
    \begin{equation}\label{ultracontr}
        \norm{P_t}_{L^1(M)\to L^2(M)}
        =
        \norm{P_t}_{L^2(M)\to M}
        \leq
        \max\left\{
            2\sqrt2,\frac{8}{(Kt)^{3/2}}
        \right\}.
    \end{equation}
    Consequently,
    \begin{equation}\label{ultracontrac-semi}
        \norm{P_t}_{L^1(M)\to M}
        \leq
        \max\left\{
            8,\frac{512}{(Kt)^3}
        \right\}.
    \end{equation}
\end{theorem}

\begin{proof}
    Let $f\in L^2(M)$ with $\norm{f}_1=1$, and set
    $u(t)=\norm{P_t(f)}_2^2$. Spectral calculus gives
    $P_t(f)\in\dom(\bar\partial)$ and
    \begin{equation*}
        u'(t)
        =
        -2\norm{\bar\partial(P_t(f))}_2^2,
        \qquad t>0.
    \end{equation*}
        
    In particular, $u$ is decreasing. Moreover,
    $\norm{P_t(f)}_1\leq1$ by $L^1$-contractivity.
    Thus, whenever $u(t)>8$, we have
    \begin{equation*}
        \norm{P_t(f)}_2^2
        >8
        \geq8\norm{P_t(f)}_1^2,
    \end{equation*}
    so \eqref{nash} gives
    \begin{align*}
        u(t)^{4/3}
        &\leq
        \frac{8}{3K}
        \norm{\bar\partial(P_t(f))}_2^2
        \norm{P_t(f)}_1^{2/3}\\
        &\leq
        \frac{8}{3K}
        \norm{\bar\partial(P_t(f))}_2^2\\
        &=
        -\frac{4}{3K}u'(t).
    \end{align*}
    Consequently,
    \begin{equation*}
        \frac{d}{dt}u(t)^{-1/3}
        =
        -\frac13u(t)^{-4/3}u'(t)
        \geq\frac K4
    \end{equation*}
    whenever $u(t)>8$.

    Fix $t>0$ such that $u(t)>8$. Since $u$ is decreasing,
    we have $u(s)>8$ for every $0<s<t$. Integrating over
    $(\varepsilon,t)$, we obtain
    \begin{equation*}
        u(t)^{-1/3}
        \geq
        u(\varepsilon)^{-1/3}
        +\frac K4(t-\varepsilon).
    \end{equation*}
    Letting $\varepsilon\downarrow0$ and using continuity
    at $0$ gives
    \begin{equation*}
        u(t)^{-1/3}
        \geq
        u(0)^{-1/3}+\frac{Kt}{4}
        \geq\frac{Kt}{4},
    \end{equation*}
    and hence
    \begin{equation*}
        u(t)
        \leq
        \left(\frac4{Kt}\right)^3
        =
        \frac{64}{(Kt)^3}.
    \end{equation*}
    Combining this with the case $u(t)\leq8$, we conclude
    that, for every $t>0$,
    \begin{equation*}
        \norm{P_t(f)}_2^2
        \leq
        \max\left\{
            8,\frac{64}{(Kt)^3}
        \right\}.
    \end{equation*}
    Homogeneity and density give the $L^1(M)\to L^2(M)$
    estimate. By symmetry and duality,
    \begin{equation*}
        \norm{P_t}_{L^1(M)\to L^2(M)}
        =
        \norm{P_t}_{L^2(M)\to M}
        \leq
        \max\left\{
            2\sqrt2,\frac{8}{(Kt)^{3/2}}
        \right\}.
    \end{equation*}

    Finally, the semigroup property yields
    \begin{align*}
        \norm{P_t}_{L^1(M)\to M}
        &\leq
        \norm{P_{t/2}}_{L^2(M)\to M}
        \norm{P_{t/2}}_{L^1(M)\to L^2(M)}\\
        &\leq
        \left(
            \max\left\{
                2\sqrt2,\frac{8}{(Kt/2)^{3/2}}
            \right\}
        \right)^2\\
        &=
        \max\left\{
            8,\frac{512}{(Kt)^3}
        \right\}.
        \qedhere
    \end{align*}
\end{proof}

Applying this estimate to eigenvectors gives a Haagerup
inequality for the eigenspaces of $\Delta$.

\begin{corollary}[Haagerup inequality]
\label{haagerup-eigen}
    For every $\lambda\geq0$ and
    $x\in\ker(\Delta-\lambda\id)$, one has $x\in M$ and
    \begin{equation}\label{haagerup-eig}
        \norm{x}
        \leq
        8e\left(1+\frac{\lambda}{K}\right)^{3/2}
        \norm{x}_2.
    \end{equation}
\end{corollary}

\begin{proof}
    Since $P_t(x)=e^{-\lambda t}x$,
    Theorem~\ref{ultracontractivity} implies that
    $x\in M$. Taking $t=(K+\lambda)^{-1}$, we have
    $Kt\leq1$ and $e^{\lambda t}\leq e$. Therefore,
    \begin{align*}
        \norm{x}
        &=e^{\lambda t}\norm{P_t(x)}\\
        &\leq
        \frac{8e^{\lambda t}}{(Kt)^{3/2}}\norm{x}_2\\
        &\leq
        8e\left(1+\frac{\lambda}{K}\right)^{3/2}
        \norm{x}_2.
        \qedhere
    \end{align*}
\end{proof}
\begin{remark}\label{rem:sobolev-ultracontractivity}
    The Nash inequality and the ultracontractive estimates
    can also be deduced from the Sobolev inequality in
    Theorem~\ref{thm:sobolev}. Indeed, applying that inequality to
    $x-\tau(x)1$ and using form approximation gives
    \begin{equation*}
        \norm{x}_3^2
        \lesssim
        \frac1K\norm{\bar\partial(x)}_2^2+\norm{x}_2^2,
        \qquad x\in\dom(\bar\partial).
    \end{equation*}
    Together with the interpolation inequality
    $\norm{x}_2\leq\norm{x}_1^{1/4}\norm{x}_3^{3/4}$,
    this yields
    \begin{equation*}
        \norm{x}_2^{8/3}
        \lesssim
        \left(
            \frac1K\norm{\bar\partial(x)}_2^2+\norm{x}_2^2
        \right)\norm{x}_1^{2/3}.
    \end{equation*}
    Moreover, the noncommutative Varopoulos theorem
    of Xiong~\cite[Theorem~5.1]{Xiong2017}, applied to
    $I+K^{-1}\Delta$, gives the short-time estimates
    \begin{equation*}
        \norm{P_t}_{L^2(M)\to M}
        \lesssim(Kt)^{-3/2},
        \qquad
        \norm{P_t}_{L^1(M)\to M}
        \lesssim(Kt)^{-3},
        \qquad 0<Kt\leq1.
    \end{equation*}
    Indeed, in Xiong's notation, $q=\nu=3$ gives
    $\nu(1/2-1/q)=1/2$. Thus the $L^3$ Sobolev inequality above
    gives the $L^1$ to $L^\infty$ exponent $3$ directly, and
    $\norm{P_t}_{2\to\infty}^2\leq\norm{P_{2t}}_{1\to\infty}$
    gives the exponent $3/2$.
    Contractivity gives uniform bounds for $Kt\geq1$.
    All constants are moreover independent of the number
    of generators.
\end{remark}
\section{Dixmier averaging property}\label{sec:dixmier}

In~\cite{AJW26}, it was shown that the $q$-Gaussian
$C^\ast$-algebras with at least two generators have the
Dixmier averaging property. In particular, they are simple
and have a unique tracial state. The proof combines the
rapid decay estimate provided by the Bo\.zejko--Haagerup
inequality~\cite{Bozejko} with a spectral gap estimate for the conjugation
action on $L^2_0(M,\tau)$.

More precisely, the latter amounts to the existence of a
\emph{non-$\Gamma$ set} in the sense of
Peterson~\cite[Definition~3.1]{Peterson2009}, that is, a finite
set $F\subset M$ for which there exists $C>0$ such that
\begin{equation*}
    \norm{\xi}_2^2
    \leq C\sum_{x\in F}\norm{x\xi-\xi x}_2^2,
    \qquad
    \xi\in L^2(M,\tau),\quad \langle\xi,1\rangle=0.
\end{equation*}

As already noted there, the spectral gap estimate holds more generally for any self-adjoint $d$-tuple with $d\geq2$ and Lipschitz conjugate variables~\cite[Theorem~3.8]{AJW26}. Here we show that the rapid decay property can be replaced by ultracontractivity of the semigroup generated by the free Laplacian, so that the Dixmier averaging property holds for all such tuples that satisfy $\mathrm{CD}(K,\infty)$ for some $K>0$.

We first control the Laplacian of the iterates of a fixed
averaging map.

\begin{lemma}\label{lem:bound_Laplacian}
    Suppose that $x_1,\dots,x_d$ admit Lipschitz conjugate variables. Let $u_j=e^{ix_j}$ for $1\leq j\leq d$ and $u_j=e^{-ix_{j-d}}$ for $d+1\leq j\leq 2d$, and let
    \begin{equation*}
        T\colon C^\ast(1,x_1,\dots,x_d)\to C^\ast(1,x_1,\dots,x_d),\,y\mapsto \frac1  2y+\frac 1{4d}\sum_{j=1}^{2d}u_j y u_j^\ast.
    \end{equation*}
    For every $y\in \IC\langle x_1,\dots,x_d\rangle$ and
    $n\geq0$, one has $T^ny\in\dom(\Delta)$ and
    $\Delta T^ny\in M$. Moreover, there exists $C_y>0$ such that
    \begin{equation*}
        \norm{\Delta T^ny}\leq C_y (n+1)^2.
    \end{equation*}
\end{lemma}
\begin{proof}
    Recall that Lipschitz conjugate variables are bounded;
    see~\cite[Proposition~2.14]{DiezObata}. In the formulas below,
    we write $\id\otimes\tau\otimes\id$ for the following map, which is contractive for the projective tensor norm:
\begin{equation*}
    (\id\otimes\tau\otimes\id)(a\otimes b\otimes c)
    =a\tau(b)c.
\end{equation*}

    By the adjoint formula~\cite[Corollary~4.4]{Voic}, we have
    \begin{equation*}
        \partial_j^\ast \partial_j y=\partial_j y\#\xi_j-(\id\otimes\tau\otimes\id)(\partial_j\otimes\id+\id\otimes\partial_j)\partial_j(y)
    \end{equation*}
    for $y\in \IC\langle x_1,\dots,x_d\rangle$.
    
    Write $\partial_{j,j}$ for $(\partial_j\otimes \id)\partial_j$ and note that 
    \begin{equation*}
        (\id\otimes\partial_j)\partial_j y=\partial_{j,j}(y^\ast)^\dagger,
    \end{equation*}
    where the involution $^\dagger$ on $M^{\odot 3}$ is defined by $(a\otimes b\otimes c)^\dagger=c^\ast\otimes b^\ast\otimes a^\ast$.

    We have
    \begin{equation*}
        \norm{\partial_j y\#\xi_j}\leq \norm{\partial_j y}_\pi\norm{\xi_j}
    \end{equation*}
    and
    \begin{equation*}
        \norm{(\id\otimes\tau\otimes\id)(\partial_{j,j}y+(\partial_{j,j} (y^\ast))^\dagger)}\leq \norm{\partial_{j,j}y+(\partial_{j,j} (y^\ast))^\dagger}_\pi,
    \end{equation*}
    where $\norm\cdot_\pi$ denotes the projective tensor product norm. Thus
    \begin{equation*}
        \norm{\Delta y}\leq \sum_{j=1}^d \left(\norm{\partial_j y}_\pi\norm{\xi_j}+\norm{\partial_{j,j}(y)}_\pi+\norm{\partial_{j,j}(y^\ast)}_\pi\right),
    \end{equation*}
    where we used that $^\dagger$ is an isometry for $\norm\cdot_\pi$.
    
    By the product rule,
    \begin{align*}
        \norm{\partial_j(y_1\cdots y_l)}_{\pi}\leq \sum_{k=1}^l \norm{\partial_j y_k}_\pi\prod_{m\neq k}\norm{y_m}.
    \end{align*}
    Moreover, for $y_1,y_2\in \IC\langle x_1,\dots,x_d\rangle$ let $\partial_j y_1=\sum_{k=1}^m a_k\otimes b_k$ and $\partial_j y_2=\sum_{l=1}^m c_l\otimes d_l$. Two applications of the product rule give
    \begin{align*}
        \partial_{j,j}(y_1 y_2)&=\sum_l(\partial_j\otimes \id)(y_1 c_l\otimes d_l)+\sum_k (\partial_j\otimes \id)(a_k\otimes b_k y_2)\\
        &=\sum_{k,l}a_k\otimes b_k c_l \otimes d_l+(y_1\otimes 1\otimes 1)\partial_{j,j} y_2+(\partial_{j,j} y_1)(1\otimes 1\otimes y_2).
    \end{align*}
    Taking the infimum over all tensor product decompositions of $\partial_j y_1$ and $\partial_j y_2$, we obtain
    \begin{equation*}
        \norm{\partial_{j,j}(y_1 y_2)}_\pi\leq \norm{y_1}\norm{\partial_{j,j}y_2}_\pi+\norm{\partial_{j,j}y_1}_\pi\norm{y_2}+\norm{\partial_j y_1}_\pi \norm{\partial_j y_2}_\pi.
    \end{equation*}
    It follows by induction that
    \begin{equation*}
        \norm{\partial_{j,j}(y_1 \dots y_l)}_\pi\leq \sum_{k=1}^l \norm{\partial_{j,j}y_k}_\pi\prod_{m\neq k}\norm{y_m}+\sum_{k<m}\norm{\partial_j y_k}_\pi\norm{\partial_j y_m}_\pi\prod_{i\neq m,k}\norm{y_i}.
    \end{equation*}
    The second-order free difference quotient is closable,
    since the second-order conjugate variables exist;
    see~\cite[Proposition~2.14]{DiezObata}. We denote its
    $L^2$-closure by $\bar\partial_{j,j}$.

    For $u=e^{\pm ix_k}$, set $R=\max\{1,\norm{x_k}\}$ and
    \begin{equation*}
        p_m=\sum_{\ell=0}^m\frac{(\pm i)^\ell}{\ell!}x_k^\ell.
    \end{equation*}
    Since
        $\norm{\partial_j(x_k^\ell)}_\pi
        \leq\delta_{jk}\ell R^{\ell-1}$ for $\ell\geq1$ and 
        $\norm{\partial_{j,j}(x_k^\ell)}_\pi
        \leq\delta_{jk}\binom{\ell}{2}R^{\ell-2}$ for $\ell\geq2$,
    the sequence $(p_m)$ converges to $u$ in operator norm,
    while its first and second derivatives converge in
    $M\widehat\otimes_\pi M$ and
    $M\widehat\otimes_\pi M\widehat\otimes_\pi M$, respectively.
    The same holds for the adjoint sequence $(p_m^\ast)$. Using closability, we identify
    the images of these limits in the Hilbert tensor products
    with $\bar\partial_j u$ and $\bar\partial_{j,j}u$.

    The product rules give the same convergences when each
    exponential in a fixed finite product $z$ of polynomials
    and exponentials is replaced by its Taylor polynomial.
    If $(z_m)$ denotes the resulting polynomial sequence,
    the adjoint formula and boundedness of the conjugate
    variables show that $(\Delta z_m)$ converges in operator
    norm to some $g\in M$. Thus $z_m\to z$ and
    $\Delta z_m\to g$ in $L^2(M)$, so closedness of
    $\Delta$ gives $z\in\dom(\Delta)$ and $\Delta z=g$.
    The preceding formulas and estimates therefore extend
    to these products, with projective norms taken on the tensor limits just constructed.

    In particular, the chain rule gives
    \begin{align*}
        \norm{\bar\partial_j (e^{\pm i x_k})}_\pi&\leq \delta_{jk}\int_0^1 \norm{e^{\pm itx_k }\otimes e^{\pm i(1-t)x_k}}_\pi\,dt=\delta_{jk},\\
        \norm{\bar\partial_{j,j}(e^{\pm i x_k})}_{\pi}&\leq \delta_{jk}\int_0^1 t \int_0^1 \norm{e^{\pm ist x_k}\otimes e^{\pm i (1-s)t x_k}\otimes e^{\pm i (1-t)x_k}}_\pi \,ds\,dt=\frac{\delta_{jk}}2.
    \end{align*}
    It follows that if $u_1,\dots,u_n\in \{e^{\pm i x_k}\mid 1\leq k\leq d\}\cup\{1\}$, then
    \begin{align*}
        \sum_{j=1}^{d}\norm{\bar\partial_j(u_1\dots u_n y u_n^\ast \dots u_1^\ast)}_\pi&\leq \sum_{j=1}^d \left(\norm{\partial_j y}_\pi+2\sum_{k=1}^n\norm{\bar\partial_j u_k}_\pi\norm{y}\right)\\
        &\leq 2n\norm{y}+\sum_{j=1}^d \norm{\partial_j y}_\pi
    \end{align*}
    and
    \begin{align*}
        \sum_{j=1}^d\norm{\bar\partial_{j,j}(u_1\dots u_n y u_n^\ast \dots u_1^\ast)}_\pi\leq n\norm{y}+\sum_{j=1}^d \norm{\partial_{j,j}y}_\pi+n(2n-1)\norm{y}+2n\sum_{j=1}^d \norm{\partial_j y}_\pi.
    \end{align*}
    Since $T^ny$ is a convex combination of these conjugates,
    we obtain
    \begin{equation*}
        \norm{\Delta T^n y}\leq 2n(2n+\underset{1\leq j\leq d}{\max}\norm{\xi_j})\norm{y}+(4n+\max_{1\leq j\leq d}\norm{\xi_j})\sum_{j=1}^d \norm{\partial_j y}_\pi+\sum_{j=1}^d\left(\norm{\partial_{j,j}y}_\pi+\norm{\partial_{j,j}(y^\ast)}_\pi\right).\qedhere
    \end{equation*}
\end{proof}

The preceding bound allows us to combine the spectral gap
for the averaging map with ultracontractivity.

\begin{theorem}\label{thm:dixmier_ultracontractivity}
    Let $M=W^\ast(x_1,\dots,x_d)$ be a finite von Neumann
    algebra with faithful normal tracial state $\tau$, where
    $x_1,\dots,x_d$ are self-adjoint and $d\geq2$.
    If $x_1,\dots,x_d$ have Lipschitz conjugate variables and there exist $C,m>0$ such that
    \begin{equation*}
        \norm{e^{-t\Delta}y}\leq Ct^{-m/2}\norm{y}_2,\qquad y\in M,\,0< t\leq 1,
    \end{equation*}
    then $C^\ast(1,x_1,\dots,x_d)$ has the Dixmier averaging property. In particular, it is simple and has a unique tracial state.
\end{theorem}
\begin{proof}
    Set $A=C^\ast(1,x_1,\dots,x_d)$. By a common rescaling
    of the generators, which preserves the assumptions,
    we may suppose that $\norm{x_j}\leq1$ for all $j$.
    Define $u_1,\dots,u_{2d}$ as in
    Lemma~\ref{lem:bound_Laplacian} and let
    \begin{equation*}
        S\colon A\to A,\,a\mapsto \frac 1{2d}\sum_{j=1}^{2d}u_j a u_j^\ast.
    \end{equation*}
    By \cite[Theorem B and Lemma 2.1]{AJW26} there exists $\gamma\in (0,1)$ such that $-1\leq S\leq 1-\gamma$ on $L^2_0(M,\tau)$. Thus $0\leq T\leq 1-\frac{\gamma}2$ on $L^2_0(M,\tau)$. Let $r=1-\frac\gamma 2\in (0,1)$.

    If $y\in \IC\langle x_1,\dots,x_d\rangle$ with $\tau(y)=0$, then
    \begin{align*}
        \norm{T^n y}&\leq \norm{e^{-t\Delta}T^n y}+\norm{(1-e^{-t\Delta})T^n y}\\
        &\leq Ct^{-m/2}\norm{T^n y}_2+\int_0^t \norm{e^{-s\Delta}\Delta T^n y}\,ds.
    \end{align*}
    Since $e^{-s\Delta}$ is contractive on $M$, it follows from Lemma~\ref{lem:bound_Laplacian} and the bound for $T$ from above that
    \begin{equation*}
        \norm{T^n y}\leq Ct^{-m/2}r^n\norm{y}_2+tC_y (n+1)^2.
    \end{equation*}
    For $t=(n+1)^{-4}$ we get
    \begin{equation*}
        \norm{T^n y}\leq C(n+1)^{2m}r^n \norm{y}_2+\frac{C_y}{(n+1)^2}\to 0\text{ as }n\to\infty.
    \end{equation*}
    Since the sequence $(T^n)_n$ is uniformly bounded on $C^\ast(1,x_1,\dots,x_d)$, we conclude that $\norm{T^n y-\tau(y)1}\to 0$ for all $y\in C^\ast(1,x_1,\dots,x_d)$. As $T^n y\in \mathrm{conv}\{uyu^\ast\mid u\in \mathcal U(C^\ast(1,x_1,\dots,x_d))\}$, this proves the Dixmier averaging property. Simplicity and the unique trace property are well-known consequences.
\end{proof}

\begin{remark}
    If $x_1,\dots,x_d$ are the $q$-Gaussian field operators, then one can show that Lemma~\ref{lem:bound_Laplacian} also holds if $\Delta$ is replaced by the number operator $\mathcal N$. As the semigroup $(e^{-t\mathcal N})_{t\geq 0}$ satisfies $\norm{e^{-t\mathcal N}}_{2\to\infty}\leq C t^{-3/2}$ for $0< t\leq 1$ by the Bo\.zejko--Haagerup inequality~\cite{Bozejko}, this provides a variant of the proof for the Dixmier averaging property of $q$-Gaussian $C^\ast$-algebras.
\end{remark}

\begin{corollary}
    If $x_1,\dots,x_d$ satisfy $\mathrm{CD}(K,\infty)$ for some $K>0$ and $d\geq 2$, then $C^\ast(1,x_1,\dots,x_d)$ has the Dixmier averaging property. 
\end{corollary}

\section{Exactness}\label{sec:exactness}

In~\cite[Corollary~4.12]{Diez2026}, the first-named author
showed that $M=W^\ast(x_1,\ldots,x_d)$ is weakly exact under
$\mathrm{CD}(K,\infty)$ with $K>0$. We combine this result
with ultracontractivity to prove that $C^\ast(1,x_1,\ldots,x_d)$
is exact.

Recall that a $C^\ast$-algebra $A$ is \emph{exact} if taking
the minimal tensor product with $A$ preserves short exact
sequences of $C^\ast$-algebras. For unital $A$, we will use
the following equivalent characterization; see Wassermann~\cite{Wassermann1994}.
For a faithful unital representation $\pi\colon A\to B(H)$,
every finite set $F\subset A$ and every $\varepsilon>0$, there
exist $n\geq1$ and unital completely positive maps
$\theta\colon A\to M_n(\IC)$ and
$\eta\colon M_n(\IC)\to B(H)$ such that
\begin{equation*}
    \norm{\eta(\theta(x))-\pi(x)}<\varepsilon,
    \qquad x\in F.
\end{equation*}

We also recall some basic facts about operator systems.
An \emph{operator system} in a unital $C^\ast$-algebra $B$
is a norm-closed complex linear subspace $E\subset B$
containing the unit and satisfying $E^\ast=E$, with the matrix order inherited from $B$.
In particular, every finite subset $F\subset B$ is
contained in the finite-dimensional operator system $
    E=\lin\bigl(\{1\}\cup F\cup F^\ast\bigr).
$
 
The following theorem of Arveson allows unital completely
positive maps with values in $ B(H)$ to be extended
from operator systems to the ambient $C^\ast$-algebras.
 
\begin{theorem}[{Arveson's extension theorem~\cite[Theorem~1.2.3]{Arveson1969}}]
\label{thm:arveson_extension}
    Let $B$ be a unital $C^\ast$-algebra, let $E\subset B$
    be an operator system, and let $H$ be a Hilbert space.
    Every unital completely positive map $
        \phi\colon E\to B(H)$
    admits a unital completely positive extension
    \begin{equation*}
        \widetilde\phi\colon B\to B(H),
        \qquad
        \widetilde\phi|_E=\phi.
    \end{equation*}
    In particular, every unital completely positive map
    $E\to M_n(\IC)$ admits a unital completely positive
    extension $B\to M_n(\IC)$.
\end{theorem}
 
The next lemma turns weak exactness into exactness on any
$C^\ast$-subalgebra on which the smoothing maps converge
to the identity in norm.

\begin{lemma}\label{exact-ultra}
    Let $(M,\tau)$ be a finite von Neumann algebra with
    a faithful normal tracial state, and suppose that
    $M$ is weakly exact.
    Let $A\subset M$ be a unital $C^\ast$-subalgebra.
    Suppose also that there exist unital completely positive maps
    $P_t\colon M\to M$, $t>0$, which extend to bounded
    operators from $L^2(M)$ to $M$ and satisfy
    \begin{equation*}
        \lim_{t\downarrow0}\norm{P_t(a)-a}=0,
        \qquad a\in A.
    \end{equation*}
    Then $A$ is exact.
\end{lemma}
\begin{proof}
    We represent $M$ faithfully on $H=L^2(M,\tau)$ by
    left multiplication, and identify $M$ with its image
    in $ B(H)$.

    Let $F\subset A$ be a finite set and let $\varepsilon>0$. We choose $t>0$ such that
    \begin{equation*}
        \norm{P_t(x)-x}<\frac{\varepsilon}{2},
        \qquad x\in F,
    \end{equation*}
    and set $C_t=\norm{P_t}_{L^2(M)\to M}$.
    The space $
        E=\lin\bigl(\{1\}\cup F\cup F^\ast\bigr)$
    is a finite-dimensional operator system.
    The algebra $W^\ast(1,F)$ has separable predual and is weakly exact, being the range of a normal conditional expectation from $M$. By~\cite[Theorem~1(2)]{OzawaWeak2},
    there exist an integer $n\geq1$ and unital completely
    positive maps $\alpha\colon E\to M_n(\IC)$  and $\beta\colon\alpha(E)\to M$
    such that
    \begin{equation*}
        \norm{\beta(\alpha(x))-x}_2
        <\frac{\varepsilon}{2C_t},
        \qquad x\in F.
    \end{equation*}

    By Arveson's extension theorem, $\alpha$ extends
    to a unital completely positive map
    $\theta\colon A\to M_n(\IC)$, and
    $P_t\circ\beta\colon\alpha(E)\to B(H)$ extends
    to a unital completely positive map
    $\eta\colon M_n(\IC)\to B(H)$.
    Thus, for every $x\in F$,
    \begin{align*}
        \norm{\eta(\theta(x))-x}
        &=\norm{P_t(\beta(\alpha(x)))-x}\\
        &\leq
        \norm{P_t(\beta(\alpha(x))-x)}
        +\norm{P_t(x)-x}\\
        &\leq
        C_t\norm{\beta\alpha(x)-x}_2
        +\norm{P_t(x)-x}\\
        &<\varepsilon.
    \end{align*}
    The characterization of exactness recalled above
    therefore implies that $A$ is exact.
\end{proof}
 
We now apply the preceding lemma to the $C^\ast$-algebra
generated by a tuple satisfying $\mathrm{CD}(K,\infty)$.
 
\begin{corollary}[Exactness]
\label{cor:exactness_cd}
    Suppose that $x_1,\dots,x_d$ admit Lipschitz conjugate
    variables and satisfy $\mathrm{CD}(K,\infty)$ for
    some $K>0$. Then $C^\ast(1,x_1,\dots,x_d)$ is exact.
\end{corollary}

\begin{proof}
    Let $M=W^\ast(x_1,\dots,x_d)$,
    $A=C^\ast(1,x_1,\dots,x_d)$, and
    $M_0=\IC\langle x_1,\dots,x_d\rangle$.
    By~\cite[Corollary~4.12]{Diez2026}, $M$ is weakly exact.
    Moreover, the maps $P_t=e^{-t\Delta}$ are unital
    completely positive. By Theorem~\ref{ultracontractivity},
    they extend to bounded maps from $L^2(M)$ to $M$, with
    \begin{equation*}
        \norm{P_t}_{L^2(M)\to M}<\infty,
        \qquad t>0.
    \end{equation*}

    It remains to prove that $\norm{P_t(a)-a}\to0$ as
    $t\downarrow0$ for every $a\in A$. The conjugate variables
    are bounded by~\cite[Proposition~2.14]{DiezObata}.
    Applying the adjoint formula for each partial free
    difference quotient, as in~\cite[Corollary~4.4 and
    Proposition~4.7]{Voic}, gives
    \begin{equation*}
        M_0\subset\dom(\Delta),
        \qquad\Delta(M_0)\subset M.
    \end{equation*}
    For $p\in M_0$, the map $s\mapsto P_s(p)$ is continuously
    differentiable in $L^2(M)$, with derivative
    $-\Delta P_s(p)=-P_s(\Delta p)$. Hence
    \begin{equation*}
        P_t(p)-p=-\int_0^t P_s(\Delta p)\,ds,
    \end{equation*}
    where the integral may also be understood ultraweakly.
    Since $P_s$ is contractive on $M$, we obtain  $
        \norm{P_t(p)-p}\leq t\norm{\Delta p}$.
    Thus, by contractivity of $P_t$ on $M$, for $a\in A$ and $p\in M_0$, we have
    \begin{align*}
    \norm{P_t(a)-a}
    &=
    \norm{(P_t(a)-P_t(p))+(P_t(p)-p)+(p-a)}\\
    &\leq
    \norm{P_t(a-p)}
    +\norm{P_t(p)-p}
    +\norm{p-a}\\
    &\leq
    2\norm{a-p}+t\norm{\Delta p}.
\end{align*}
    Taking the upper limit as $t\downarrow0$ and using the
    norm density of $M_0$ in $A$ proves the required convergence.
    Lemma~\ref{exact-ultra} now gives the conclusion.
\end{proof}
\begin{remark}
    The same proof applies whenever $x_1,\ldots,x_d$ admit
    bounded conjugate variables, $M=W^\ast(x_1,\ldots,x_d)$
    is weakly exact, and the semigroup generated by the free
    Laplacian is ultracontractive.
\end{remark}

\section{Absence of non-trivial projections}
\label{sec:absence_projections}

The following argument is inspired by a classical zero-one law
on Wiener space. Indeed, there are no non-trivial Malliavin
differentiable Bernoulli random variables on a Gaussian
probability space. More precisely, as shown by
Nualart~\cite[Proposition~1.2.6]{Nualart}, the indicator
function $\mathbf{1}_B$ of an event $B$ belongs to
$\mathbb D^{1,1}$ if and only if $\mathbb P(B)\in\{0,1\}$.
A particularly interesting consequence of the corresponding
zero-one law in $\mathbb D^{1,p}$, for $p>1$, is that the
support of the law of any random variable in $\mathbb D^{1,p}$
is connected; see
\"Ust\"unel~\cite[Propositions~6.3.1 and~6.3.2]{Ustunel}.

Recalling that indicator functions are precisely the projections
in $L^\infty(\Omega,\mathcal F,\mathbb P)$ and that the support
of the law of a bounded real-valued random variable coincides
with its spectrum in this algebra, it is natural to ask whether
both statements admit free analogues.

To establish our more general result, we first show that a
projection in the form domain of the free Gaussian number
operator has integer trace. The same holds at every matrix
level with respect to the unnormalized matrix trace.
In particular, the only projections in the domain of the free
Malliavin derivative at the scalar level are $0$ and $1$.
We then transfer this integrality property through the stochastic
embedding to projections in the form domain of $\Delta$ under
$\mathrm{CD}(K,\infty)$ with $K>0$. A final approximation
argument using smooth functional calculus gives the corresponding
conclusion for the generated $C^\ast$-algebra.

Here we use again the free Fock space construction in the standard case. Let $H_{\mathbb R}$ be a separable real Hilbert space, let
$N=\Gamma_0(H_{\mathbb R})$ with vacuum trace $\tau_N$, and
let $\mathcal N$ be the number operator on
\begin{equation*}
    \cF
    =
    \IC\Omega\oplus
    \bigoplus_{n=1}^\infty H_{\mathbb C}^{\otimes n}
    \cong
    L^2(N,\tau_N).
\end{equation*}
Choose a real orthonormal basis $(e_j)_{j\in J}$ of
$H_{\mathbb R}$. The free Malliavin gradient
$\nabla=(\nabla_j)_{j\in J}$ is determined on the polynomial
algebra by the Leibniz rule and the identities
\begin{equation*}
    \nabla_j(s(e_i))=\delta_{ij}(1\otimes1).
\end{equation*}
Its closure satisfies
\begin{equation}\label{eq:gaussian_projection_form}
    \dom(\bar\nabla)=\dom(\mathcal N^{1/2}),
    \qquad
    \norm{\bar\nabla x}_2^2
    =
    \norm{\mathcal N^{1/2}x}_2^2;
\end{equation}
see~\cite{BS}. We write $\operatorname{Tr}$ for the usual
trace on operators on a Hilbert space and
$\operatorname{Tr}_m$ for the unnormalized trace on
$M_m(\IC)$.
\begin{remark}
The absence of non-trivial Malliavin differentiable
projections was asserted by the first author in~\cite[Proposition~14]{DiezSobolevWigner}.
The proof given there, however, contains an incorrect implication:
the identity $p\,\bar\nabla p\,p=0$ does not imply that
$p\,\bar\nabla p=0$ or $\bar\nabla p\,p=0$.
The following proposition gives a corrected proof of
that statement and establishes the corresponding assertion for all matrix projections.
The proof in fact identifies the trace of a projection with the
negative Fredholm index of a compression of the row of
right creation operators, which immediately gives the desired conclusion. Standard approximation arguments then give the result for the free Gaussian $C^\ast$-algebra.
\end{remark}

\begin{proposition}
\label{prop:gaussian_finite_energy_projections}
    Let $m\geq1$, and let $p=(p_{ij})_{i,j=1}^m$ be a
    projection in $M_m(N)$ such that
    $p_{ij}\in\dom(\mathcal N^{1/2})$ for every
    $i,j\in\{1,\ldots,m\}$. Then
    \begin{equation}\label{eq:gaussian_projection_integer_trace}
        (\operatorname{Tr}_m\otimes\tau_N)(p)
        \in\{0,1,\ldots,m\}.
    \end{equation}
    In particular, the only projections in
    $N\cap\dom(\mathcal N^{1/2})$ are $0$ and $1$.
\end{proposition}

\begin{proof}
    Let $r_k$ be the right creation operator associated
    with $e_k$, and let $P_\Omega$ be the orthogonal
    projection onto $\IC\Omega$. We have
    \begin{equation*}
        r_k^\ast r_\ell=\delta_{k\ell}I,
        \qquad
        \sum_{k\in J}r_kr_k^\ast=I-P_\Omega,
    \end{equation*}
    where the sum converges strongly. Moreover,
    \begin{equation*}
        [r_k^\ast,s(e_\ell)]=\delta_{k\ell}P_\Omega,
        \qquad
        r_k+r_k^\ast\in N^\prime.
    \end{equation*}

Recall that the map
\begin{equation*}
    \begin{aligned}
        \mathcal U\colon
        L^2(N)\bar\otimes L^2(N)
        &\longrightarrow \mathrm{HS}(\cF),\\
        a\otimes b
        &\longmapsto aP_\Omega b
    \end{aligned}
\end{equation*}
extends to a unitary. By the commutator representation
of the free Malliavin derivative established in
\cite[Lemma~7]{DiezSobolevWigner}, we have
\begin{equation}\label{eq:malliavin_commutator}
    \mathcal U(\nabla_k x)
    =
    [r_k^\ast,x],
\end{equation}
for every polynomial $x$. Consequently,
\begin{equation}\label{eq:gaussian_projection_commutators}
    \sum_{k\in J}
        \norm{[r_k^\ast,x]}_{\mathrm{HS}(\cF)}^2
    =
    \sum_{k\in J}\norm{\nabla_k x}_2^2
    =
    \norm{\mathcal N^{1/2}x}_2^2.
\end{equation}
    This identity extends to every
    $x\in N\cap\dom(\mathcal N^{1/2})$.
    Indeed, choose noncommutative polynomials $x_n$
    converging to $x$ in the form norm. The commutators
    then converge in $\ell^2(J;\mathrm{HS}(\cF))$.
    To identify their limits, we test on polynomial vectors
    $b\Omega$ and use the trivial inequality
    \begin{equation*}
        \norm{(x_n-x)b}_2
        \leq\norm{b}\norm{x_n-x}_2\longrightarrow0.
    \end{equation*}
    Since $r_k^\ast$ maps polynomial vectors to polynomial vectors,
    the limits agree with $[r_k^\ast,x]$ on a dense
    subspace, and hence everywhere.
    \bigbreak
    We first consider the case $m=1$. Recall that
    $N=W^\ast(s(e_i):i\in J)$. Since
    \begin{equation*}
        [r_k^\ast,s(e_i)]=\delta_{ki}P_\Omega,
    \end{equation*}
    taking adjoints gives
    $[r_k,s(e_i)]=-\delta_{ki}P_\Omega$. Hence
    \begin{equation*}
        [r_k+r_k^\ast,s(e_i)]=0,
        \qquad i,k\in J,
    \end{equation*}
    and therefore $r_k+r_k^\ast\in N'$.

    Set $b_k=pr_k(1-p)$. Since $p$ commutes with
    $r_k+r_k^\ast$, we have
    \begin{equation*}
        pr_k(1-p)+pr_k^\ast(1-p)
        =
        (r_k+r_k^\ast)p(1-p)
        =0.
    \end{equation*}
    Thus $pr_k^\ast(1-p)=-b_k$, and taking adjoints gives
    $(1-p)r_kp=-b_k^\ast$. Consequently,
    \begin{equation*}
        [r_k^\ast,p]
        =
        (1-p)r_k^\ast p-pr_k^\ast(1-p)
        =
        b_k^\ast+b_k.
    \end{equation*}
    In particular, $b_k=p[r_k^\ast,p](1-p)$ is
    Hilbert--Schmidt. Moreover, $b_k$ and $b_k^\ast$
    are orthogonal in $\mathrm{HS}(\cF)$, since
    $b_k=pb_k(1-p)$ and $b_k^\ast=(1-p)b_k^\ast p$.
    Using the commutator identity established above,
    we obtain
    \begin{align*}
        \sum_{k\in J}\norm{b_k}_{\mathrm{HS}(\cF)}^2
        &=
        \frac12\sum_{k\in J}
            \norm{[r_k^\ast,p]}_{\mathrm{HS}(\cF)}^2\\
        &=
        \frac12\norm{\mathcal N^{1/2}p}_2^2
        <\infty.
    \end{align*}
    Consider the contraction
    \begin{equation*}
        T\colon\bigoplus_{k\in J}p\cF\longrightarrow p\cF,
        \qquad
        T((\eta_k)_{k\in J})
        =
        \sum_{k\in J}pr_kp\,\eta_k.
    \end{equation*}
    The Fredholm defects in the two unitary relations satisfy
    \begin{align*}
        (I-T^\ast T)_{k\ell}
        &=
        pr_k^\ast(1-p)r_\ell p
        =
        b_kb_\ell^\ast,\\
        I-TT^\ast
        &=
        pP_\Omega p+\sum_{k\in J}b_kb_k^\ast.
    \end{align*}
    The identity operators in these two formulas act
    on the domain and codomain of $T$, respectively.
    Both defects are positive trace-class operators.
    Indeed, the column operator
    \begin{equation*}
        B\colon(1-p)\cF\longrightarrow
            \bigoplus_{k\in J}p\cF,
        \qquad
        B\eta=(b_k\eta)_{k\in J},
    \end{equation*}
    is Hilbert--Schmidt and $I-T^\ast T=BB^\ast$,
    while the positive series in $I-TT^\ast$
    converges in trace norm. Thus
    \begin{align*}
        \operatorname{Tr}(I-T^\ast T)
        &=
        \sum_{k\in J}\norm{b_k}_{\mathrm{HS}(\cF)}^2,\\
        \operatorname{Tr}(I-TT^\ast)
        &=
        \tau_N(p)
        +
        \sum_{k\in J}\norm{b_k}_{\mathrm{HS}(\cF)}^2.
    \end{align*}
    Here we used
    \begin{equation*}
        \operatorname{Tr}(pP_\Omega p)
        =
        \norm{p\Omega}^2
        =
        \tau_N(p).
    \end{equation*}

    Since both defects are compact, $T^\ast$ is a
    two-sided inverse of $T$ modulo compact operators.
    Hence $T$ is Fredholm. Since by definition
    \begin{equation*}
        \operatorname{ind}(T)
        =
        \dim\ker T-\dim\ker T^\ast,
    \end{equation*}
    the polar decomposition gives
    \begin{equation*}
        \operatorname{ind}(T)
        =
        \operatorname{Tr}(I-T^\ast T)
        -
        \operatorname{Tr}(I-TT^\ast).
    \end{equation*}
    Indeed, the restrictions of $T^\ast T$ and
    $TT^\ast$ to the orthogonal complements of their
    kernels are unitarily equivalent. Their contributions
    to the defect traces cancel, leaving the difference
    of the dimensions of the kernels. Consequently,
    \begin{equation*}
        \tau_N(p)=-\operatorname{ind}(T)\in\mathbb Z.
    \end{equation*}
    Since $0\leq\tau_N(p)\leq1$ and $\tau_N$ is faithful,
    it follows that $p=0$ or $p=1$.

    For general $m$, replace $\cF$, $r_k$ and
    $P_\Omega$ by $\IC^m\otimes\cF$,
    $I_m\otimes r_k$ and $I_m\otimes P_\Omega$,
    respectively. The entrywise version of
    \eqref{eq:gaussian_projection_commutators} gives
    \begin{equation*}
        \sum_{k\in J}
        \norm{[I_m\otimes r_k^\ast,p]}_
            {\mathrm{HS}(\IC^m\otimes\cF)}^2
        =
        \sum_{i,j=1}^m
            \norm{\mathcal N^{1/2}p_{ij}}_2^2
        <\infty.
    \end{equation*}
    The same construction gives a Fredholm operator
    \begin{equation*}
        T_p\colon
        \bigoplus_{k\in J}p(\IC^m\otimes\cF)
        \longrightarrow p(\IC^m\otimes\cF),
        \qquad
        T_p((\eta_k)_{k\in J})
        =
        \sum_{k\in J}p(I_m\otimes r_k)p\,\eta_k.
    \end{equation*}
    Its vacuum contribution is
    \begin{equation*}
        \operatorname{Tr}
            \bigl(p(I_m\otimes P_\Omega)p\bigr)
        =
        (\operatorname{Tr}_m\otimes\tau_N)(p).
    \end{equation*}
    Thus
    \begin{equation*}
        (\operatorname{Tr}_m\otimes\tau_N)(p)
        =
        -\operatorname{ind}(T_p)
        \in\mathbb Z.
    \end{equation*}
    Since this trace lies between $0$ and $m$,
    \eqref{eq:gaussian_projection_integer_trace} follows.
\end{proof}

To pass from the absence of non-trivial Malliavin
differentiable projections to the absence of non-trivial projections in the generated $C^\ast$-algebra,
we use the following approximation argument.
A polynomial approximation of a projection can be
replaced, by smooth functional calculus, with a ``close''
projection in the domain of the Malliavin derivative.
The functional calculus used below is that of Cipriani--Sauvageot
\cite[Lemma~7.2]{cipsauv}.

\begin{lemma}
\label{lem:approximation_differentiable_projections}
    Let $A$ be a unital $C^\ast$-subalgebra of a finite
    tracial von Neumann algebra $M$, and let $\delta$
    be a closable derivation into a Hilbert
    $M$-$M$ bimodule $\cH$.
    Suppose that $A$ contains a norm-dense unital
    $\ast$-subalgebra $A_0\subset\dom(\delta)$.
    Then, for every $m\geq1$, every projection in
    $M_m(A)$ is a norm limit of projections in
    $M_m(A)\cap\dom(\bar\delta^{(m)})$,
    where $\bar\delta^{(m)}$ acts entrywise, with
    values in $M_m(\cH)$.
\end{lemma}

\begin{proof}
    Let $p\in M_m(A)$ be a projection, and fix
    $0<\varepsilon<1/4$. Choose $a=a^\ast\in M_m(A_0)$
    such that $\norm{a-p}<\varepsilon$. Then
    \begin{equation*}
        \sigma(a)
        \subset
        [-\varepsilon,\varepsilon]
        \cup
        [1-\varepsilon,1+\varepsilon].
    \end{equation*}
    Since $0<\varepsilon<1/4$, the interval
    $[1-\varepsilon,1+\varepsilon]$ is compactly contained
    in $(\varepsilon,2-\varepsilon)$. Choose a real smooth
    cutoff function
    $f\in C_c^\infty((\varepsilon,2-\varepsilon))$
    such that $0\leq f\leq1$ and $f=1$ on a neighbourhood
    of $[1-\varepsilon,1+\varepsilon]$.
    Extending $f$ by zero to $\mathbb R$, we obtain
    $f\in C_c^\infty(\mathbb R)$ with
    \begin{equation*}
        f=0\ \text{on }[-\varepsilon,\varepsilon],
        \qquad
        f=1\ \text{on }[1-\varepsilon,1+\varepsilon].
    \end{equation*}
    Let $q=f(a)$. Since $f$ is real-valued and
$f^2=f$ on $\sigma(a)$, the continuous functional
calculus gives $q^\ast=q$ and $q^2=q$.
    Then $q$ is a projection in $M_m(A)$ and
    \begin{equation*}
        \norm{q-p}
        \leq
        \norm{q-a}+\norm{a-p}
        <2\varepsilon.
    \end{equation*}

    We verify that $q\in\dom(\bar\delta^{(m)})$.
    Let $I$ be a compact interval containing $\sigma(a)$
    and $0$, and choose real polynomials $f_n$ such that
    $f_n\to f$ in $C^1(I)$.
    For a function $g\in C^1(I)$, write
    \begin{equation*}
        g^{[1]}(u,v)
        =
        \begin{cases}
            \displaystyle\frac{g(u)-g(v)}{u-v},
                &u\ne v,\\[1ex]
            g^\prime(u),&u=v.
        \end{cases}
    \end{equation*}
    Here $M_m(\cH)$ is the Hilbert space of matrices
    $\eta=(\eta_{ij})_{i,j=1}^m$ with entries in $\cH$,
    equipped with the inner product
    \begin{equation*}
        \langle\eta,\zeta\rangle_{M_m(\cH)}
        =
        \sum_{i,j=1}^m
            \langle\eta_{ij},\zeta_{ij}\rangle_{\cH}.
    \end{equation*}
    The derivation acts entrywise:
    \begin{equation*}
        \delta^{(m)}((z_{ij})_{i,j=1}^m)
        =
        (\delta z_{ij})_{i,j=1}^m,
        \qquad z\in M_m(\dom(\delta)).
    \end{equation*}
    Left and right multiplication by $a=(a_{ij})$
    define operators on $M_m(\cH)$ by
    \begin{equation*}
        (L_a\eta)_{ij}
        =
        \sum_{k=1}^m a_{ik}\eta_{kj},
        \qquad
        (R_a\eta)_{ij}
        =
        \sum_{k=1}^m\eta_{ik}a_{kj}.
    \end{equation*}
    These are commuting bounded self-adjoint operators,
    since $a=a^\ast$ and the left and right actions of
    $M$ on $\cH$ commute. The polynomial chain rule gives
    \begin{equation*}
        \delta^{(m)}(f_n(a))
        =
        f_n^{[1]}(L_a,R_a)\delta^{(m)}(a).
    \end{equation*}
    Since
    \begin{equation*}
        \sup_{u,v\in I}
        \abs{f_n^{[1]}(u,v)-f^{[1]}(u,v)}
        \leq
        \norm{f_n^\prime-f^\prime}_{C(I)}
        \longrightarrow0,
    \end{equation*}
    the derivatives converge in $M_m(\cH)$, while
    $f_n(a)\to f(a)$ in operator norm.
    Closedness of $\bar\delta^{(m)}$ gives
    \begin{equation*}
        q\in\dom(\bar\delta^{(m)}),
        \qquad
        \bar\delta^{(m)}q
        =
        f^{[1]}(L_a,R_a)\delta^{(m)}a.
    \end{equation*}
    Letting $\varepsilon$ tend to zero proves the claim.
\end{proof}

We apply the preceding approximation lemma to the free
Malliavin derivative. This gives another proof of the
classical fact that the free Gaussian $C^\ast$-algebra
has no non-trivial projections. The argument recalled
by Guionnet and Shlyakhtenko~\cite[proof of Theorem~4.2]{GS}
uses a trace-preserving embedding into
$C^\ast_{\mathrm{red}}(\mathbb F_\infty)$ and the
Pimsner--Voiculescu theorem~\cite{PV82}; see also
Haagerup, Schultz and Thorbj{\o}rnsen~\cite{HST06}
for a proof using random matrices. Here, the conclusion
follows from trace integrality for projections which are
Malliavin differentiable and an approximation argument in operator norm.

\begin{corollary}\label{cor:gaussian_cstar_projections}
    Let $H$ be a separable real Hilbert space and set $N=\Gamma_0(H)$ and $A_0(H)=C^\ast(1,s(h):h\in H)$.
    For every $m\geq1$ and every projection
    $p\in M_m(A_0(H))$, one has
    \begin{equation*}
        (\operatorname{Tr}_m\otimes\tau_N)(p)
        \in\{0,1,\ldots,m\}.
    \end{equation*}
    In particular, $A_0(H)$ has no non-trivial projections.
\end{corollary}

\begin{proof}
    By Lemma~\ref{lem:approximation_differentiable_projections},
    applied to the free Malliavin derivative on the
    polynomial algebra, there are projections
    $p_n\in M_m(A_0(H))$ converging to $p$ in norm whose
    entries belong to $\dom(\mathcal N^{1/2})$.
    Proposition~\ref{prop:gaussian_finite_energy_projections}
    gives
    \begin{equation*}
        (\operatorname{Tr}_m\otimes\tau_N)(p_n)
        \in\{0,1,\ldots,m\}.
    \end{equation*}
    Taking the limit proves the trace assertion.
    When $m=1$, faithfulness of $\tau_N$ implies that
    $p=0$ or $p=1$.
\end{proof}
 
The preceding argument also gives a proof of the absence
of non-trivial projections in the reduced free group
$C^\ast$-algebra $C^\ast_{\mathrm{red}}(\mathbb F_\infty)$, using only the free Malliavin calculus
and the Fredholm index.

\begin{corollary}
    For every $m\geq1$ and every projection
    $p\in M_m(C^\ast_{\mathrm{red}}(\mathbb F_\infty))$,
    \begin{equation*}
        (\operatorname{Tr}_m\otimes\tau)(p)
        \in\{0,1,\ldots,m\}.
    \end{equation*}
    In particular, $C^\ast_{\mathrm{red}}(\mathbb F_\infty)$
    has no non-trivial projections.
\end{corollary}
\begin{proof}
    Let $(s_j)_{j\geq1}$ be a standard free semicircular family
    and let $F_{\mathrm{sc}}$ denote the distribution function of
    the standard semicircular law, given by
    \begin{equation*}
        F_{\mathrm{sc}}(t)
        =
        \frac12+\frac{t\sqrt{4-t^2}}{4\pi}
        +\frac1\pi\arcsin\left(\frac t2\right),
        \qquad t\in[-2,2].
    \end{equation*}
    Following Mingo and Speicher~\cite[Section~6.6, Example~7]{MingoSpeicher},
    we set $u_j=\exp(2\pi i F_{\mathrm{sc}}(s_j))$ for $j\geq1$.
    Then $(u_j)_{j\geq1}$ is a free family of Haar unitaries, so that $B:=C^\ast(1,u_j:j\geq1)
        \cong C^\ast_{\mathrm{red}}(\mathbb F_\infty)$
    as tracial $C^\ast$-algebras.
\newline
    Since $F_{\mathrm{sc}}\in C^1([-2,2])$, the
    chain rule for the free Malliavin derivative, obtained by
    polynomial approximation from Biane and
    Speicher~\cite[Propositions~5.2.1 and~5.2.3]{BS}, gives
    $u_j,u_j^*\in\dom(\bar\nabla)$ for every $j\geq1$.
    Passing to the limit in the polynomial Leibniz rule shows
    that the unital $\ast$-algebra generated by the $u_j$ is
    contained in $\dom(\bar\nabla)$ and is norm dense in $C^\ast(1,u_j:j\geq1)$.
    Lemma~\ref{lem:approximation_differentiable_projections}
    therefore shows that every projection in $M_m(B)$ can be
    approximated in norm by projections whose entries belong
    to $\dom(\bar\nabla)$.
    Proposition~\ref{prop:gaussian_finite_energy_projections}
    and continuity of the trace give the assertion.
\end{proof}
 
We now transfer the preceding result from the free Gaussian $C^*$-algebra to the class of $CD(K,\infty)$-algebras. The following argument uses only the
von Neumann algebra embedding and the comparison of
Dirichlet forms.

The absence of non-trivial projections implies that every
element has connected spectrum. For normal elements,
faithfulness of the trace also implies that the support
of the spectral distribution coincides with the spectrum
and is therefore connected. The following corollary
establishes these conclusions under $\mathrm{CD}(K,\infty)$
with $K>0$, extending the results obtained by Guionnet
and Shlyakhtenko~\cite[Theorem~4.2]{GS} for strictly convex
free Gibbs laws; cf.~\cite[p.~22, footnote~1]{Diez2026}.
 
\begin{corollary}
\label{cor:projectionlessness_cd}
    Suppose that $x_1,\ldots,x_d$ admit Lipschitz
    conjugate variables and satisfy
    $\mathrm{CD}(K,\infty)$ for some $K>0$.
    Then $A=C^\ast(1,x_1,\ldots,x_d)$ has no
    non-trivial projections.
    More precisely, for every $m\geq1$ and every
    projection $p\in M_m(A)$,
    \begin{equation}\label{eq:cd_projection_integer_trace}
        (\operatorname{Tr}_m\otimes\tau)(p)
        \in\{0,1,\ldots,m\},
    \end{equation}
    where $\operatorname{Tr}_m$ is the unnormalized
    matrix trace.

    Moreover, the spectrum of every element of $A$
    is connected. If $a\in A$ is normal, the support
    of its spectral measure with respect to $\tau$
    coincides with its spectrum and is therefore
    connected. In particular, the law of every
    self-adjoint element of $A$ has support equal to
    a compact interval, possibly reduced to a point.
\end{corollary}

\begin{proof}
    Let $M=W^\ast(x_1,\ldots,x_d)$ and
    $M_0=\IC\langle x_1,\ldots,x_d\rangle$.
    Recall that the stochastic embedding
    \begin{equation*}
        \Phi_\infty\colon M\longrightarrow
        N=\Gamma_0(L^2(\IR_+)\otimes\IR^d)
    \end{equation*}
    is a unital trace-preserving $\ast$-homomorphism
    and satisfies
    \begin{equation}\label{eq:projection_energy_transfer}
        \norm{\mathcal N^{1/2}\Phi_\infty(x)}_2^2
        \leq
        \frac1K\norm{\bar\partial x}_2^2,
        \qquad x\in\dom(\bar\partial),
    \end{equation}
    where $\mathcal N$ is the number operator on
    $L^2(N,\tau_N)$ and $\Phi_\infty$ also denotes
    its isometric extension to $L^2(M)$.

    For $m\geq1$, consider the unital trace-preserving
    $\ast$-homomorphism
    \begin{equation*}
        \Phi_\infty^{(m)}\colon M_m(M)\longrightarrow M_m(N),
        \qquad
        (a_{ij})_{i,j=1}^m
        \longmapsto
        (\Phi_\infty(a_{ij}))_{i,j=1}^m.
    \end{equation*}
    Suppose first that $q=(q_{ij})\in M_m(M)$ is a
    projection whose entries belong to
    $\dom(\bar\partial)$. Then $\Phi_\infty^{(m)}(q)$
    is a projection, and
    \eqref{eq:projection_energy_transfer} gives
    \begin{equation*}
        \sum_{i,j=1}^m
            \norm{
                \mathcal N^{1/2}\Phi_\infty(q_{ij})
            }_2^2
        \leq
        \frac1K
        \sum_{i,j=1}^m
            \norm{\bar\partial q_{ij}}_2^2
        <\infty.
    \end{equation*}
    Proposition~\ref{prop:gaussian_finite_energy_projections}
    and preservation of the trace therefore imply
    \begin{equation*}
        (\operatorname{Tr}_m\otimes\tau)(q)
        =
        (\operatorname{Tr}_m\otimes\tau_N)
            \bigl(\Phi_\infty^{(m)}(q)\bigr)
        \in\{0,1,\ldots,m\}.
    \end{equation*}

    Now let $p\in M_m(A)$ be an arbitrary projection.
    By Lemma~\ref{lem:approximation_differentiable_projections},
    applied to $\partial$ on $M_0$, there exists a
    sequence of projections $q_n\in M_m(A)$ whose
    entries belong to $\dom(\bar\partial)$ and such
    that $\norm{q_n-p}\to0$. The preceding assertion
    applies to each $q_n$. Passing to the limit and
    using continuity of the trace proves
    \eqref{eq:cd_projection_integer_trace}.
    For $m=1$, faithfulness of $\tau$ implies that
    $p=0$ or $p=1$.

    The remaining assertions are standard. Since $A$
    has no non-trivial projections, every element of
    $A$ has connected spectrum; see, for instance,~\cite[proof of Theorem~4.2]{GS}. Moreover,
    faithfulness of $\tau$ implies that the support
    of the spectral distribution of a normal element
    coincides with its spectrum.
\end{proof}

\begin{remark}
    The matrix assertion also gives $
        \tau_\ast(K_0(A))=\mathbb Z$,
    where
    \begin{equation*}
        \tau_\ast([p]-[q])
        =
        (\operatorname{Tr}_m\otimes\tau)(p)
        -
        (\operatorname{Tr}_n\otimes\tau)(q)
    \end{equation*}
    for projections $p\in M_m(A)$ and $q\in M_n(A)$.
    Indeed, all projection traces are integers and
    $\tau_\ast([1_A])=1$. This determines the range
    of the trace on $K_0(A)$. However, identifying the full group
    $K_0(A)$ is still open.
\end{remark}

\section{Embedding at the \texorpdfstring{$C^*$}{C*}-level}
\label{sec:cstar_embedding}

We now show that the embedding obtained from the free stochastic
equation restricts to an embedding of the generated $C^*$-algebras.
The main point is to prove operator-norm continuity of the
Ornstein--Uhlenbeck semigroup on the images of the generators.
We obtain this continuity by rotating the free Brownian motion into an
independent copy and estimating the derivative of the rotation. In particular, this recovers exactness and the absence of non-trivial projections in the $C^*$-algebra.

Throughout this section, let
$M=W^*(x_1,\dots,x_d)$, let
$M_0=\IC\langle x_1,\dots,x_d\rangle$, and assume that
$x_1,\dots,x_d$ admit Lipschitz conjugate variables
$\xi_1,\dots,\xi_d$ and satisfy $\mathrm{CD}(K,\infty)$
for some $K>0$. We retain the notation
\begin{equation*}
    H=L^2(\IR_+)\otimes\IR^d,\qquad
    N=\Gamma_0(H),\qquad
    \widetilde M=M*N.
\end{equation*}
The derivation $\delta$ extends the free difference quotient
$\partial$ and vanishes on the free Brownian variables. We write
\begin{equation*}
    \widetilde\Delta=\delta^*\bar\delta,\qquad
    \widetilde\Delta^\otimes
    =\overline{\widetilde\Delta\otimes\id
                 +\id\otimes\widetilde\Delta}.
\end{equation*}
The latter operator acts componentwise on tensor-valued rows.
We use the tensor-product identification from the preceding
sections, under which
\begin{equation*}
    \Ric(U)
    =U(\bar\partial_j\xi_i)_{i,j=1}^d,
    \qquad
    (\bar\partial_j\xi_i)_{i,j=1}^d\geq K I_d.
\end{equation*}
In particular, $\Ric$ is bounded and self-adjoint.

Let $\Phi_t\colon M\to\widetilde M$ be the trace-preserving
$\ast$-homomorphisms constructed above. Recall that
$\Phi_t(a)\to\Phi_\infty(a)$ in $L^2$ for every $a\in M$,
where $\Phi_\infty\colon M\to N$ is a normal trace-preserving
$\ast$-homomorphism. Finally, set
\begin{equation*}
    \widetilde\Psi_r=\id_M*\Gamma_0(e^{-r}),
    \qquad
    \Psi_r=\Gamma_0(e^{-r})\big|_N,
\end{equation*}
and denote the positive generator of $\widetilde\Psi$ by
$\widetilde L$.

We first characterize the free Gaussian $C^\ast$-algebra by
norm continuity of the Ornstein--Uhlenbeck semigroup.
The same characterization holds for $q$-Gaussian algebras,
which we briefly recall.

Let $H$ be a real Hilbert space and $-1<q<1$.
We denote by $H_{\IC}$ its complexification and by
$\mathcal F_q(H)$ the $q$-Fock space, obtained by completing
\begin{equation*}
    \mathcal F_{\mathrm{alg}}(H)
    =
    \IC\Omega\oplus
    \bigoplus_{n=1}^\infty H_{\IC}^{\otimes n}
\end{equation*}
with respect to the inner product determined by
$\norm{\Omega}_2=1$, orthogonality of different degrees,
and
\begin{equation*}
    \left\langle
        h_1\otimes\cdots\otimes h_n,
        k_1\otimes\cdots\otimes k_n
    \right\rangle_q
    =
    \sum_{\pi\in S_n}q^{i(\pi)}
    \prod_{j=1}^n
        \langle h_j,k_{\pi(j)}\rangle,
\end{equation*}
where $i(\pi)$ denotes the number of inversions of $\pi$.

For $h\in H$, let $\ell_q(h)$ be the left creation
operator on $\mathcal F_q(H)$ and set
\begin{equation*}
    s_q(h)=\ell_q(h)+\ell_q(h)^\ast.
\end{equation*}
The $q$-Gaussian von Neumann algebra and its associated
$C^\ast$-algebra are
\begin{equation*}
    \Gamma_q(H)
    =
    W^\ast(s_q(h):h\in H),
    \qquad
    A_q(H)
    =
    C^\ast(1,s_q(h):h\in H).
\end{equation*}
The vacuum state
\begin{equation*}
    \tau_q(x)=\langle x\Omega,\Omega\rangle_q
\end{equation*}
is a faithful normal tracial state on $\Gamma_q(H)$,
and identifies $L^2(\Gamma_q(H),\tau_q)$ with
$\mathcal F_q(H)$.
Under this identification we write $\norm{x\Omega}_2=\norm{x}_2=\tau_q(x^\ast x)^{1/2}$ and use $\norm{x}$ for the operator norm.

For $\xi\in H_{\IC}^{\otimes n}$, denote by
$\psi_q(\xi)$ the corresponding Wick polynomial,
characterized by
\begin{equation*}
    \psi_q(\xi)\Omega=\xi.
\end{equation*}
Let $P_n$ be the orthogonal projection onto the
$n$th homogeneous chaos. The $q$-Gaussian number
operator is $
    \mathcal N_q
    =
    \sum_{n=0}^\infty nP_n$.
By the second quantization of contractions
introduced by Bo\.{z}ejko, K\"ummerer and
Speicher~\cite{BKS}, the $q$-Ornstein--Uhlenbeck
semigroup is given by
\begin{equation*}
    \Gamma_q(e^{-t})
    =
    e^{-t\mathcal N_q},
    \qquad t\geq0.
\end{equation*}
In particular,
\begin{equation*}
    \Gamma_q(e^{-t})(\psi_q(\xi))
    =
    e^{-nt}\psi_q(\xi),
    \qquad \xi\in H_{\IC}^{\otimes n}.
\end{equation*}
When $q=0$, this is the usual free
Ornstein--Uhlenbeck semigroup.

\begin{lemma}\label{lem:gaussian_cstar_characterization}
    If $H$ is a real Hilbert space and $q\in (-1,1)$, then
    \begin{equation*}
        A_q(H):=C^\ast(1,s_q(h)\mid h\in H)=\{y\in \Gamma_q(H)\mid \lim_{t\to 0}\norm{\Gamma_q(e^{-t})(y)-y}=0\}.
    \end{equation*}
\end{lemma}
\begin{proof}
    Let $\mathcal N_q$ denote the number operator on $\mathcal F_q(H)$. By abuse of notation, if $y\in \IC\langle s_q(h)\mid h\in H\rangle$, we also write $\mathcal N_q(y)$ for the unique element of $\IC\langle s_q(h)\mid h\in H\rangle$ such that $\mathcal N_q(y)\Omega=\mathcal N_q(y\Omega)$. We have
    \begin{align*}
        \norm{\Gamma_q(e^{-t})(y)-y}\leq \int_0^t \norm{\Gamma_q(e^{-r})\mathcal N_q (y)}\,dr\leq t\norm{\mathcal N_q(y)}\to 0
    \end{align*}
    as $t\to 0$. As the set on the right side is clearly norm closed, we conclude
    \begin{equation*}
        C^\ast(1,s_q(h)\mid h\in H)\subset\{y\in \Gamma_q(H)\mid \lim_{t\to 0}\norm{\Gamma_q(e^{-t})(y)-y}=0\}.
    \end{equation*}
    For the reverse inclusion, let $y\in \Gamma_q(H)$ such that $\lim_{t\to 0}\norm{\Gamma_q(e^{-t})(y)-y}=0$. By Kaplansky's density theorem, there exists a bounded net $(y_\lambda)_{\lambda\in\Lambda}$ in $C^\ast(1,s_q(h)\mid h\in H)$ such that $y_\lambda\to y$ strongly.

    Clearly, $\Gamma_q(e^{-t})$ leaves $\IC\langle s_q(h)\mid h\in H\rangle$ invariant and thus by continuity also its norm closure. Hence $\Gamma_q(e^{-t})(y_\lambda)\in C^\ast(1,s_q(h)\mid h\in H)$. Moreover, $\norm{\Gamma_q(e^{-t})(y_\lambda-y)}\leq Ct^{-3/2}\norm{y_\lambda-y}_2\overset{\lambda}{\to} 0$ for $0<t\leq1$ by the Bo\.{z}ejko--Haagerup inequality~\cite{Bozejko}, with $C$ depending only on $q$. Therefore, $\Gamma_q(e^{-t})(y)\in C^\ast(1,s_q(h)\mid h\in H)$ for $0<t\leq1$ and hence also $y\in C^\ast(1,s_q(h)\mid h\in H)$.
\end{proof}

Let $a\in M_0$ and $0<\lambda<1$, and let $Y_t^\lambda$
be the solution of
\begin{equation*}
    dY_t^\lambda
    =
    -\frac12\widetilde\Delta Y_t^\lambda\,dt
    +\lambda\bar\delta Y_t^\lambda\#dS_t,
    \qquad Y_0^\lambda=a.
\end{equation*}
Here $\lambda=1-\epsilon$ in the notation of Proposition~\ref{prop:properties_SDE}. We write $U_t^\lambda=\bar\delta Y_t^\lambda$.

We first derive, in the variational sense, the equation obtained
by applying $\bar\delta$ to the stochastic equation. The product
rule and coassociativity identify the tensor noise, while
Dabrowski's almost-commutation identity gives the drift.

\begin{lemma}\label{lem:gradient_equation}
    For every $T>0$, one has
    \begin{equation*}
        U^\lambda
        \in L^2\bigl(
            [0,T];
            \dom((\widetilde\Delta^\otimes)^{1/2})
        \bigr).
    \end{equation*}
    In the variational sense associated with the form
    domain of $\widetilde\Delta^\otimes$,
    \begin{equation}\label{eq:gradient_flow_sde}
        dU_t^\lambda
        =
        -\frac12
            (\widetilde\Delta^\otimes+\Ric)U_t^\lambda\,dt
        +\lambda(\mathfrak D U_t^\lambda,dS_t),
        \qquad U_0^\lambda=\partial a.
    \end{equation}
    Here $\widetilde\Delta^\otimes$ acts componentwise,
    and the tensor noise is determined on elementary
    tensors by
    \begin{equation*}
        (\mathfrak D(b\otimes c^{\mathrm{op}}),dS_t)
        =
        \sum_{j=1}^d
            (\bar\delta_j b\#dS_t^{(j)})
            \otimes c^{\mathrm{op}}+
        \sum_{j=1}^d
            b\otimes
            (\bar\delta_j c\#dS_t^{(j)})^{\mathrm{op}}.
    \end{equation*}
    The same notation is used componentwise for row vectors.
\end{lemma}

\begin{proof}
    Fix $0<\lambda<1$ and $T>0$. By
    \cite[Theorems~11(ii) and~17]{Dab14}, we have
    \begin{equation*}
        Y^\lambda\in
        \cB^a_{2,\widetilde\Delta}([0,T]).
    \end{equation*}
    Moreover, Dabrowski's almost-commutation identity implies
    \begin{equation}\label{eq:gradient_form_bound}
        \norm{
            (\widetilde\Delta^\otimes)^{1/2}\bar\delta v
        }_2^2
        =
        \norm{\widetilde\Delta v}_2^2
        -
        \langle\bar\delta v,\Ric(\bar\delta v)\rangle
        \leq
        \norm{\widetilde\Delta v}_2^2,
        \qquad v\in\dom(\widetilde\Delta).
    \end{equation}
    Indeed, the identity follows first on
    $\dom(\widetilde\Delta^{3/2})$ from
    \cite[Lemma~19]{Dab14}. For general
    $v\in\dom(\widetilde\Delta)$, take spectral truncations
    $v_m=1_{[0,m]}(\widetilde\Delta)v$.
    Applying the estimate to $v_m-v_n$ shows that
    $(\widetilde\Delta^\otimes)^{1/2}\bar\delta v_m$
    is Cauchy in $L^2$. Closedness then gives the identity
    for $v$. The inequality uses $\Ric\geq K I$ with $K>0$.

    Consequently,
    \begin{equation*}
        U^\lambda=\bar\delta Y^\lambda
        \in L^2\bigl(
            [0,T];
            \dom((\widetilde\Delta^\otimes)^{1/2})
        \bigr).
    \end{equation*}
    Let $y$ belong to the algebraic domain at time $s$,
    and set
    $S^{(j)}_{s,t}=S_t^{(j)}-S_s^{(j)}$, where $s<t$.
    In the following computation, we suppress the opposite
    algebra notation. Write
    \begin{equation*}
        \delta_jy=\sum_{l=1}^n a_l\otimes b_l.
    \end{equation*}
    Since $\delta_i(S^{(j)}_{s,t})=0$, the product rule gives
    \begin{equation*}
        \delta_i(\delta_jy\#S^{(j)}_{s,t})
        =
        \sum_{l=1}^n\delta_i(a_l)\,S^{(j)}_{s,t}b_l
        +
        \sum_{l=1}^n a_l S^{(j)}_{s,t}\,\delta_i(b_l).
    \end{equation*}
    The coassociativity identities
    \begin{equation*}
        (\delta_i\otimes\id)\delta_jy
        =
        (\id\otimes\delta_j)\delta_i y,
        \qquad
        (\id\otimes\delta_i)\delta_jy
        =
        (\delta_j\otimes\id)\delta_i y
    \end{equation*}
    allow us to express both terms in terms of
    $U_i=\delta_i y$. More precisely, if
    $U_i=\sum_{l=1}^m c_l\otimes d_l$, then
    \begin{equation}\label{eq:gradient_noise_increment}
        \delta_i(\delta_jy\#S^{(j)}_{s,t})
        =
        \sum_{l=1}^m
            (\delta_jc_l\#S^{(j)}_{s,t})\otimes d_l
        +
        \sum_{l=1}^m
            c_l\otimes(\delta_jd_l\#S^{(j)}_{s,t}).
    \end{equation}
    Summing over $j$ gives precisely the $i$th component
    of the tensor noise $(\mathfrak DU,dS)$.
    For polynomial $a,b,c$, algebraic coassociativity gives
    \begin{equation*}
        \delta_j^\ast
        \bigl(\delta_i^\ast(a\otimes b)\otimes c\bigr)
        =
        \delta_i^\ast
        \bigl(a\otimes\delta_j^\ast(b\otimes c)\bigr).
    \end{equation*}
    Both sides are well defined by the adjoint formula,
    since $\xi_i,\xi_j\in M\cap\dom(\bar\delta)$.
    By duality against polynomial triple tensors, it follows that
    \begin{equation*}
        (\bar\delta_i\otimes\id)\bar\delta_j
        =
        (\id\otimes\bar\delta_j)\bar\delta_i
    \end{equation*}
    on the common domain.

    By~\eqref{eq:gradient_form_bound}, we have
    \begin{equation*}
    \int_0^T\sum_{i,j=1}^d
        \left(
            \norm{
                (\bar\delta_j\otimes\id)U_{s,i}^\lambda
            }_2^2
            +
            \norm{
                (\id\otimes\bar\delta_j)U_{s,i}^\lambda
            }_2^2
        \right)\,ds=
        \int_0^T
            \norm{
                (\widetilde\Delta^\otimes)^{1/2}
                U_s^\lambda
            }_2^2\,ds
        <\infty.
    \end{equation*}
    Thus~\cite[Lemma~3(iii)]{Dab14}, together with
    coassociativity, gives
    \begin{equation}\label{eq:differentiating_noise}
        I_t^\lambda
        :=\int_0^tU_s^\lambda\#dS_s
        \in\dom(\bar\delta),
        \qquad
        \bar\delta I_t^\lambda
        =
        \int_0^t(\mathfrak D U_s^\lambda,dS_s).
    \end{equation}
    Orthogonality of the two tensor legs and the free
    It\^o isometry give
    \begin{equation*}
        \left\|
            \int_0^t(\mathfrak D U_s^\lambda,dS_s)
        \right\|_2^2
        =
        \int_0^t
            \norm{
                (\widetilde\Delta^\otimes)^{1/2}
                U_s^\lambda
            }_2^2\,ds.
    \end{equation*}

    For the drift, let $\eta$ be a row of polynomial
    tensors. The almost-commutation identity implies
    \begin{equation}\label{eq:weak_gradient_drift}
        \langle\widetilde\Delta v,\delta^\ast\eta\rangle
        =
        \left\langle
            (\widetilde\Delta^\otimes)^{1/2}\bar\delta v,
            (\widetilde\Delta^\otimes)^{1/2}\eta
        \right\rangle
        +
        \langle\Ric(\bar\delta v),\eta\rangle,
        \qquad v\in\dom(\widetilde\Delta).
    \end{equation}
    Indeed, this holds first on
    $\dom(\widetilde\Delta^{3/2})$ and extends to
    $\dom(\widetilde\Delta)$ by graph-norm approximation
    and~\eqref{eq:gradient_form_bound}.

    Testing the equation for $Y^\lambda$ against
    $\delta^\ast\eta$ and using
    \eqref{eq:differentiating_noise} and
    \eqref{eq:weak_gradient_drift}, we obtain
    \begin{align*}
        \langle U_t^\lambda,\eta\rangle
        &=
        \langle\partial a,\eta\rangle-\frac12\int_0^t
        \left(
            \left\langle
                (\widetilde\Delta^\otimes)^{1/2}U_s^\lambda,
                (\widetilde\Delta^\otimes)^{1/2}\eta
            \right\rangle
            +
            \langle\Ric(U_s^\lambda),\eta\rangle
        \right)\,ds\\
        &+
        \lambda\left\langle
            \int_0^t(\mathfrak D U_s^\lambda,dS_s),
            \eta
        \right\rangle
    \end{align*}
    for almost every $t\in[0,T]$.
    Since polynomial tensors form a core for the tensor
    Dirichlet form, this identity extends to every
    $\eta\in\dom((\widetilde\Delta^\otimes)^{1/2})$.
    This proves~\eqref{eq:gradient_flow_sde} in the
    variational sense.

    The variational It\^o identity gives, for the continuous
    representative of $U^\lambda$ in $L^2$,
    \begin{equation*}
        \norm{U_t^\lambda}_2^2+
        (1-\lambda^2)\int_0^t
            \norm{
                (\widetilde\Delta^\otimes)^{1/2}U_s^\lambda
            }_2^2\,ds+
        \int_0^t
            \langle U_s^\lambda,\Ric(U_s^\lambda)\rangle\,ds
        =\norm{\partial a}_2^2.
    \end{equation*}
    Since $\Ric\geq K I$ and $0<\lambda<1$, we conclude that
    \begin{equation}\label{eq:gradient_flow_energy}
        \norm{U_t^\lambda}_2^2
        + K\int_0^t\norm{U_s^\lambda}_2^2\,ds
        \leq\norm{\partial a}_2^2.
    \end{equation}
\end{proof}

We next restart the stochastic equation at an arbitrary time.
This gives the propagators used in the variation-of-constants formula.

For $0\leq s\leq t$, $0<\lambda\leq1$, and
$a\in\dom(\bar\delta)\cap\widetilde M_s$, let
$\Phi_{s,t}^\lambda(a)=Y_t$ be the unique mild solution of
\begin{equation*}
    dY_t
    =
    -\frac12\widetilde\Delta Y_t\,dt
    +\lambda\bar\delta Y_t\#dS_t,
    \qquad Y_s=a.
\end{equation*}
Existence and uniqueness follow from Dabrowski's theorem,
applied with initial algebra $\widetilde M_s$ and the
derivation defined on the algebraic free product
\begin{equation*}
    \IC\langle x_1,\dots,x_d\rangle
    \ast_{\mathrm{alg}}
    W^\ast\bigl(
        S_r^{(j)}:
        0\leq r\leq s,\ 1\leq j\leq d
    \bigr),
\end{equation*}
where $\delta$ agrees with $\partial$ on the first factor
and vanishes on the second; see
\cite[Theorems~11 and~17]{Dab14}.
For $\lambda=1$, the maps $\Phi_{s,t}^1$ extend to normal
unital trace-preserving $\ast$-homomorphisms on
$\widetilde M_s$ by
\cite[Propositions~23--24]{Dab14}.

For $h\geq0$, let $\widetilde\Psi_h^{(s)}$ be the
Ornstein--Uhlenbeck map which fixes $\widetilde M_s$
and multiplies the free Brownian increments after time $s$
by $e^{-h}$. Applying this map to the stochastic equation,
using its intertwining with $\bar\delta$ and its
commutation with $\widetilde\Delta$, gives
\begin{equation}\label{eq:restarted_flow_attenuation}
    \Phi_{s,t}^\lambda
    =
    \widetilde\Psi_{-\log\lambda}^{(s)}
        \circ\Phi_{s,t}^1,
    \qquad 0<\lambda<1.
\end{equation}
Thus $\Phi_{s,t}^\lambda$ also extends to a normal unital
completely positive trace-preserving map on
$\widetilde M_s$ for $0<\lambda<1$.
Uniqueness of solutions gives the following cocycle identity
\begin{equation*}
    \Phi_{r,t}^\lambda
    =
    \Phi_{s,t}^\lambda\circ\Phi_{r,s}^\lambda,
    \qquad 0\leq r\leq s\leq t.
\end{equation*}
We write $\Phi_t^\lambda=\Phi_{0,t}^\lambda$ and
$\Phi_t=\Phi_t^1$.

Set
\begin{equation*}
    T_{s,t}^\lambda
    :=\Phi_{s,t}^\lambda
    \otimes(\Phi_{s,t}^\lambda)^{\mathrm{op}}.
\end{equation*}
These maps act componentwise on row vectors. For $0<\lambda<1$,
these maps give the propagator for the tensor equation
without the Ricci term:
\begin{equation*}
    dV_t
    =
    -\frac12\widetilde\Delta^\otimes V_t\,dt
    +\lambda(\mathfrak D V_t,dS_t),
    \qquad
    V_t=T_{s,t}^\lambda\eta.
\end{equation*}

For an initial noncommutative polynomial tensor element (elementary), this follows by tensoring
the scalar equations. The mixed quadratic variation
vanishes in the product-trace $L^2$-space. Indeed, for
martingale increments $A_k,B_k$ along a partition $\pi$,
orthogonality gives
\begin{align*}
    \left\|
        \sum_{k=1}^n A_k\otimes B_k^{\mathrm{op}}
    \right\|_2^2
    &=
    \sum_{k=1}^n\norm{A_k}_2^2\norm{B_k}_2^2\\
    &\leq
    \max_k\norm{A_k}_2^2
        \sum_k\norm{B_k}_2^2
    \longrightarrow0
    \qquad\text{as }\abs{\pi}\to0.
\end{align*}
Here the maximum tends to zero by $L^2$-continuity,
while the sum is bounded by the It\^o isometry.
Terms involving a drift increment vanish by
Cauchy--Schwarz and the time-$L^2$ regularity of the
scalar drift.

The energy estimate below, applied to differences of
solutions, gives convergence in the tensor form norm
integrated over time. The equation therefore extends, in the variational sense,
to every $\eta\in L^2(\widetilde M_s\bar\otimes
\widetilde M_s^{\mathrm{op}})^d$.
 
We now apply variation of constants to the equation for
the gradient. We first work with $0<\lambda<1$, where
the tensor energy estimate justifies the interchange
of the integrals, and then pass to $\lambda=1$.

\begin{lemma}\label{lem:gradient_variation_constants}
    Let $a\in M_0$ and set
    $U_t^\lambda=\bar\delta\Phi_t^\lambda(a)$.
    For $0<\lambda<1$,
    \begin{equation}\label{eq:gradient_variation_constants}
        U_t^\lambda
        =
        T_{0,t}^\lambda(\partial a)
        -\frac12\int_0^t
            T_{s,t}^\lambda(\Ric(U_s^\lambda))\,ds.
    \end{equation}
    The same formula holds for $\lambda=1$.
\end{lemma}

\begin{proof}
Fix $0<\lambda<1$ and $T>0$. We first record the
estimate needed to integrate the tensor equation with
respect to its initial time.

For
$\eta\in L^2(\widetilde M_s\bar\otimes
\widetilde M_s^{\mathrm{op}})^d$, the homogeneous
tensor equation and the free It\^o isometry give
\begin{align*}
    \norm{T_{s,t}^\lambda\eta}_2^2
    =
    \norm{\eta}_2^2
    -
    \int_s^t
        \norm{
            (\widetilde\Delta^\otimes)^{1/2}
            T_{s,r}^\lambda\eta
        }_2^2\,dr+
    \lambda^2\int_s^t
        \norm{
            (\widetilde\Delta^\otimes)^{1/2}
            T_{s,r}^\lambda\eta
        }_2^2\,dr.
\end{align*}
Indeed, the second term is the contribution of the
drift, while the last term is the contribution of the
quadratic variation. Here we use that the two tensor
legs of the noise are orthogonal and that their
squared coefficient norms add up to the energy of
$\widetilde\Delta^\otimes$.
Thus
\begin{equation}\label{eq:tensor_flow_energy}
    \norm{T_{s,t}^\lambda\eta}_2^2
    +
    (1-\lambda^2)\int_s^t
        \norm{
            (\widetilde\Delta^\otimes)^{1/2}
            T_{s,r}^\lambda\eta
        }_2^2\,dr
    =
    \norm{\eta}_2^2.
\end{equation}
The identity is first obtained for regular initial
data. Applying it to differences of approximating
initial data extends it to every $\eta$ as above.

Let $F$ be an adapted process with
\begin{equation*}
     F_s\in
    L^2(\widetilde M_s\bar\otimes
        \widetilde M_s^{\mathrm{op}})^d
    \quad\text{for almost every }s,
    \qquad
    \int_0^T\norm{F_s}_2^2\,ds<\infty,
\end{equation*}
and set
$
    W_t=\int_0^tT_{s,t}^\lambda F_s\,ds,
    \qquad 0\leq t\leq T$.
The integral is taken in $L^2$. It is well defined
by contractivity of $T_{s,t}^\lambda$, since
\begin{equation*}
    \int_0^t\norm{T_{s,t}^\lambda F_s}_2\,ds
    \leq
    \int_0^t\norm{F_s}_2\,ds
    \leq
    \sqrt t
    \left(\int_0^t\norm{F_s}_2^2\,ds\right)^{1/2}.
\end{equation*}

Applying \eqref{eq:tensor_flow_energy} with initial
value $F_s$ and integrating in $s$, we obtain
\begin{equation}\label{eq:tensor_triangle_energy}
    \int_0^T\int_s^T
        \norm{
            (\widetilde\Delta^\otimes)^{1/2}
            T_{s,t}^\lambda F_s
        }_2^2\,dt\,ds
    \leq
    \frac1{1-\lambda^2}
        \int_0^T\norm{F_s}_2^2\,ds.
\end{equation}
Tonelli's theorem therefore shows that, for almost
every $t$, both
\begin{equation*}
    s\longmapsto T_{s,t}^\lambda F_s
    \quad\text{and}\quad
    s\longmapsto
    (\widetilde\Delta^\otimes)^{1/2}
    T_{s,t}^\lambda F_s
\end{equation*}
are integrable on $[0,t]$ in $L^2$.
We may consequently integrate in the graph norm of
the closed operator
$(\widetilde\Delta^\otimes)^{1/2}$, which gives
\begin{equation*}
    W_t\in
    \dom((\widetilde\Delta^\otimes)^{1/2}),
    \qquad
    (\widetilde\Delta^\otimes)^{1/2}W_t
    =
    \int_0^t
        (\widetilde\Delta^\otimes)^{1/2}
        T_{s,t}^\lambda F_s\,ds.
\end{equation*}
Cauchy--Schwarz, followed by Tonelli's theorem and
\eqref{eq:tensor_triangle_energy}, now yields
\begin{align*}
    \int_0^T
        \norm{
            (\widetilde\Delta^\otimes)^{1/2}W_t
        }_2^2\,dt
    &\leq
    \int_0^T t\int_0^t
        \norm{
            (\widetilde\Delta^\otimes)^{1/2}
            T_{s,t}^\lambda F_s
        }_2^2\,ds\,dt\\
    &\leq
    T\int_0^T\int_s^T
        \norm{
            (\widetilde\Delta^\otimes)^{1/2}
            T_{s,t}^\lambda F_s
        }_2^2\,dt\,ds\\
    &\leq
    \frac{T}{1-\lambda^2}
        \int_0^T\norm{F_s}_2^2\,ds.
\end{align*}
In particular, $W$ belongs to the form class of the
tensor equation.

We next justify the interchange of the time and
stochastic integrals. Fix $t\leq T$. For each $s\leq t$,
the process
\begin{equation*}
    r\longmapsto
    1_{[s,t]}(r)\,
    \mathfrak D(T_{s,r}^\lambda F_s)
\end{equation*}
is an adapted tensor-noise integrand. By the free
It\^o isometry and \eqref{eq:tensor_flow_energy},
\begin{align*}
    \int_0^t
        \left\|
            \int_s^t
                (\mathfrak D(T_{s,r}^\lambda F_s),dS_r)
        \right\|_2\,ds
    &=
    \int_0^t
        \left(
            \int_s^t
                \norm{
                    (\widetilde\Delta^\otimes)^{1/2}
                    T_{s,r}^\lambda F_s
                }_2^2\,dr
        \right)^{1/2}\,ds\\
    &\leq
    \frac1{\sqrt{1-\lambda^2}}
        \int_0^t\norm{F_s}_2\,ds\\
    &\leq
    \sqrt{\frac{t}{1-\lambda^2}}
        \left(
            \int_0^t\norm{F_s}_2^2\,ds
        \right)^{1/2}.
\end{align*}
By the same isometry, this is also the bound for the
integral in $s$ of the norms of the corresponding
adapted integrands. Thus these integrands are
Bochner integrable in the Hilbert space on which
stochastic integration is an isometry.
Since stochastic integration is a bounded linear
map, it commutes with this Bochner integral.

Moreover, $\mathfrak D$ is continuous for the form
norm, so the preceding graph-norm argument gives
\begin{equation*}
    \mathfrak D W_r
    =
    \int_0^r
        \mathfrak D(T_{s,r}^\lambda F_s)\,ds
\end{equation*}
for almost every $r$. Consequently,
\begin{equation*}
\int_0^t
        \left[
            \int_s^t
                (\mathfrak D(T_{s,r}^\lambda F_s),dS_r)
        \right]ds=
    \int_0^t
        \left(
            \int_0^r
                \mathfrak D(T_{s,r}^\lambda F_s)\,ds,
            dS_r
        \right)=
    \int_0^t(\mathfrak D W_r,dS_r).
\end{equation*}

For the drift, we use the weak formulation of the
homogeneous tensor equation. Let
$\zeta\in
\dom((\widetilde\Delta^\otimes)^{1/2})$.
For almost every $s\leq t$, we have
\begin{align*}
    \langle T_{s,t}^\lambda F_s,\zeta\rangle
    &=
    \langle F_s,\zeta\rangle\\
    &\quad-
    \frac12\int_s^t
        \left\langle
            (\widetilde\Delta^\otimes)^{1/2}
            T_{s,r}^\lambda F_s,
            (\widetilde\Delta^\otimes)^{1/2}\zeta
        \right\rangle\,dr\\
    &\quad+
    \lambda\left\langle
        \int_s^t
            (\mathfrak D(T_{s,r}^\lambda F_s),dS_r),
        \zeta
    \right\rangle.
\end{align*}
The drift integrand is absolutely integrable on
$0\leq s\leq r\leq t$ by
\eqref{eq:tensor_triangle_energy} and
Cauchy--Schwarz. Ordinary Fubini therefore applies
to the drift, and the preceding stochastic
interchange applies to the noise.
Integrating in $s$ gives
\begin{align*}
    \langle W_t,\zeta\rangle
    &=
    \int_0^t\langle F_s,\zeta\rangle\,ds\\
    &\quad-
    \frac12\int_0^t
        \left\langle
            (\widetilde\Delta^\otimes)^{1/2}W_r,
            (\widetilde\Delta^\otimes)^{1/2}\zeta
        \right\rangle\,dr\\
    &\quad+
    \lambda\left\langle
        \int_0^t(\mathfrak D W_r,dS_r),\zeta
    \right\rangle.
\end{align*}
Thus $W$ solves
\begin{equation*}
    dW_t
    =
    F_t\,dt
    -\frac12\widetilde\Delta^\otimes W_t\,dt
    +\lambda(\mathfrak D W_t,dS_t),
    \qquad W_0=0,
\end{equation*}
with the drift understood through the preceding
weak formulation.

We now take $F_s=\Ric(U_s^\lambda)$.
This process is adapted because the coefficients
of $\Ric$ belong to the initial algebra, and it is
square integrable since
\begin{equation*}
    \int_0^T\norm{\Ric(U_s^\lambda)}_2^2\,ds
    \leq
    \norm{\Ric}^2
        \int_0^T\norm{U_s^\lambda}_2^2\,ds
    <\infty.
\end{equation*}
Define
\begin{equation*}
    V_t
    =
    T_{0,t}^\lambda(\partial a)
    -
    \frac12\int_0^t
        T_{s,t}^\lambda(\Ric(U_s^\lambda))\,ds.
\end{equation*}
The calculation above and the homogeneous equation
for $T_{0,t}^\lambda(\partial a)$ show that
\begin{equation*}
    dV_t
    =
    -\frac12\widetilde\Delta^\otimes V_t\,dt
    -\frac12\Ric(U_t^\lambda)\,dt
    +\lambda(\mathfrak D V_t,dS_t),
    \qquad V_0=\partial a.
\end{equation*}
Both $V$ and $U^\lambda$ belong to the form class.
Since $U^\lambda$ satisfies the gradient equation,
their difference
\begin{equation*}
    R_t=U_t^\lambda-V_t
\end{equation*}
satisfies
\begin{equation*}
    dR_t
    =
    -\frac12\widetilde\Delta^\otimes R_t\,dt
    +\lambda(\mathfrak D R_t,dS_t),
    \qquad R_0=0.
\end{equation*}
Applying the energy identity to $R$ gives
\begin{equation*}
    \norm{R_t}_2^2
    +
    (1-\lambda^2)\int_0^t
        \norm{
            (\widetilde\Delta^\otimes)^{1/2}R_s
        }_2^2\,ds
    =0.
\end{equation*}
Hence $R_t=0$, and therefore
\begin{equation*}
    U_t^\lambda
    =
    T_{0,t}^\lambda(\partial a)
    -
    \frac12\int_0^t
        T_{s,t}^\lambda(\Ric(U_s^\lambda))\,ds.
\end{equation*}
This proves \eqref{eq:gradient_variation_constants}.

    The formula remains valid for $\lambda=1$.
    Indeed, \eqref{eq:gradient_flow_energy} bounds
    $U^\lambda$ uniformly in $L^2$ on finite time intervals.
    Since $\Phi_t^\lambda(a)\to\Phi_t(a)$ in $L^2$, weak
    closedness of the graph of $\bar\delta$ identifies
    the weak limits of $U^\lambda$ with
    $\bar\delta\Phi_t(a)$.

    Moreover, \eqref{eq:restarted_flow_attenuation} gives
    strong convergence of the adjoints of
    $T_{s,t}^\lambda$ as $\lambda\uparrow1$.
    Indeed,
    \begin{equation*}
        T_{s,t}^\lambda
        =
        \left(
            \widetilde\Psi_{-\log\lambda}^{(s)}
            \otimes
            (\widetilde\Psi_{-\log\lambda}^{(s)})^{\mathrm{op}}
        \right)T_{s,t}^1,
    \end{equation*}
    and the tensor Ornstein--Uhlenbeck maps are self-adjoint
    on $L^2$ and converge strongly to the identity.
    For each fixed test vector, dominated convergence gives
    strong convergence of the corresponding adjoint test
    functions in $L^2([0,t];L^2)$.
    Pairing~\eqref{eq:gradient_variation_constants}
    against $L^2$ vectors therefore permits passage
    to the limit. Thus
    \begin{equation}\label{eq:gradient_variation_full_noise}
        \bar\delta\Phi_t(a)
        =
        T_{0,t}^1(\partial a)
        -\frac12\int_0^t
            T_{s,t}^1
            \bigl(\Ric(\bar\delta\Phi_s(a))\bigr)\,ds.
    \end{equation}
    We use the $L^2$-continuous versions given by this
    integral formula. Closedness of $\bar\delta$ identifies
    them with $\bar\delta\Phi_t(a)$ at every time.
\end{proof}

For
$U\in(\widetilde M\overline{\otimes}
\widetilde M^{\mathrm{op}})^d$,
let
\begin{equation*}
    \norm{U}_r
    =
    \left\|\sum_{j=1}^dU_jU_j^\ast\right\|^{1/2}.
\end{equation*}
The subscript $r$ denotes the row norm. This is the norm of the matrix
\begin{equation*}
    \begin{pmatrix}
        U_1&\dots&U_d\\
        0&\dots&0\\
        &\ddots&\\
        0&\dots&0
    \end{pmatrix}
    \in
    M_d\bigl(
        \widetilde M\overline{\otimes}
        \widetilde M^{\mathrm{op}}
    \bigr).
\end{equation*}
Since $e^{-t\widetilde\Delta^\otimes}$ is ucp, it is
contractive for the row norm. Moreover, since $\Ric$
acts by right multiplication with
$(\bar\partial_j\xi_i)_{i,j=1}^d$, we have
\begin{equation*}
    \norm{e^{-t\Ric}U}_r
    \leq e^{-Kt}\norm{U}_r.
\end{equation*}
By the Lie--Trotter product formula, one obtains
\begin{equation*}
    \norm{
        e^{-t(\widetilde\Delta^\otimes+\Ric)}U
    }_r
    \leq e^{-Kt}\norm{U}_r.
\end{equation*}

We now obtain the corresponding estimate for the
stochastic flow. Applying the variation-of-constants
formula at a fixed terminal time reduces the argument
to a differential inequality.

\begin{proposition}\label{prop:stochastic_gradient_bound}
    For every $a\in M_0$ and $t\geq0$,
    \begin{equation}\label{eq:stochastic_gradient_row_bound}
        \norm{\bar\delta\Phi_t(a)}_r
        \leq e^{-Kt/2}\norm{\partial a}_r.
    \end{equation}
\end{proposition}

\begin{proof}
    Fix a terminal time $t>0$, and set
    \begin{equation*}
        V_s=T_{s,t}^1(\bar\delta\Phi_s(a)),
        \qquad 0\leq s\leq t.
    \end{equation*}
    By the cocycle identity and multiplicativity of
    $T_{s,t}^1$, we have
    \begin{equation*}
        V_s
        =
        T_{0,t}^1(\partial a)
        -\frac12\int_0^s
            V_u(T_{u,t}^1)^{(d)}
            \bigl((\bar\partial_j\xi_i)_{i,j=1}^d\bigr)\,du,
    \end{equation*}
    where the superscript $(d)$ denotes matrix
    amplification. Since the coefficients are uniformly
    bounded, $V$ is absolutely continuous in $L^2$.
    Moreover,
    \begin{equation*}
        (T_{s,t}^1)^{(d)}
        \bigl((\bar\partial_j\xi_i)_{i,j=1}^d\bigr)
        \geq K I_d.
    \end{equation*}
    Differentiation of the product in $L^1$ therefore gives
    \begin{align*}
        \frac{d}{ds}\bigl(e^{Ks}V_sV_s^\ast\bigr)
        ={}&
        -e^{Ks}V_s
        \left(
            (T_{s,t}^1)^{(d)}
            \bigl((\bar\partial_j\xi_i)_{i,j=1}^d\bigr)
            -K I_d
        \right)V_s^\ast\\
        \leq{}&0.
    \end{align*}
    Integrating, we obtain
    \begin{equation}\label{eq:transported_gradient_bound}
        V_sV_s^\ast
        \leq
        e^{-Ks}V_0V_0^\ast
        \leq
        e^{-Ks}\norm{\partial a}_r^2\,1.
    \end{equation}
    In particular, $V_s$ is bounded. Taking $s=t$
    and using $T_{t,t}^1=\id$ proves
    \eqref{eq:stochastic_gradient_row_bound}.
\end{proof}

By Lemma~\ref{lem:gaussian_cstar_characterization},
it remains to show that
\begin{equation*}
    \norm{
        \Psi_r(\Phi_\infty(x_j))-\Phi_\infty(x_j)
    }
    \longrightarrow0
    \qquad\text{as }r\downarrow0.
\end{equation*}
We use the rotation representation of the free
Ornstein--Uhlenbeck semigroup. Let
$H=L^2(\IR_+)\otimes\IR^d$, let
$i\colon H\to H\oplus H$ be the inclusion into the first
coordinate, and let $P=i^\ast$.
For $\theta\in\IR$, let
\begin{equation*}
    \alpha_\theta(h,k)
    =
    (\cos\theta\,h-\sin\theta\,k,\,
     \sin\theta\,h+\cos\theta\,k).
\end{equation*}
Since $P\alpha_\theta i=\cos\theta\,\id_H$, functoriality
of second quantization gives
\begin{equation*}
    \Psi_r
    =
    \Gamma_0(P)\,
    \Gamma_0(\alpha_{\arccos(e^{-r})})\,
    \Gamma_0(i),
    \qquad r\geq0.
\end{equation*}

The maps
$(\Gamma_0(\alpha_\theta))_{\theta\in\IR}$
form a point-weak$^\ast$ continuous group of automorphisms
on $\Gamma_0(H\oplus H)$. We extend these automorphisms
by the identity on $M$ and use the same notation for
their extensions to $M*\Gamma_0(H\oplus H)$.
Let $D$ be the closed $L^2$-generator of this group.

We identify the original free Brownian motion with the first
copy of $H$ and set
\begin{equation*}
    S_t^{\prime(j)}
    =
    s\bigl(0\oplus(1_{[0,t]}\otimes e_j)\bigr),
    \qquad 1\leq j\leq d.
\end{equation*}
The primed free Brownian motion is free from the entire
original algebra $\widetilde M$.

We now use the free Malliavin derivative of Section~\ref{sec:absence_projections}
with $H=L^2(\IR_+)\otimes\IR^d$. Its extension to the algebraic
free product with $M$ is determined by the Leibniz rule and
\begin{equation*}
    \nabla_s^j b=0,\qquad b\in M,
    \qquad
    \nabla_s^jS_t^{(k)}
    =
    \delta_{jk}1_{[0,t]}(s)\,1\otimes1.
\end{equation*}
We refer to~\cite[Definition~5.1.1]{BS} and~\cite{Dab14}
for details. On this algebraic domain,
\begin{equation}\label{eq:rotation_malliavin_identity}
    Dz
    =
    \sum_{j=1}^d\int_0^\infty
        \nabla_s^jz\#dS_s^{\prime(j)}.
\end{equation}
Indeed, both sides are derivations, and the identity
holds on $M$ and on the Brownian generators.

The integral on the right is understood as the
first-chaos integral over $\widetilde M$. Its coefficients
may depend on the whole original free Brownian motion, since
the primed motion is free from $\widetilde M$.
The corresponding $L^2$ isometry gives
\begin{equation*}
    \norm{Dz}_2^2
    =
    \sum_{j=1}^d\int_0^\infty
        \norm{\nabla_s^jz}_2^2\,ds
    =
    \norm{\widetilde L^{1/2}z}_2^2.
\end{equation*}
More explicitly, let $\widetilde{\mathcal Q}_k$ be the
orthogonal projection onto
$\ker(\widetilde L-k\id)$ in $L^2(\widetilde M)$.
Replacing one free Brownian letter by a primed letter gives
orthogonal terms, and hence
\begin{equation*}
    \norm{Dz_k}_2^2=k\norm{z_k}_2^2,
    \qquad z_k\in\ker(\widetilde L-k\id),
\end{equation*}
first on algebraic vectors and then by $L^2$-continuity
on each homogeneous component. For
$z^{(m)}=\sum_{k=0}^m\widetilde{\mathcal Q}_kz$, this gives
\begin{equation*}
    \norm{D(z^{(n)}-z^{(m)})}_2^2
    =\sum_{k=m+1}^n k\norm{\widetilde{\mathcal Q}_kz}_2^2,
    \qquad n>m.
\end{equation*}
The projections onto total Brownian degree in the doubled
algebra commute with the rotations. Closedness of $D$
and the preceding identity therefore give
\begin{equation*}
    \dom(D)\cap L^2(\widetilde M)
    =
    \dom(\widetilde L^{1/2}).
\end{equation*}
Since the algebraic domain is a core for the number form,
$\nabla$ is closable, its closure has this same domain,
and~\eqref{eq:rotation_malliavin_identity} extends to it;
see also~\cite{BS}. We keep the notation $\nabla$ for
the closure.

We apply the free Burkholder--Gundy inequality to the
independent free Brownian motion. Since
$(S_t^{\prime(1)},\dots,S_t^{\prime(d)})_{t\geq0}$
is free from $\widetilde M$, the coefficients are adapted
to the filtration
\begin{equation*}
    \widetilde M\vee
    W^\ast(S_u^{\prime(j)}
        \mid 0\leq u\leq s,\ 1\leq j\leq d).
\end{equation*}

The free $L^{\infty}$ Burkholder--Gundy inequality
\cite[Theorem~3.2.1]{BS}, applied to the $d$ primed motions concatenated on successive intervals of length $T$, gives
\begin{equation}\label{eq:independent_semicircular_bound}
    \left\|
        \sum_{j=1}^d\int_0^T
            F_j(s)\#dS_s^{\prime(j)}
    \right\|
    \leq
    2\sqrt2
    \left(
        \int_0^T
            \sum_{j=1}^d\norm{F_j(s)}^2\,ds
    \right)^{1/2},
\end{equation}
where the norms of the coefficients are taken in
$\widetilde M\bar\otimes\widetilde M^{\mathrm{op}}$.

For completeness, the estimate extends to the spatial
tensor coefficients considered here as follows.
Approximate the coefficients by time averages and then,
by Kaplansky's density theorem, by bounded algebraic
tensors. These approximations converge in
$L^2([0,T];L^2(\widetilde M\bar\otimes
\widetilde M^{\mathrm{op}})^d)$ and can be chosen so that
the right-hand side does not increase in the limit.
The free It\^o isometry gives convergence of the
stochastic integrals in $L^2$, and the operator-norm
bound passes to the limit.
 
We now identify the Malliavin derivative of the stochastic
flow. We first differentiate the regularized equation
with $0<\lambda<1$ and then pass to the homomorphic flow.

\begin{proposition}\label{prop:rotation_derivative_flow}
    For $a\in M_0$ and $t\geq0$, one has
    $\Phi_t(a)\in\dom(D)$ and
    \begin{equation}\label{eq:rotation_derivative_flow}
        D\Phi_t(a)
        =
        \sum_{j=1}^d\int_0^t
            T_{s,t}^1(\bar\delta_j\Phi_s(a))
            \#dS_s^{\prime(j)}.
    \end{equation}
    In particular,
    \begin{equation}\label{eq:malliavin_derivative_flow}
        \nabla_s^j\Phi_t(a)
        =
        T_{s,t}^1(\bar\delta_j\Phi_s(a)),
        \qquad 1\leq j\leq d,
    \end{equation}
    for almost every $s\in[0,t]$, and the derivative
    vanishes for $s>t$. Moreover,
    \begin{equation}\label{eq:rotation_derivative_bound}
        \norm{D\Phi_t(a)}
        \leq
        2\sqrt{\frac{2d(1-e^{-Kt})}{K}}\,
            \norm{\partial a}_r.
    \end{equation}
\end{proposition}

\begin{proof}
    Fix $0<\lambda<1$, and write
    $Y_t^\lambda=\Phi_t^\lambda(a)$ and
    $U_t^\lambda=\bar\delta Y_t^\lambda$.
    Set
    \begin{equation*}
        Z_t^\lambda
        =
        \lambda\sum_{j=1}^d\int_0^t
            T_{s,t}^\lambda(U_{s,j}^\lambda)
            \#dS_s^{\prime(j)}.
    \end{equation*}
    Since the primed free Brownian motion is free from the
    whole original algebra, this integral is well defined
    in $L^2$ by the independent It\^o isometry, the
    $L^2$-contractivity of $T_{s,t}^\lambda$, and
    \eqref{eq:gradient_flow_energy}.

    Extend $\delta$ by zero on the primed Brownian
    variables, and use the same notation for the
    resulting derivation and its generator.
    On vectors containing one primed free Brownian increment,
    the scalar Dirichlet form agrees with the tensor
    form on the coefficients. Indeed, for algebraic
    $b,c$ in the original algebra,
    \begin{equation*}
        \widetilde\Delta
            \bigl(bS_{u,v}^{\prime(j)}c\bigr)
        =
        (\widetilde\Delta b)S_{u,v}^{\prime(j)}c
        +
        bS_{u,v}^{\prime(j)}(\widetilde\Delta c).
    \end{equation*}
    The cross term vanishes because it contains one
    centered primed increment. Closure gives the
    corresponding form identity. Together with the
    tensor energy estimate, this yields
    \begin{align*}
        \int_0^T\norm{\bar\delta Z_t^\lambda}_2^2\,dt
        &=
        \lambda^2\int_0^T\int_s^T
            \norm{
                (\widetilde\Delta^\otimes)^{1/2}
                T_{s,t}^\lambda U_s^\lambda
            }_2^2\,dt\,ds\\
        &\leq
        \frac{\lambda^2}{1-\lambda^2}
            \int_0^T\norm{U_s^\lambda}_2^2\,ds.
    \end{align*}
    This justifies stochastic Fubini. Using the equation
    for $T_{s,t}^\lambda$, we obtain
    \begin{equation*}
        dZ_t^\lambda
        =
        -\frac12\widetilde\Delta Z_t^\lambda\,dt
        +\lambda\bar\delta Z_t^\lambda\#dS_t
        +\lambda U_t^\lambda\#dS_t',
        \qquad Z_0^\lambda=0,
    \end{equation*}
    in the variational sense associated with the scalar
    Dirichlet form.

    We verify that $Z^\lambda$ is the derivative of the
    rotation. The rotations commute with
    $\widetilde\Delta$ and satisfy
    \begin{equation*}
        \bar\delta\Gamma_0(\alpha_\theta)
        =
        \Gamma_0(\alpha_\theta)^\otimes\bar\delta.
    \end{equation*}
    These identities follow on the algebraic domain
    and extend by invariance of the closed form.
    For $\theta\ne0$, set
    \begin{equation*}
        Q_t^\theta
        =
        \frac{
            \Gamma_0(\alpha_\theta)(Y_t^\lambda)
            -Y_t^\lambda
        }{\theta},
        \qquad
        W_t^\theta=Q_t^\theta-Z_t^\lambda.
    \end{equation*}
    Applying the rotation to the equation for
    $Y^\lambda$, and using
    \begin{equation*}
        \Gamma_0(\alpha_\theta)(S_t^{(j)})
        =
        \cos\theta\,S_t^{(j)}
        +\sin\theta\,S_t^{\prime(j)},
    \end{equation*}
    gives
    \begin{equation*}
        dW_t^\theta
        ={}
        -\frac12\widetilde\Delta W_t^\theta\,dt+
        \bigl(
            \lambda\cos\theta\,\bar\delta W_t^\theta
            +F_t^\theta
        \bigr)\#dS_t
        +G_t^\theta\#dS_t',
    \end{equation*}
    with zero initial condition, where
    \begin{align*}
        F_t^\theta
        &=
        \lambda(\cos\theta-1)\bar\delta Z_t^\lambda
        +
        \lambda\frac{\cos\theta-1}{\theta}U_t^\lambda,\\
        G_t^\theta
        &=
        \lambda\left(
            \frac{\sin\theta}{\theta}
            \Gamma_0(\alpha_\theta)^\otimes(U_t^\lambda)
            -U_t^\lambda
        \right).
    \end{align*}
    Both processes converge to zero in time-$L^2$ as
    $\theta\to0$. The It\^o identity and Young's inequality
    give
    \begin{align*}
        \norm{W_T^\theta}_2^2
        &+
        \frac{1-\lambda^2}{2}
            \int_0^T\norm{\bar\delta W_t^\theta}_2^2\,dt\\
        &\leq
        \frac{1+\lambda^2}{1-\lambda^2}
            \int_0^T\norm{F_t^\theta}_2^2\,dt
        +
        \int_0^T\norm{G_t^\theta}_2^2\,dt.
    \end{align*}
    Therefore $Q_T^\theta\to Z_T^\lambda$ in $L^2$.
    This proves
    $Y_T^\lambda\in\dom(D)$ and
    $DY_T^\lambda=Z_T^\lambda$.

    We now let $\lambda\uparrow1$. By the independent
    It\^o isometry, contractivity of $T_{s,T}^\lambda$
    and~\eqref{eq:gradient_flow_energy},
    \begin{equation*}
        \norm{Z_T^\lambda}_2^2
        \leq
        \lambda^2\int_0^T\norm{U_s^\lambda}_2^2\,ds
        \leq
        \frac1K\norm{\partial a}_2^2.
    \end{equation*}
    As in the proof of
    Lemma~\ref{lem:gradient_variation_constants},
    weak convergence of the gradients and strong
    convergence of the adjoints of $T_{s,T}^\lambda$
    identify the weak limit of the integrands.
    Since $Y_T^\lambda\to\Phi_T(a)$ in $L^2$, weak
    closedness of the graph of $D$ proves
    \eqref{eq:rotation_derivative_flow}.
    The closed identity
    \eqref{eq:rotation_malliavin_identity} and the
    isometry of the independent integral give
    \eqref{eq:malliavin_derivative_flow}.

    Finally, \eqref{eq:transported_gradient_bound} implies
    \begin{equation*}
        \norm{
            T_{s,T}^1(\bar\delta_j\Phi_s(a))
        }^2
        \leq
        e^{-Ks}\norm{\partial a}_r^2,
        \qquad 1\leq j\leq d,
    \end{equation*}
    for almost every $s\in[0,T]$.
    Applying the free $L^{\infty}$ Burkholder--Gundy inequality
    \eqref{eq:independent_semicircular_bound}
    to \eqref{eq:rotation_derivative_flow}, we obtain
    \begin{align*}
        \norm{D\Phi_T(a)}
        &\leq
        2\sqrt2
        \left(
            \int_0^T\sum_{j=1}^d
                \norm{
                    T_{s,T}^1(\bar\delta_j\Phi_s(a))
                }^2\,ds
        \right)^{1/2}\\
        &\leq
        2\sqrt2
        \left(
            d\int_0^T e^{-Ks}\,ds
        \right)^{1/2}
        \norm{\partial a}_r\\
        &=
        2\sqrt{\frac{2d(1-e^{-KT})}{K}}\,
            \norm{\partial a}_r.
        \qedhere
    \end{align*}
\end{proof}

We can now pass from the finite-time flow to
$\Phi_\infty$. The rotation estimate gives the required
operator-norm continuity under the
Ornstein--Uhlenbeck semigroup.

\begin{theorem}\label{thm:cstar_embedding}
    If $x_1,\dots,x_d$ admit Lipschitz conjugate variables
    and satisfy $\mathrm{CD}(K,\infty)$ for some $K>0$,
    then
    \begin{equation*}
        \Phi_\infty\bigl(C^\ast(1,x_1,\dots,x_d)\bigr)
        \subset
        C^\ast\bigl(
            1,S_t^{(j)}:
            1\leq j\leq d,\ t\geq0
        \bigr).
    \end{equation*}
\end{theorem}

\begin{proof}
    Let $a\in M_0$ and $T>0$. By
    Proposition~\ref{prop:rotation_derivative_flow},
    $\Phi_T(a)\in\dom(D)$ and $D\Phi_T(a)$ is bounded.
    The group identity gives, in $L^2$,
    \begin{equation*}
        \Gamma_0(\alpha_\theta)(\Phi_T(a))-\Phi_T(a)
        =
        \int_0^\theta
            \Gamma_0(\alpha_u)(D\Phi_T(a))\,du.
    \end{equation*}
    Since the integrand is uniformly bounded in operator
    norm, the integral can also be taken ultraweakly.
    Hence
    \begin{equation*}
        \norm{
            \Gamma_0(\alpha_\theta)(\Phi_T(a))-\Phi_T(a)
        }
        \leq
        \abs{\theta}\norm{D\Phi_T(a)}.
    \end{equation*}

    The Mehler representation and contractivity of the
    compression onto the original algebra therefore give
    \begin{align*}
        \norm{
            \widetilde\Psi_r(\Phi_T(a))-\Phi_T(a)
        }
        &\leq
        \norm{
            \Gamma_0(\alpha_{\arccos(e^{-r})})(\Phi_T(a))
            -\Phi_T(a)
        }\\
        &\leq
        2\sqrt{\frac{2d(1-e^{-KT})}{K}}\,
        \arccos(e^{-r})\norm{\partial a}_r.
    \end{align*}
    As $T\to\infty$, the differences on the left converge
    in $L^2$ to
    $\Psi_r(\Phi_\infty(a))-\Phi_\infty(a)$.
    Bounded operator-norm balls are closed in $L^2$, so
    \begin{equation}\label{eq:cstar_embedding_modulus}
        \norm{
            \Psi_r(\Phi_\infty(a))-\Phi_\infty(a)
        }
        \leq
        2\sqrt{\frac{2d}{K}}\,
        \arccos(e^{-r})\norm{\partial a}_r.
    \end{equation}

    Taking $a=x_j$ and using $\norm{\partial x_j}_r=1$,
    we obtain
    \begin{equation*}
        \norm{
            \Psi_r(\Phi_\infty(x_j))-\Phi_\infty(x_j)
        }
        \leq
        2\sqrt{\frac{2d}{K}}\,
        \arccos(e^{-r})
        \longrightarrow0
        \qquad\text{as }r\downarrow0.
    \end{equation*}
    Lemma~\ref{lem:gaussian_cstar_characterization} implies that
    \begin{equation*}
        \Phi_\infty(x_j)
        \in
        C^\ast\bigl(
            1,S_t^{(k)}:
            1\leq k\leq d,\ t\geq0
        \bigr).
    \end{equation*}
    Since $\Phi_\infty$ is a $\ast$-homomorphism, this
    proves the asserted inclusion.
\end{proof}

This gives another proof of exactness and of the absence of non-trivial projections. Indeed, the free Gaussian $C^\ast$-algebra embeds into $C^\ast_{\mathrm{red}}(\mathbb F_\infty)$ by continuous functional calculus on free Haar unitaries, as in~\cite[proof of Theorem~4.2]{GS}. This reduced group $C^\ast$-algebra is exact, and the Pimsner--Voiculescu theorem~\cite{PV82} implies that it has no non-trivial projections. Both properties pass to unital $C^\ast$-subalgebras.

\bibliographystyle{alphaurl}
\bibliography{ref}

\end{document}